\documentclass[10pt]{article}
\usepackage{graphicx}
\usepackage{comment}
\usepackage{alltt}
\usepackage{subcaption}
\usepackage{bm}
\usepackage{amsmath,amsthm,amssymb}
\usepackage{xfrac}
\usepackage{url}
\usepackage[hidelinks, pdftex]{hyperref}
\hypersetup{
	colorlinks = true, 		
	urlcolor    = cyan,  	
	linkcolor  = blue,      
	citecolor  = blue       
}
\usepackage{epsfig}
\usepackage{color}
\usepackage{float}
\usepackage{xfrac}
\newtheorem{Teor}{Theorem}[section]

\newtheorem{Lem}{Lemma}[section]

\newtheorem{Rem}{Remark}[section]

\numberwithin{equation}{section}
\newtheorem{example}{Example}[section]

\newcommand{\norm}[1]{\| #1 \|}
\newcommand{\tnorm}[1]
 
	\title {\bf {Uniform exponential decay property of a fully discrete FD approximation to variable coefficients 1-d wave equation with boundary damping}}
   \author{Rashmita Baruah$^1$, \quad P. Danumjaya$^2$, \quad Anil Kumar$^3$, \quad Amiya Kumar Pani$^4$ {\footnote{Corresponding Author: Amiya K.Pani Email: amiyap@goa.bits-pilani.ac.in }} \\ 
Department of Mathematics \\ BITS-Pilani,
KK Birla Goa Campus, Zuarinagar\\ Goa-403726, India.\\ 
Email: $^1$itsrisha1242@gmail.com, \;\;
$^2$danu@goa.bits-pilani.ac.in \\
$^3$anilpundir@goa.bits-pilani.ac.in,\;\; 
$^4$amiyap@goa.bits-pilani.ac.in}

\date{}
\allowdisplaybreaks
\begin{document}
\maketitle
\begin{abstract}
This paper investigates the uniform exponential stabilization of semidiscrete and fully discrete finite difference approximations to a one-dimensional variable-coefficient wave equation with boundary  damping and a nonnegative, spatially dependent internal damping coefficient $\gamma(x)$ that may vanish on subsets of the domain. Using a first-order mixed formulation in terms of velocity and flux, we derive discrete energy identities and multiplier estimates without introducing artificial numerical viscosity, thereby controlling high-frequency numerical modes uniformly with respect to both the spatial mesh size $h$ and the time step $\tau$. Under condition $a(x) + x a_x(x) \ge \delta > 0$, we establish a mesh-independent exponential energy decay that holds uniformly up to the vanishing internal damping limit $\gamma \to 0$, and analyze its implications for long-time numerical convergence. We further relax this hypothesis to the gradient bound such as $|a_x(x)| \le M$, distinguishing between strictly positive interior damping ($\gamma\geq \gamma_0 > 0$, where $M \geq a_0$ ) and the vanishing damping limit ($\gamma \to 0$, where $M < a_0$ with $0<a_0 \leq a(x)$ ). Finally, computational experiments confirm our theoretical decay rates across smooth and degenerate regions, and demonstrate that uniform mesh-independent decay holds even for alternating sign high frequency initial flux when $M > a_0$ and $\gamma \equiv 0$.

        \vskip 0.3cm
        
	\end{abstract}
    
	\section{Introduction}\label{s:1}
The uniform asymptotic decay behavior of numerical approximations to wave equations with damping has received considerable attention in the numerical analysis of partial differential equations. Although the continuous problem exhibits an exponential decay behavior for the solution, this property may not be inherited uniformly by its numerical approximations. In fact, standard spatial discretizations may introduce high-frequency numerical modes that are insufficiently damped, leading to decay rates that deteriorate as the spatial mesh is refined. When the damping acts only through the boundary, the situation becomes more difficult as the discrete system must transmit the energy of all relevant numerical modes to the damped boundary.

	This paper deals with the following one-dimensional wave equation with variable coefficients and with both internal and boundary damping. 
    Given $I =(0,1),$ find a function $w$ defined on $I\times (0,\infty)$ such that 
	\begin{subequations}\label{eq1.1}
		\begin{align}
			w_{tt} - \left(a(x)w_{x}\right)_{x}+\gamma(x) w_{t} ~=~ 0, \;\; x \in I, \;\; t>0,& \label{eq1.1a}\\
			w(0,t) ~=~ 0, \;\;\;a(1)w_x(1,t) + \alpha \, w_t(1,t) ~=~ 0, \;\; t>0,& \label{eq1.1c}\\
			w(x,0) ~=~ w_0(x) \;\; \mbox{and} \;\;  w_t(x,0) ~=~ w_1(x),\;\; x\in I,& \label{eq1.1d}
		\end{align}
	\end{subequations}
	where $w_{tt} = \frac{\partial^2w}{\partial t^2}$, $\alpha > 0$, and $\gamma(x)\geq 0$ are known as the damping parameters. Here, $a \in C^{1}(\bar{I})$\; such that 
	\begin{eqnarray*}
	a_{1}\geq a(x)\geq a_{0}>0  \;\;
    \;\;\; \text{and}\;\;\;
	\gamma_{1}\geq \gamma(x)\geq \gamma_{0}\geq 0.
\end{eqnarray*}	
For easy of exposition, we first carry out the analysis under the  condition $a(x) + x a_x(x) \ge \delta > 0$, which ensures that all decay estimates hold uniformly up to the vanishing damping limit $\gamma \to 0$. We then show how this hypothesis can be relaxed to the general gradient bound $|a_x(x)| \le M$ depending on : (i) when $\gamma_0 > 0$, uniform exponential decay is guaranteed for  $M \geq a_0$ and (ii) in the limit $\gamma \to 0$, uniform stabilization is  preserved provided $M < a_0$ (which immediately recovers $a + x a_x \ge a_0 - M > 0$ on $I = (0, 1)$). Furthermore, our numerical experiments in Section \ref{s:5} (see Example \ref{ex:5.5}) demonstrate that uniform mesh-independent decay holds even when $M > a_0$ and $\gamma \equiv 0$, confirming that $M < a_0$ is a sufficient technical condition of the linear multiplier $m(x) = x$ rather than a sharp physical threshold.

The problem  \eqref{eq1.1} appears in various engineering applications such as a simplified model of a longitudinally vibrating bar equipped with a viscous damper at the right end and subject to no external load \cite{hull1994closed}, a model of a vibrating flexible membrane in which its transverse displacement is given by the solution of \eqref{eq1.1}; see \cite{banks1988optimal, banks1996comparison, Sun} and references therein.
In many practical situations, damping mechanisms are introduced to dissipate energy and reduce persistent oscillations. The analysis of damped wave equations, therefore, involves understanding the stability of the underlying system and determining the rate at which the energy of its solution decreases over time.

In recent years, considerable attention has been devoted to develop numerical schemes that preserve the exponential decay properties of the continuous damped wave equation. In $1991$, Banks {\it et al.} \cite{banks1991exponentially} have investigated this system ( with $\gamma=0$ and $a=1$) numerically using finite difference, finite element, and mixed finite element schemes and have demonstrated that the exponential decay rate of the approximate solution may not be uniform with respect to the mesh size. Their work has helped to understand the importance of examining stability at the discrete level rather than relying solely on the properties of the continuous equation. Subsequently, authors in \cite{glowinski1989mixed, castro2006boundary, pani2001} have suggested schemes based on mixed finite element methods, which are uniform with respect to the mesh size, but beyond a certain time. Then, several attempts have been made to preserve the uniform exponential decay property with respect to the discretizing parameters of numerical approximations of problem \eqref{eq1.1a}-\eqref{eq1.1d} with $a=1, \gamma=0$, 
see, the two-grid method \cite{negreanu2003uniform, loreti2008ingham}, the finite difference method \cite{fdm, SWEILAM20112832}, discontinuous Galerkin finite element method \cite{Grote, Chung}, the numerical viscosity method \cite{tebou2007uniform, marica2014boundary, Tébou}, a fully discrete scheme \cite{el2016uniform, 10.1093/imanum/drv006}, and the finite difference order reduction method \cite{liu2020new}, among others. In particular, in \cite{liu2020new}, Liu and Guo have rewritten the equation as a system and developed a semidiscrete scheme for \eqref{eq1.1} based on an order-reduced finite-difference method in the spatial direction. Then, a uniform exponential decay-preserving property is shown for the proposed scheme. More recently,  Delaunay {\it et al.} \cite{delaunay2024uniform} have employed a high-order finite element method in the spatial variable, together with a stabilization technique, and have established that the semidiscrete scheme preserves the uniform exponential decay property of the approximate solution. Moreover, an implicit scheme is applied in the temporal variable, and it is proved that the resulting fully discrete solution exhibits uniform decay behavior under certain restriction on the time step.

 We observe in Section \ref{s:2} that the energy of the problem \eqref{eq1.1} is non-increasing for every $\gamma\geq 0$  and even when $\gamma=0,$ the system is stabilized exclusively by boundary damping. This limiting case is, particularly, important in numerical analysis because a discretization must control high-frequency modes uniformly even when no internal damping is available. For $\gamma>0,$ the internal damping provides an additional mechanism of energy dissipation; however, the existence of this additional dissipation does not automatically imply a uniform decay estimate for a fully discrete scheme.

The main objective of this paper is to construct and analyze a fully discrete finite difference approximation that preserves the long-time stability of the continuous problem. The analysis accounts for the variable coefficient $a(x)$, the internal damping coefficient $\gamma$, the boundary damping parameter $\alpha>0$, and the possible vanishing of the internal damping coefficient. In particular, we seek natural conditions under which the discrete energy decays exponentially with constants independent of the spatial mesh size and the time step. A central issue is whether such estimates can be established uniformly for $\gamma \geq 0.$  This requires more than a discrete energy dissipation identity and the discrete dissipation must control the discrete energy uniformly with respect to the discretizing parameters.

The analysis is motivated by the distinction between stability at a fixed discretization level and uniform stability as the discretization is refined. For wave equations with boundary damping, the latter  is delicate because high-frequency modes of standard finite difference schemes may not interact adequately with the boundary dissipation. The variable coefficients introduce further terms into the discrete energy and multiplier estimates. Accordingly, the spatial discretization, the treatment of the boundary condition, and the time-stepping method must be selected so that the resulting stability estimates remain uniformly valid with respect to the discretizing parameters.

Our main contributions are as follows:
\begin{itemize}
    \item We establish exponential energy decay for the continuous mixed system, with a decay rate independent of the initial data and uniform in the vanishing damping limit $\gamma \to 0$ (for fixed $\alpha > 0$). We further extend these decay estimates to higher-order time derivatives of the exact solution, which is essential for the subsequent convergence analysis.
    \item A mixed finite difference scheme is then formulated for the variable-coefficient wave equation that mimics the continuous energy dissipation structure without introducing artificial numerical viscosity. Under structural assumptions on $a(x)$ (specifically $a + x a_x \ge \delta > 0$, with extensions to general gradient bounds $|a_x| \le M$ addressed via Remark~3.2), we prove a mesh-independent exponential decay estimate for the semidiscrete solution that holds uniformly for $0 \le \gamma \le \gamma_1$.
    \item Coupling the spatial discretization with an implicit  time-stepping scheme, we prove that the fully discrete energy decays exponentially with a rate uniform in both the spatial and temporal mesh sizes.
    \item In the critical pure boundary-damping case ($\gamma \equiv 0$, $\alpha > 0$), we identify the exact structural and discretization conditions that prevent high-frequency numerical modes from degrading the decay rate as the mesh is refined.
    \item Under suitable regularity assumptions on the exact solution, asymptotic error estimates are derived for both semidiscrete and fully discrete approximations, explicitly characterizing when the error constants remain uniform as $\gamma \to 0$.
  \item Several computational experiments are conducted, and their results confirm our theoretical findings.  
\end{itemize}
These results are expected to clarify the relationship between the continuous dissipation mechanisms and the long-time stability of both semidiscrete and fully discrete approximations. In particular, the analysis addresses the extent to which a finite difference scheme can preserve exponential stability uniformly in the spatial and temporal discretization parameters, when internal damping is allowed to vanish.

The outline of this paper is as follows. Section \ref{s:2} focuses on the exponential decay behavior of the associated energy and higher-order in time energies. Section \ref{s:3} deals with a semidiscrete scheme based on a second-order difference method to approximate the spatial derivative, and it is further shown that the semidiscrete approximation exhibits uniform stabilization. Moreover, this section establishes optimal error estimates that preserve a uniform decay rate under appropriate regularity conditions on the exact solution. Section \ref{s:4} introduces the fully discrete finite difference scheme and establishes its basic energy properties. It, further, develops the stability analysis and proves the uniform exponential decay estimate. Moreover, it presents the convergence analysis. Finally, Section \ref{s:5} provides numerical experiments, whose results confirm our theoretical findings.

	\section{Exponential decay property of the continuous Energy}\label{s:2}
	    Introducing the following two intermediate variables
    \begin{eqnarray*}
   u(x,t)= a(x)w_{x}(x,t) \;\;\;\mbox{and}\;\;\;v(x,t)=w_{t}(x,t), 
    \end{eqnarray*}
we rewrite the equation \eqref{eq1.1} as a first order system 
    \begin{subequations}\label{eq2.1}
    \begin{eqnarray}
    v_{t}(x,t) - u_{x}(x,t)+\gamma(x) v(x,t) &=& 0,\label{eq2.1a}\\ 
    \beta u_{t}(x,t)&=&v_{x}(x,t),\label{eq2.1b}  \\ 
    v(0,t) ~=~0, \;\;\; u(1,t) + \alpha v(1,t) &=& 0,\label{eq2.1c}\\
	u(x,0) ~=~ u_{0}(x)=aw_{0}(x) \;\; \mbox{and} \;\;  v(x,0) = v_{0}(x)&=&w_1(x).\label{eq2.1d}
	\end{eqnarray}
    \end{subequations}
    where $\beta(x)=\frac{1}{a(x)}$\;. Throughout the paper, we use the functions $a(x)$ and $\beta(x)$ interchangeably, depending on context and notational convenience.

Now, the standard notation for the $H^m(I),\;m>0$ Sobolev space is used with the usual norm $\|\cdot\|_m$ and the seminorm $|\cdot|_m.$ When $m=0$, we denote the standard $L^2$ space with inner product $(\cdot,\cdot)$ and norm $\|\cdot\|.$  Further, we also use $H^1_{E}(I)$ as $H^1_E(I)= \{v \in H^1(I): v(0) =0\}.$
    
The variational formulation of the system of equations \eqref{eq2.1} is to seek a pair  $(u(t),v(t)) \in H^1(I) \times H^1_{E}(I)$, for $t>0$ such that
    \begin{subequations}\label{IP} 
\begin{align}
(v_t, \chi_1) - (u_x, \chi_1) + (\gamma(x) v, \chi_1) &= 0 \qquad \forall\; \chi_1 \in H^{1}_{E}(I),\label{IP1} \\
(\beta u_t, \chi_2) - (v_x, \chi_2) &= 0 \qquad \forall\; \chi_2 \in H^1(I).\label{IP2}
\end{align}
\end{subequations}
   
The energy of the system  \eqref{eq2.1} is  defined as
\begin{equation}\label{Energy1}
    {E}(u,v)(t) ~=~ \frac{1}{2} \left\lbrace \left\|\beta^{\sfrac{1}{2}} u(t)\right\|^2 + \norm{v(t)}^2\right\rbrace.
\end{equation}

\begin{Lem}\label{derivativeE}
 The energy $E \left( u, v \right)(t)$ satisfies
\begin{align*}
		\frac{d}{dt} {E}(u, v)(t) = -\alpha |v(1,t)|^{2}-\norm{\gamma^{\sfrac{1}{2}}v}^2.
	\end{align*}
\end{Lem} 
\begin{proof}   
Choose $\chi_1 =u$ in \eqref{IP1} and $\chi_2 =v$ in \eqref{IP2}. Note that 
	\begin{equation*}
	(u_{x}, v)=u(1)v(1, t)-(u, v_{x}).
	\end{equation*}
	 Hence, by adding the resulting equations, we now obtain
	\begin{align*}
		\frac{d}{dt} {E}(u, v)(t) = -\alpha |v(1,t)|^{2}-\norm{\gamma^{\sfrac{1}{2}}v}^2,  
	\end{align*}
	and this completes the proof.
	\end{proof}	
	
	For $\epsilon >0$, define the modified energy
	\begin{align}\label{MEnergy}
		{\bar{E}}(u,v)(t) &=  {E}(u,v)(t) + \epsilon a_{1}^{-\sfrac{1}{2}} \, \Phi(u,v)(t),
	\end{align}
	where $\Phi(u,v)(t) = \left(u, xv\right).$

\begin{Lem}	\label{equivalence}
The modified energy\; $\bar{E}(u,v)(t)$ \;given by \eqref{MEnergy} is equivalent to energy $E(u,v)(t)$ given by \eqref{Energy1}, \;i.e. there is  an $0<\epsilon<1$ such that
		\begin{align*}
			(1-\epsilon)\, {E}(u,v)(t) \leq  {\bar{E}}(u,v)(t)  \leq (1+\epsilon) \, {E}(u,v)(t).
		\end{align*}	
\end{Lem}	
\begin{proof}
 An application of the Cauchy-Schwarz inequality with Young’s inequality shows 
		\begin{eqnarray}
			|\Phi(u,v)(t)| = |(a^{\sfrac{1}{2}}\beta^{\sfrac{1}{2}}u, v)| 
			 \leq a_{1}^{\sfrac{1}{2}}\;{E}(u,v)(t). \label{phi}
		\end{eqnarray}
		Hence, we arrive at 
		$$(1-\epsilon)\,	{E}(u,v)(t) \leq  \bar{E}(u,v)(t)  \leq (1+\epsilon) \, {E}(u,v)(t).$$
		This completes the rest of the proof.
\end{proof}	
	
	\begin{Lem}\label{DerivativePhi}
	The auxiliary function \;$\Phi(u,v)(t)$ satisfies the following inequality
	\begin{equation*}
	\frac{d}{dt}\Phi(u,v)(t)~=~ \frac{1}{2}\left\lbrace a(1)+\alpha^{2} \right\rbrace |v(1,t)|^{2}-\frac{1}{2}\norm{u}^2-\frac{1}{2}(a+xa_{x}, v^{2})-(\gamma u, xv).
	\end{equation*}
	\end{Lem}
    
	\begin{proof}
Note that  
\begin{equation}\label{eq:Phi-time}
 \frac{d}{dt}\Phi(u,v)(t)=(u_t,xv)+(xu,v_t).   
\end{equation}
Set $\chi_{1}=x u \in H^1_E(I)$ in \eqref{IP1} and a use of integration by parts with boundary condition implies
	\begin{align}\label{IP3}
(v_t, xu) 
~=~ - \frac{1}{2} \|u(t)\|^2 + \frac{1}{2} \alpha^2 |v(1,t)|^2 - (\gamma v, xu).
\end{align}
	Again choose $\chi_2 = x a v \in  H^1(I)$\; in \eqref{IP2}, an application of integration by parts with boundary condition yields
	\begin{align}\label{IP4}
		(\beta u_{t}, xav) + \frac{1}{2}\left(a+xa_{x},v^{2} \right)  -\frac{1}{2}a(1)|v(1,t)|^{2} = 0.
	\end{align}
Now, use \eqref{IP3} and \eqref{IP4} in \eqref{eq:Phi-time} to arrive at  the desired result and this concludes the proof.
	\end{proof}
	 Below, we discuss the main theorem of this section.
		\begin{Teor}\label{thm1}	
    For $0 < \epsilon < \min\left\lbrace 1,\; \frac{2\,\alpha a_{1}^{\sfrac{1}{2}}}{a_{1}+\alpha^2},\;\frac{2 \delta_{0}}{\gamma_{1}a_{1}^{\sfrac{1}{2}}} \right\rbrace,$ boundary damping parameter $\alpha >0$ and $a + x a_x \geq \delta > 0,$  with $\delta_0= \min \left\lbrace a_0, \delta\right\rbrace$, the following exponential decay rates for the energy {E}(u,v)(t) given by \eqref{Energy1} holds
		\begin{align*}
			E(u,v)(t) \leq \left(\frac{1+\epsilon}{1-\epsilon}\right) \, e^{-\lambda t} \, {E}(u_0,v_0).
		\end{align*}
        \end{Teor}
\begin{proof}
From Lemma ~\ref{derivativeE} with  Lemma ~\ref {DerivativePhi}, we arrive at 
\begin{eqnarray}
\frac{d}{dt}\bar{E}(u,v)(t)&=&\frac{d}{dt}E(u,v)(t)+\epsilon a_{1}^{-\sfrac{1}{2}}\frac{d}{dt}\Phi(u,v)(t) \nonumber \\
&=&-\alpha |v(1,t)|^{2}-\norm{\gamma^{\sfrac{1}{2}}v}^2
\nonumber\\
&&+\epsilon a_{1}^{-\sfrac{1}{2}}\left\{\frac{1}{2}\left\lbrace a(1)+\alpha^{2} \right\rbrace |v(1,t)|^{2}-\frac{1}{2}\norm{u}^2-\frac{1}{2}(a+xa_{x}, v^{2})-(\gamma u, xv)\right\}.\label{210}
\end{eqnarray}
Using $ a(x) + x \;a_x \geq \delta> 0$, we now arrive at
\begin{eqnarray*}
    -\frac{1}{2}(a+xa_{x}, v^{2})= - \frac{1}{2} \int_0^{1} \big(a(x)+ x a_x(x)\big)\; |v(x,t)|^2\;dx 
    \leq  - \frac{\delta}{2} \|v(t)\|^2,
\end{eqnarray*}
and hence from Lemma ~\ref {DerivativePhi}, we obtain with $\delta_0=\min \left\lbrace a_0, \delta\right\rbrace$
\begin{align*}
\frac{d}{dt}\Phi(u,v)(t)~&\leqslant ~\frac{1}{2}\left\lbrace a(1)+\alpha^{2} \right\rbrace |v(1,t)|^{2}-\frac{a_{0}}{2}\beta\norm{u}^2-\frac{\delta}{2} \norm{v}^{2}-(\gamma v, xu)\\
&\leqslant ~\frac{1}{2}\left\lbrace a(1)+\alpha^{2} \right\rbrace |v(1,t)|^{2}-\frac{\delta_{0}}{2}\big(\norm{\beta^{1/2} u}^2+ \norm{v}^{2}\big)-(\gamma v, xu)
\end{align*}	
Applying the above inequality in \eqref{210},
\begin{eqnarray}
\frac{d}{dt}\bar{E}(u,v)(t)&\leqslant& -\left\lbrace \alpha-\frac{\epsilon }{2a_{1}^{\sfrac{1}{2}}}\Big( a(1)+\alpha^{2}\Big) \right\rbrace |v(1,t)|^{2}-\epsilon \delta_{0} a_{1}^{-\sfrac{1}{2}} E(u,v)(t)   \nonumber\\
&&-\norm{\gamma^{1/2}v}^{2}-\epsilon a_{1}^{-\sfrac{1}{2}}(\gamma v, xu). \label{0}
\end{eqnarray} 
Also, an application of the Cauchy-Schwarz inequality with the Young’s inequality implies
\begin{eqnarray}
-\epsilon a_{1}^{-\sfrac{1}{2}}(\gamma v, xu)&\leqslant&\norm{\gamma^{1/2}v}^{2}+\epsilon^{2}\frac{\gamma_{1}}{4 a_{1}}\norm{u}^{2}.\label{00}
\end{eqnarray} 
Combining \eqref{0} and \eqref{00}, we obtain 
\begin{eqnarray*}
\frac{d}{dt}\bar{E}(u,v)(t)&\leqslant& -\epsilon\left\lbrace \delta_{0}a_{1}^{-\sfrac{1}{2}}-\epsilon\frac{\gamma_{1}}{2}\right\rbrace E(u,v)(t) \\
&=&- \lambda_0 E(u,v)(t),
\end{eqnarray*} 
provided $0 < \epsilon \leq \min\left\{\frac{\;2\,\alpha\, a_{1}^{\sfrac{1}{2}}}{a_{1}+\alpha^2}, \;\frac{2 \delta_{0}}{\gamma_{1}a_{1}^{\sfrac{1}{2}}}\right\}.$\,  Here, $\lambda_0(\epsilon,\delta_0, a_1,\gamma_1) =\epsilon\left\lbrace \delta_{0}a_{1}^{-\sfrac{1}{2}}-\epsilon\frac{\gamma_{1}}{2}\right\rbrace >0.$

Now, apply  Lemma~ \ref{equivalence} to arrive at 
	\begin{eqnarray*}
	\frac{d}{dt}\bar{E}(u,v)(t)+\lambda\bar{E}(u,v)(t)\leqslant 0,	
	\end{eqnarray*}
where, the decay parameter $\lambda=\frac{\lambda_0(\epsilon,\delta_0, a_1,\gamma_1)}{1+\epsilon}>0$. 
An integration  in time from $0$ to $t$ shows
	\begin{eqnarray*}
	\bar{E}(u,v)(t)&\leqslant& e^{-\lambda t}\bar{E}(u_0,v_0).
	\end{eqnarray*}
	Now, the use of  Lemma \ref{equivalence} implies
	\begin{eqnarray*}
	 {E}(u,v)(t)  &\leq& \left(\frac{1+\epsilon}{1-\epsilon}\right)\, e^{-\lambda t}\, {E}(u_0,v_0),
	\end{eqnarray*}
		and this completes the rest of the proof. 
	\end{proof}

    \begin{Rem}
    \begin{itemize}
    \item[(i)] Note that when $\gamma \to 0$ and $\alpha>0$ the decay behavior holds with the decay rate becomes $\lambda=\frac{\epsilon}{1+\epsilon}\; \delta_0 \;a_1^{-1/2}.$
    
   \item[(ii)] In case, $a_x \geq 0$, then $\delta= a_0$ and $\delta_0=a_0.$ 
   
   \item[(iii)] Moreover, when $a(x) =1,$ we derive the same decay rate as in \cite{liu2020new}.
    \end{itemize}
    \end{Rem}
    
 \begin{Rem} \label{Remark 2.1}
	Throughout this paper, we assume that  $a+x a_x(x)\geq \delta>0.$ However, we may replace this assumption by the condition $|a_x(x)|\leq M$  only, where $M>0$ is a positive constant. Below, we briefly indicate the corresponding exponential decay behavior of the solution to the continuous problem.

In \eqref{210} using $|a_x(x)|\leq M$ and
\begin{eqnarray*}
-\epsilon a_{1}^{-\sfrac{1}{2}}(\gamma v, xu)&\leqslant&\frac{1}{2}\norm{\gamma^{1/2}v}^{2}+\epsilon^{2}\frac{\gamma_{1}}{2 a_{1}}\norm{u}^{2},
\end{eqnarray*}
we obtain
\begin{eqnarray*}
\frac{d}{dt}\bar{E}(u,v)(t)&\leqslant& -\left\lbrace \alpha-\frac{\epsilon }{2a_{1}^{\sfrac{1}{2}}}\Big( a(1)+\alpha^{2}\Big) \right\rbrace |v(1,t)|^{2}-\epsilon a_{0}a_{1}^{-\sfrac{1}{2}}E(u,v)(t)+\frac{\epsilon M}{2a_{1}^{\sfrac{1}{2}}}\norm{v}^{2}\\
&&-\frac{1}{2}\norm{\gamma^{1/2}v}^{2}+\epsilon^2\gamma_{1}E(u,v)(t)     \\
&\leqslant& -\left\lbrace \alpha-\frac{\epsilon }{2a_{1}^{\sfrac{1}{2}}}\Big( a(1)+\alpha^{2}\Big) \right\rbrace |v(1,t)|^{2}-\epsilon\left\lbrace a_{0}a_{1}^{-\sfrac{1}{2}}-\epsilon\gamma_{1}\right\rbrace E(u,v)(t)\\
&& \qquad +\left(Ma_{1}^{-\sfrac{1}{2}}\epsilon-\gamma_{0}\right) \frac{1}{2}\norm{v}^{2}.
\end{eqnarray*} 
\item[(i)] \textbf{$\gamma>0$} : By considering,\, $0 <  \epsilon < \min\left\lbrace \frac{2\,\alpha\,a_{1}^{\sfrac{1}{2}}}{2\,a_{1}+\alpha^2},\;\frac{a_{0}}{\gamma_{1}\,a_{1}^{\sfrac{1}{2}}},\frac{\gamma_{0}a_{1}^{\sfrac{1}{2}}}{M} \right\rbrace \,$, we arrive at
 \begin{eqnarray*}
\frac{d}{dt}\bar{E} (u, v)(t)&\leqslant& -\epsilon\left\lbrace a_{0}a_{1}^{-\sfrac{1}{2}}-\epsilon\gamma_{1}\right\rbrace E(u,v)(t) \nonumber\\
    &=&- \tilde\lambda_0(\epsilon,a_0, a_1,\gamma_1) E(u,v)(t), 
\end{eqnarray*}
where \;$\tilde\lambda_0(\epsilon,a_0, a_1,\gamma_1)~=~ \epsilon (a_{0}a_{1}^{-\sfrac{1}{2}}-\epsilon\gamma_{1})>0$.

\item[(ii)] $\gamma_{0}\longrightarrow0\; \text{and}\; a_{0}>M$ :
When $0 <  \epsilon < \min\left\lbrace \frac{2\,\alpha\,a_{1}^{\sfrac{1}{2}}}{2\,a_{1}+\alpha^2},\;\frac{a_{0}-M}{\gamma_{1}\,a_{1}^{\sfrac{1}{2}}} \right\rbrace \,$, we obtain
 \begin{eqnarray*}
\frac{d}{dt}\bar{E}(u, v)(t)&\leqslant& -\epsilon\left\lbrace (a_{0}-M)a_{1}^{-\sfrac{1}{2}}-\epsilon\gamma_{1}\right\rbrace E(u,v)(t) \nonumber\\
    &=&- \tilde\lambda_1(\epsilon,a_0, a_1,\gamma_1, M) E(u,v)(t), 
\end{eqnarray*}
where \;$\tilde\lambda_1(\epsilon,a_0, a_1,\gamma_1, M)~=~ \epsilon \left\{(a_{0}-M)a_{1}^{-\sfrac{1}{2}}-\epsilon\gamma_{1}\right\}>0$.

The exponential decay of the energy follows from the arguments presented in the proof of Theorem \ref{thm1}. The uniform exponential decay analysis for semi-discrete and fully discrete schemes can then be carried out considering a similar approach adopted in this remark, when $|a_x|\leq M,$ without using  $a+x a_x(x)\geq \delta>0.$
	\end{Rem}		
	
\noindent	
Below, we discuss the decay property of the higher-order energy. By differentiating the equation \eqref{eq2.1a}-\eqref{eq2.1b}  $k$-times in the temporal direction to obtain $u^{(k)}$ and $v^{(k)}$ as
	\begin{subequations}\label{eq2.1HD}
    \begin{eqnarray}
   v^{(k)}_{t}(x,t) - u^{(k)}_{x}(x,t)+\gamma v^{(k)}(x,t) &=& 0,\;\; x\in I,\, t>0\label{eq2.1aHD}\\ 
    \beta u^{(k)}_{t}(x,t)&=&v^{(k)}_{x}(x,t),\label{eq2.1bHD}  \\ 
    v^{(k)}(0,t) ~=~0, \;\;\; u^{(k)}(1,t) + \alpha v^{(k)}(1,t) &=& 0,\label{eq2.1cHD}\\
	u^{(k)}(x,0) ~=~ u^{(k)}_{0}(x) \;\; \mbox{and} \;\;  v^{(k)}(x,0) &=& v^{(k)}_{1}(x),\;\;x\in I.\label{eq2.1dHD}
	\end{eqnarray}
    \end{subequations}

	The energy of the higher order system \eqref{eq2.1HD} ${E}(u^{(k)},v^{(k)})(t)$ is given by 
	$${E}(u^{(k)},v^{(k)})(t)= \frac{1}{2} \left\lbrace \norm{\beta^{1/2} u^{(k)}}^2 + \norm{v^{(k)}}^2\right\rbrace . $$
	
	Note that we need to calculate $u^{(k)}_0(x)$ and $v^{(k)}_1(x)$ successively using  \eqref{eq2.1aHD}-\eqref{eq2.1bHD} at $t=0$. 

	\begin{Teor}\label{t1-k}
		For $0 < \epsilon < \min\left\lbrace 1,\; \frac{2\,\alpha a_{1}^{\sfrac{1}{2}}}{a_{1}+\alpha^2},\;\frac{2 \delta_{0}}{\gamma_{0} a_{1}^{\sfrac{1}{2}}} \right\rbrace $, the following exponential decay rates for the higher order energy ${E}(u^{(k)},v^{(k)})(t)$ given by \eqref{Energy1} hold
		\begin{align*}
			E(u^{(k)},v^{(k)})(t) \leq \left(\frac{1+\epsilon}{1-\epsilon}\right) \, e^{-\lambda t} \, {E}(u_0^{(k)},v_0^{(k)}).
		\end{align*}
	\end{Teor}
	\begin{proof} 
		Just by considering $u$ and $v$ in place of $u^{(k)}$ and $v^{(k)}$ respectively in \eqref{eq2.1HD} and giving the same explanations as in the proof of Theorem \ref{thm1}, we complete the rest of the proof.
	\end{proof}
\begin{Rem}
    The regularity results needed for the convergence analyses of semidiscrete and completely discrete approximations can be derived from Theorem ~\ref{t1-k} with exponential decay.
\end{Rem}

	\section{Semidiscrete FDM scheme}\label{s:3}
   This section is on a finite difference scheme to approximate in the spatial variable and related uniform exponential decay estimate of the numerical approximations.

	In order to motivate the finite difference scheme in spatial direction, consider a partition of the interval $[0, 1]$:
    \begin{align*}
	\Pi_N = \left\{0 = x_0 < x_1 < x_2< \cdots<x_{j}=jh< \cdots < x_N < x_{N+1} = 1\right\},
	\end{align*}
	with uniform mesh size $h=\frac{1}{N+1}.$
	
	Let ${U}_{j}(t)\;\text{and}\; {V}_{j}(t),$ are the discrete approximations of the continuous solutions $u(x,t)$\;and\; $v(x,t)$ at $x=x_j$, respectively for $j=0, 1,  \cdots, N+1$ at the grid points. Now, we start discretizing the system \eqref{eq2.1} by approximating the spatial derivatives by a finite difference operator and the average operator as defined below:
\begin{align*}
\delta_{x}{ U}_{j+\frac{1}{2}}(t) =\frac{{U}_{j+1}(t)-{U}_{j}(t)}{h}\;\;\;\;\mbox{and}\;\;\;
{U}_{j+\frac{1}{2}}(t)=\dfrac{{U}_{j+1}(t)+{U}_{j}(t)}{2}.
\end{align*}	
The semi-discrete finite difference scheme of the system \eqref{eq2.1} is to seek $(U_{j+\frac{1}{2}}, V_{j+\frac{1}{2}})$ for $j=0,1,\cdots,N$ satisfying
\begin{subequations}\label{eq3.1}
\begin{eqnarray}
\beta_{j+\frac{1}{2}}{U}^{'}_{j+\frac{1}{2}}(t)-\delta_{x}{V}_{j+\frac{1}{2}}(t)=0,\\
{V}^{'}_{j+\frac{1}{2}}(t)-\delta_{x}{U}_{j+\frac{1}{2}}(t)+\gamma_{j+\frac{1}{2}}{V}_{j+\frac{1}{2}}(t)=0,\\
{V}_{0}(t)=0,\;\;\;{U}_{N+1}(t)+\alpha{V}_{N+1}(t)=0,\\
{U}_{j}(0)=U_{j}^{0},\;\;\;{V}_{j}(0)=V_{j}^{0},\;\;\; j=0, 1, \cdots , N,
\end{eqnarray}
\end{subequations}	
where  $U_j^0=u_{0}(x_{j})$ and $V_j^0=v_{0}(x_{j}).$

The discrete $\ell^2_h$ space consists of all vectors  $Z=\{Z_{j+\frac{1}{2}}\}_{j=0}^{N},\;V=\{V_{j+\frac{1}{2}}\}_{j=0}^{N}$ with the inner-product and the norm, respectively as
\begin{align*}
<Z, V>_{\ell_h^2}= h \sum_{j=0}^{N} {Z}_{j+\frac{1}{2}}\;
{V}_{j+\frac{1}{2}}\;\;\;\;\mbox{and}\;\;\;
\norm{{Z}}_{\ell^2_{h}}=\left( h\sum_{j=0}^{N}{U}_{j+\frac{1}{2}}^{2}\right)^{\sfrac{1}{2}}.
\end{align*}	 
Set the weighted discrete $\ell^2_h$ norm as 
\begin{align*}
\norm{\beta^{\sfrac{1}{2}}{U}(t)}_{l_{h}^{2}}=\left( h\sum_{j=0}^{N}\beta_{j+\frac{1}{2}} {U}_{j+\frac{1}{2}}^{2}\right)^{\sfrac{1}{2}}.
\end{align*}	
Now, define the discrete energy $E_{h}(U, V)(t)$ for $U(t), V(t)\in\ell^2_h$ as
\begin{equation}\label{DEnergy}
E_{h}(U, V)(t)=\frac{1}{2}\left\lbrace \left\|\beta^{\sfrac{1}{2}}{U}(t)\right\|_{\ell_{h}^{2}}^{2}+\left\|{V}(t)\right\|_{\ell_{h}^{2}}^{2}\right\rbrace.
\end{equation}  
	
\begin{Lem}\label{Lem3.1}
For the functions $ U^1=\{U^1_{j+\frac{1}{2}}\}_{j=0}^{N}, \;U^2=\{U^2_{j+\frac{1}{2}}\}_{j=0}^{N}, \;U^3=\{U^3_{j+\frac{1}{2}}\}_{j=0}^{N},\;U^4=\{U^4_{j+\frac{1}{2}}\}_{j=0}^{N}\,\in\ell^2_h$ and with notation
\begin{align*}
< \delta_x U^1(t), U^2(t)>_{\ell^2_h} =
h\sum_{j=0}^{N}\delta_{x}\left( {U}^{1}_{j+\frac{1}{2}}(t)\right) {U}^{2}_{j+\frac{1}{2}}(t),    
\end{align*}
the following summation by parts formulas hold:
\begin{eqnarray}
&& < \delta_x U^1(t), U^2(t)>_{\ell^2_h} + < \delta_x U^2(t), U^1(t)>_{\ell^2_h}
={U}^{1}_{N+1}{U}^{2}_{N+1}-{U}^{1}_{0}{U}^{2}_{0}, \label{SBP2}
\\
&& \sum_{\substack{k=1}}^{3} < \delta_x U^k(t),  \prod_{\substack{l=1\\ l\ne k}}^{3} U^{l}(t)>_{\ell^2_h}
= \prod_{\substack{l=k}}^{3} {U}_{N+1}^k 
-\prod_{\substack{k=1}}^{3}{U}_0^k
-\frac{h^2}{4} \prod_{k=1}^3 <\delta_x {U}^{k},1 >_{\ell^2_h}
,\qquad\qquad  \label{SBP3}
 \\
&& \sum_{\substack{k=1}}^{4} <\delta_{x}  {U}^{k}(t), \prod_{\substack{l=1\\ l\ne k}}^{4}{U}^{l}(t)>_{\ell^2_h} =\prod_{\substack{l=k}}^{4} {U}_{N+1}^k 
-\prod_{\substack{k=1}}^{4}{U}_0^k 
-\frac{h^2}{4} \sum_{k=1}^4 <{U}^{k}(t),\prod_{\substack{l=1\\ l\ne k}}^{4}\delta_x {U}^l>_{\ell^2_h}.\label{SBP4} 
\end{eqnarray}
\end{Lem}
\begin{proof} While the proof of \eqref{SBP2}  follows directly using summation by parts, the proof of  \eqref{SBP3}  is given in Liu and Guo \cite[page number 2261]{liu2020new}. Therefore, we briefly present the proof of \eqref{SBP4} below. Now expand the  $j+\frac{1}{2}$ term in the discrete inner-product  on the left-hand side of \eqref{SBP4} as
\begin{eqnarray*}
&&\sum_{k=1}^{4}
\left\lbrace \delta_x U_{j+\frac{1}{2}}^k
\prod_{\substack{l=1\\l\ne k}}^{4} U^{l}_{j+\frac{1}{2}}
\right\rbrace
=\frac{1}{8h} \sum_{k=1}^{4}
\left\lbrace\left(U_{j+1}^k-U_j^k\right)
\prod_{\substack{l=1\\l\ne k}}^{4}
\left(U_{j+1}^l+U_j^l\right)\right\rbrace\\
&=& \frac{1}{2h}  \left\lbrace \prod_{k=1}^{4} U_{j+1}^k - \prod_{k=1}^{4} U_j^k\right\rbrace + \frac{1}{4h}\left(\sum_{k=1}^{4}
U_{j}^{k}\prod_{\substack{l=1\\l\ne k}}^{4} U_{j+1}^l
-\sum_{k=1}^{4} U_{j+1}^{k}\prod_{\substack{l=1\\l\ne k}}^{4} U_{j}^l\right) \\
&=&  \frac{1}{h}\left\lbrace \prod_{k=1}^{4} U_{j+1}^k - \prod_{k=1}^{4} U_j^k\right\rbrace -
\frac{h^2}{4}\sum_{k=1}^{4}\left\lbrace U_{j+\frac{1}{2}}^k
\prod_{\substack{l=1\\l\ne k}}^{4} \delta_x U_{j+\frac{1}{2}}\right\rbrace.
\end{eqnarray*}
Now, multiply by $h$, sum up over $j$  from $j=0$ to $N$, and then use the discrete inner product to complete the rest of the proof.
\end{proof}

\subsection{Uniform exponential decay of semi-discrete Energy}
This subsection examines the uniform decay behavior of the semi-discrete energy.
\begin{Lem}\label{derivativeE1}
 The discrete energy $E_{h}(U, V)(t)$ satisfies
\begin{align*}
		\frac{d}{dt} {E}_{h}(U, V)(t) = -\alpha |{ V}_{N+1}(t)|^{2}-\left\|\gamma^{\sfrac{1}{2}}{V}(t)\right\|_{\ell_{h}^{2}}^{2} ,  
	\end{align*}
\end{Lem}
\begin{proof}
Differentiating $E_{h}(U, V)(t)$ with respect to t,
\begin{equation*}
\frac{d}{dt}E_{h}(U, V)(t)=<\beta U(t), U^{'}(t)>_{\ell_h^2} +<V(t), V^{'}(t)>_{\ell_h^2} .
\end{equation*}
Substituting the governing system equations \eqref{eq3.1}, it follows that 
\begin{eqnarray*}
\frac{d}{dt}E_{h}(U, V)(t)&=&<\delta_x U(t), V(t)>_{\ell_h^2}+<U(t), \delta_x V(t)>_{\ell_h^2}-\left\|\gamma^{\sfrac{1}{2}}{V}(t)\right\|_{\ell_{h}^{2}}^{2}.
\end{eqnarray*}
From the summation by parts formula for two functions \eqref{SBP2} and by use of boundary conditions, we arrive at
\begin{eqnarray*}
\frac{d}{dt}E_{h}(U, V)(t)&=&{U}_{N+1}(t){V}_{N+1}(t)-\norm{\gamma V}_{l_{h}^{2}}^{2}\\
&=&-\alpha{V}^{2}_{N+1}(t)-\norm{\gamma V}_{l_{h}^{2}}^{2},
\end{eqnarray*}
and this completes the rest of the proof.
\end{proof}

For $\epsilon >0$, define the modified discrete energy as
	\begin{align}\label{MDEnergy1}
		{\bar{E}_{h}}(U, V)(t) &=  {E}_{h}(U, V)(t) + \epsilon a_{1}^{-\sfrac{1}{2}} \, \Phi_{h}(U, V)(t),
	\end{align}
	where $\Phi_{h}(U, V)(t) =<x U(t), V(t)>_{\ell_h^2}.$
    	
\begin{Lem}\label{equivalence1}
The Modified discrete energy\; $\bar{E}_{h}(U, V)(t)$ \;given by \eqref{MDEnergy1} is equivalent to the discrete energy $E_{h}(U, V)(t)$ given by \eqref{DEnergy}, \;i.e. there exists  an \;$0<\epsilon<1$ such that
		\begin{align*}
			(1-\epsilon)\, {E}_{h}(U, V)(t) \leq  {\bar{E}}_{h}(t)  \leq (1+\epsilon) \, 
            {E}_{h} (U,V)(t).
		\end{align*}
\end{Lem}
\begin{proof}
 Now, applying the Cauchy-Schwarz inequality and Young’s inequality, it follows that
		\begin{eqnarray}
			|\Phi_{h}(U, V)(t)| &\leq & h\sum_{j=0}^{N}\left|{U}_{j+\frac{1}{2}}\right|\left|{V}_{j+\frac{1}{2}}\right| \nonumber\\
			&\leq & \frac{a_{1}^{\sfrac{1}{2}}}{2}\;\left\lbrace \norm{\beta^{\sfrac{1}{2}}{U}(t)}_{l_{h}^{2}}+\norm{{V}(t)}_{l_{h}^{2}}\right\rbrace \nonumber \\
			&=& a_{1}^{\sfrac{1}{2}}\;{E}_{h}(U, V)(t). \label{phi1}
		\end{eqnarray}	
Following \eqref{phi1}, we arrive at:
		$$(1-\epsilon)\,	{E}_{h}(U, V)(t) \leq  \bar{E}_{h}(U, V)(t)  \leq (1+\epsilon) \, {E}_{h}(U, V)(t).$$	
		which completes the proof of the lemma.
\end{proof}	
	
	\begin{Lem}\label{derivativePhi1}
	The auxiliary function \;$\Phi_{h}(U, V)(t)$ satisfies 
	\begin{eqnarray*}
\frac{d}{dt}\Phi_{h}(U, V)(t)&=&\frac{1}{2}\left( a_{N+1}+\alpha^{2}\right) {V}_{N+1}^{2}-\frac{1}{2}  \norm{{(a\beta)}^{\sfrac{1}{2}}{U}(t)}_{l_{h}^{2}}^{2}-\frac{1}{2} \norm{{a}^{\sfrac{1}{2}}{V}(t)}^{2}_{l_{h}^{2}}  \nonumber \\
&&-\frac{h^{2}}{8}\norm{{\delta_{x}U}(t)}_{l_{h}^{2}}^{2}+I_1(a,V)+I_2(a,V)+I_3(a,V)+I_4(a,V)+I_5(U,V)
\end{eqnarray*}
where,
\begin{eqnarray}
\left\{
\begin{aligned}
I_1(a,V) ~&=~ -\frac{1 }{2}<x\delta_{x}(a), \left(V(t)\right)^2>_{\ell_h^2},\qquad\quad\;\;\,
 I_2(a,V)~=~ -\frac{h^2 }{8}<x\delta_{x}(a), \left(\delta_{x}V(t)\right)^2>_{\ell_h^2}, \\
 I_3(a,V)~&=~-\frac{h^{2}}{4}<V(t)\delta_{x}(a), \delta_{x}V(t)>_{\ell_h^2},\qquad
I_4(a,V) ~=~ -\frac{h^2}{8}\norm{{a}^{\sfrac{1}{2}}{\delta_{x}V}(t)}_{l_{h}^{2}}^{2},\\
I_5(U, V) ~&=~-<\gamma U(t), xV(t)>_{\ell_h^2}. \label{allI}
\end{aligned}
\right.
\end{eqnarray}
\end{Lem}
\begin{proof}
Differentiating $\Phi_{h}(U, V)(t)$ with respect to $t,$ we obtain
\begin{equation*}
\frac{d}{dt}\Phi_{h}(U, V)(t)=<xU^{'}(t), V(t)>_{\ell_h^2} + <xU(t), V^{'}(t)>_{\ell_h^2}.
\end{equation*}
A use of  \eqref{eq3.1} shows 
\begin{eqnarray}
\frac{d}{dt}\Phi_{h}(t)&=&<a\delta_x V(t), xV(t)>_{\ell_h^2}+<\delta_x U(t), xU(t)>_{\ell_h^2}-<\gamma U(t), xV(t)>_{\ell_h^2}.\label{eq3.12}
\end{eqnarray}
Applying the summation by parts formula for three functions \eqref{SBP3} with  $U^1$, $U^2$ and $U^3$ replaced by $x$, $U$ and $U,$ respectively, and then using boundary conditions, we obtain 
\begin{eqnarray*}
&&\norm{{U}(t)}_{l_{h}^{2}}+2<\delta_x U(t), xU(t)>_{\ell_h^2}
=x_{N+1}{U}_{N+1}^{2}-\frac{1}{4}\norm{\delta_{x}U(t)}^{2}_{\ell_h^2}.\nonumber
\end{eqnarray*}
Hence,
\begin{eqnarray}
&& <\delta_x U(t), xU(t)>_{\ell_h^2}=-\frac{1}{2}\norm{{U}(t)}_{l_{h}^{2}}+\frac{1}{2}\alpha^{2}{V}_{N+1}^{2}
-\frac{h^{2}}{8}\norm{\delta_{x}U(t)}^{2}_{\ell_h^2}.\label{eq3.10}
\end{eqnarray}
Similarly, applying the summation by parts formula for four functions \eqref{SBP4} with  $U^1$, $U^2$, $U^3$, and $U^4$ replaced by $a$, $x$, $V$, and $V,$ respectively, and then using boundary conditions, we  find that
\begin{eqnarray}
 <a\delta_x V(t), xV(t)>_{\ell_h^2}
 &=&-\frac{1}{2}\norm{a^{\sfrac{1}{2}}V(t)}_{\ell_h^2}^{2}
 +\frac{1}{2}a_{N+1}{V}_{N+1}^{2} \nonumber\\
 && -\frac{h^{2}}{4} <V(t)\delta_{x}(a), \delta_{x}V(t)>_{\ell_h^2}-\frac{1}{2}<x\delta_{x}(a), V^{2}(t)>_{\ell_h^2} \nonumber
 \\
 && \quad -\frac{h^{2}}{8}<x\delta_{x}(a), \left(\delta_{x}V(t)\right)^{2}>_{\ell_h^2} 
-\frac{h^2}{8}\norm{{a}^{\sfrac{1}{2}}{\delta_{x}V}(t)}_{l_{h}^{2}}^{2} .
\label{eq3.11}
\end{eqnarray}
Combining \eqref{eq3.12}, \eqref{eq3.10} and \eqref{eq3.11}, we arrive at the desired estimate and hence this completes the proof of the lemma.
\end{proof}

\begin{Lem}\label{EnergyDecay1}
Assume $a+xa_x \geq \delta>0$. Then, for $0 <  \epsilon \leq \min\left\{\frac{\;2\,\alpha\, a_{1}^{\sfrac{1}{2}}}{a_{1}+\alpha^2}, \;\frac{2 \delta_0^{'}}{\gamma_{1}a_{1}^{\sfrac{1}{2}}}\right\}$\, and the boundary damping parameter $\alpha >0$, the modified discrete energy \, $\bar{E}_{h}(U, V)(t)$ given by \eqref{MDEnergy1} satisfies
	\begin{eqnarray*}
	\frac{d}{dt}\bar{E}_{h}(U, V)(t)&\leqslant& -\lambda_0(\epsilon, \delta_0^{'}, a_1,\gamma_1) E_{h}(U, V)(t)    
	\end{eqnarray*}
	where \;$\lambda_0(\epsilon, \delta_0^{'}, a_1, \gamma_1)~=~ \epsilon (\delta_0^{'}a_{1}^{-\sfrac{1}{2}}-\epsilon\frac{\gamma_{1}}{2})>0$.
\end{Lem}
\begin{proof} From Lemma \ref{derivativeE1} and Lemma \ref{derivativePhi1}, it follows that
\begin{eqnarray}
  \frac{d}{dt}\bar{E}_{h}(U, V)(t)&= &\frac{d}{dt}E_{h}(U, V)(t)+\epsilon\, a_{1}^{-\sfrac{1}{2}}\frac{d}{dt}\Phi_{h}(U, V)(t) \nonumber \\
&=& -\left\lbrace \alpha-\frac{\epsilon }{2a_{1}^{\sfrac{1}{2}}}\Big( a_{N+1}+\alpha^{2}\Big) \right\rbrace |V_{N+1}|^{2}-\epsilon a_{0}a_{1}^{-\sfrac{1}{2}} \frac{1}{2}\norm{{\beta}^{\sfrac{1}{2}}U(t)}^{2}_{\ell_h^2} \nonumber\\
 && \quad -\frac{\epsilon }{a_{1}^{\sfrac{1}{2}}}\frac{h^{2}}{4}<V(t)\delta_{x}(a), \delta_{x}V(t)>_{\ell_h^2}-\frac{\epsilon }{2a_{1}^{\sfrac{1}{2}}}<a+x\delta_{x}(a), V^{2}(t)>_{\ell_h^2}
 \nonumber \\
 && \quad\quad -\frac{\epsilon }{a_{1}^{\sfrac{1}{2}}}\frac{h^{2}}{8}<a+x\delta_{x}(a), \left(\delta_{x}V(t)\right)^{2}>_{\ell_h^2}  
-\frac{\epsilon }{a_{1}^{\sfrac{1}{2}}}<\gamma U(t), xV(t)>_{\ell_h^2}
 \nonumber \\
&& \quad\quad\quad -\norm{\gamma^{\sfrac{1}{2}}{V}(t)}_{\ell_{h}^{2}}^{2}-\frac{\epsilon }{a_{1}^{\sfrac{1}{2}}}\frac{h^2}{8}\norm{{a}^{\sfrac{1}{2}}{\delta_{x}V}(t)}_{l_{h}^{2}}^{2}-\frac{\epsilon }{a_{1}^{\sfrac{1}{2}}}\frac{h^{2}}{8}\norm{\delta_{x}U(t)}^{2}_{\ell_h^2}. \label{devEhbar}
\end{eqnarray}

As $a(x)+xa_x\geq\delta>0,$  and non-positive terms can be omitted in the subsequent estimates and we arrive at
\begin{eqnarray}
  \frac{d}{dt}\bar{E}_{h}(U, V)(t)
&\leqslant& -\left\lbrace \alpha-\frac{\epsilon }{2a_{1}^{\sfrac{1}{2}}}\Big( a_{N+1}+\alpha^{2}\Big) \right\rbrace |V_{N+1}|^{2}-\epsilon a_{0}a_{1}^{-\sfrac{1}{2}} \frac{1}{2}\norm{{\beta}^{\sfrac{1}{2}}U(t)}^{2}_{\ell_h^2} \nonumber\\
 &&
 -\frac{\epsilon \delta}{2a_{1}^{\sfrac{1}{2}}}\norm{V^{2}(t)} _{\ell_h^2}-\norm{\gamma^{\sfrac{1}{2}}{V}(t)}_{\ell_{h}^{2}}^{2}
 +\frac{\epsilon }{a_{1}^{\sfrac{1}{2}}}\left\{I_3(a,V)+I_5(U,V)\right\}.
\label{A}
\end{eqnarray}
An application of the Cauchy-Schwarz inequality with Young’s inequality implies
\begin{eqnarray}
\frac{\epsilon}{a_{1}^{\sfrac{1}{2}}}I_5(U,V)~=~-\frac{\epsilon}{a_{1}^{\sfrac{1}{2}}}<\gamma U(t), xV(t)>_{\ell_h^2}
&\leq & h\,\sum_{j=0}^{N} \,\Big|\frac{\epsilon\gamma_{j+\frac{1}{2}}^{\sfrac{1}{2}}}{a_{1}^{\sfrac{1}{2}}} {U}_{j+\frac{1}{2}}(t)\Big|\Big|\gamma^{\frac{1}{2}}_{j+\frac{1}{2}}{V}_{j+\frac{1}{2}}(t)\Big| \nonumber\\
&\leq & \norm{\gamma^{\sfrac{1}{2}}V(t)}^{2}_{\ell_h^2}
+ \,\frac{\epsilon^{2}\gamma_{1}}{2} \,E(U, V)(t).\label{gamma}
\end{eqnarray}
Since $|\delta_x a(x)|\leq M$, the Cauchy-Schwarz inequality with the Young’s inequality yields
\begin{eqnarray}
\frac{\epsilon}{a_{1}^{\sfrac{1}{2}}}I_3(a,V)~=~-\frac{\epsilon}{a_{1}^{\sfrac{1}{2}}}\frac{h^2}{4}
<\delta_x a(x)V(t),\,\delta_x V(t)>_{\ell_h^2}
&\leq &\frac{\epsilon}{a_{1}^{\sfrac{1}{2}}}\frac{Mh^2}{4}|<V(t),\,\delta_x V(t)>|_{\ell_h^2} \nonumber
\\
&\leq &\frac{\epsilon}{a_{1}^{\sfrac{1}{2}}}\frac{Mh^2}{8}\left\{\|V(t)\|_{\ell_h^2}^2
+\|\delta_x V(t)\|_{\ell_h^2}^2\right\}. \label{eq 3.15}
\end{eqnarray}
Now, from Lemma \ref{derivativeE1},\;  Lemma \ref{derivativePhi1}\;, \;\eqref{gamma}	and \eqref{eq 3.15}, we rewrite it as  
\begin{eqnarray}
\frac{d}{dt}\bar{E}_{h}(U, V)(t) 
&\leqslant& -\left\lbrace \alpha- \frac{\epsilon}{2}a_{1}^{-\sfrac{1}{2}}\left(a_{N+1}+\alpha^2\right) \right\rbrace {V}_{N+1}^{2} -\frac{\epsilon a_0}{2a_1^{1/2}}
\left\|\beta^{1/2}U(t)\right\|_{\ell_h^2}^{2}
-\frac{\epsilon\delta}{2a_1^{1/2}}
\left\|V(t)\right\|_{\ell_h^2}^{2}
\nonumber \\
&& \;\; -\frac{\epsilon\delta}{2a_1^{1/2}}h^2
\left\|\delta_xV(t)\right\|_{\ell_h^2}^{2}+\frac{\epsilon^2\gamma_1}{2}
E_h(U,V)(t)+\frac{\epsilon M}{8a_1^{1/2}}h
\left\|V(t)\right\|_{\ell_h^2}^{2}
+\frac{\epsilon M}{8a_1^{1/2}}h^3
\left\|\delta_xV(t)\right\|_{\ell_h^2}^{2} . \nonumber 
 \end{eqnarray}
Now, choose $0<h_0<1$ sufficiently small such that for $<h\leq h_0$, $\frac{Mh}{4}\leq\delta_1,\; 0<\delta_1<\delta.$ Set $0 <  \epsilon < \min\left\{\frac{2\,\alpha\,a_{1}^{-\sfrac{1}{2}}}{2\,a_{1}+\alpha^2},\;\frac{2a_{0}}{\gamma_{1}\,a_{1}^{\sfrac{1}{2}}} \right\} \,$, there holds
 \begin{eqnarray}
\frac{d}{dt}\bar{E}_{h}(U, V)(t)&\leqslant&-\frac{\epsilon a_0}{2a_1^{1/2}}
\left\|\beta^{1/2}U(t)\right\|_{\ell_h^2}^{2}
-\frac{\epsilon(\delta-\delta_1)}{2a_1^{1/2}}
\left\|V(t)\right\|_{\ell_h^2}^{2}
-\frac{\epsilon(\delta-\delta_1)}{2a_1^{1/2}}h^2
\left\|\delta_xV(t)\right\|_{\ell_h^2}^{2}\nonumber\\
&&+\frac{\epsilon^2\gamma_1}{2}
E_h(U,V)(t)\nonumber
\end{eqnarray}
Again by considering $\; \delta_0^{'}=\min\left\{a_0, \delta-\delta_1)\right\}$, as we 
 \begin{eqnarray}
\frac{d}{dt}\bar{E}_{h}(U, V)(t)&\leqslant&
-\epsilon\left\{\frac{\delta_0^{'}}{a_1^{1/2}}-\frac{\epsilon\gamma_1}{2}\right\}
E_h(U,V)(t) \nonumber\\
&=&- \lambda_0 E(u,v)(t), \label{3.18}
\end{eqnarray}
where $\lambda_0(\epsilon, \delta_0^{'}, a_1,\gamma_1) =\epsilon\left\lbrace \delta_0^{'}a_{1}^{-\sfrac{1}{2}}-\epsilon\frac{\gamma_{1}}{2}\right\rbrace >0.$ This completes the rest of the proof.
\end{proof}

\begin{Teor}\label{thm2}
	For $0 < \epsilon < \min\left\lbrace 1,\; \frac{2\,\alpha\,a_{1}^{-\sfrac{1}{2}}}{\,a_{1}+\alpha^2},\;\frac{2\delta_0^{'}}{\gamma_{1}\,a_{1}^{\sfrac{1}{2}}} \right\rbrace \,$ and boundary damping parameter $\alpha >0$, the following exponential decay rates for the discrete energy ${E}_{h}(U, V)(t)$ given by \eqref{Energy1} hold
		\begin{align*}
			E_{h}(U, V)(t) \leq \left(\frac{1+\epsilon}{1-\epsilon} \right)\, \exp^{-\lambda_{1} t} \, {E}_{h}(U, V)(0).
		\end{align*}
        with $\lambda_{1}(\epsilon, \delta_0^{'}, a_1,\gamma_1) =\frac{\lambda_0}{1+\epsilon} $
	\begin{proof}
		
Again, from Lemma \ref{equivalence1} and Lemma \ref{EnergyDecay1}
	\begin{eqnarray*}
	\frac{d}{dt}\bar{E}_{h}(U, V)(t)+\lambda_{0}\bar{E}_{h}(U, V)(t)\leqslant 0	
	\end{eqnarray*}
	where, the decay parameter $\lambda_{0}(\epsilon, \delta_0^{'}, a_1,\gamma_0)>0$,  provided $0 < \epsilon \leq \min\left\{\frac{\;2\,\alpha\, a_{1}^{\sfrac{1}{2}}}{a_{1}+\alpha^2}, \frac{2 \delta_0^{'} }{\gamma_1 a^{1/2}}\right\}.$\,   After taking integration from $0$ to $t$, we obtain
	\begin{eqnarray*}
	 {E}_{h}(U, V)(t)  &\leq& \left(\frac{1+\epsilon}{1-\epsilon} \right)\,\exp^{-\lambda_{1} t}\, {E}_{h}(U, V)(0).
	\end{eqnarray*}
		This completes the proof. 
	\end{proof}
	\end{Teor}	

\begin{Rem}
\begin{itemize}
    \item[(i)]  Even in the absence of internal damping, i.e., when $\gamma= 0$ with $\alpha>0,$ the semi-discrete scheme exhibits exponential decay behavior with its rate $\lambda_1=\frac{\epsilon}{1+\epsilon}\;\delta_0^{'}a_1^{-1/2}.$ 
    
\item[(ii)] In case, $a_x(x)\geq 0$, then $a(x)$ is non-decreasing, which implies that $\delta_x a_{j+\frac12}=\frac{a_{j+1}-a_j}{h}\geq 0$ and 
 $\delta=a_0.$
 
\item[(iii)] Note that for the special case $a(x)= 1$, the obtained decay rate agrees with the corresponding semi-discrete decay rate in \cite{liu2020new}.  
\end{itemize}
\end{Rem}

\begin{Rem}\label{Rem 3.2}
     In the semi-discrete analysis, the assumption $ a (x) +xa_x (x) \ geq\delta$ can also be relaxed. More precisely, it is sufficient to impose the boundedness condition $|a_x(x)|\leq M,$ where $M>0$ is a constant. Under this assumption, we sketch an exponential decay estimate for the semi-discrete energy below.

When $|a_x(x)|\leq M,$ then, by the mean value theorem, there exists a $x^*_j\in (x_j, x_{j+1})$ such that
$a_x(x^*_j)=\delta_x a_{j+\frac12}.$ Using \eqref{devEhbar} and
$|\delta_x a_{j+\frac12}|\leq M,$1 note that
\begin{eqnarray}
  \frac{d}{dt}\bar{E}_{h}(U, V)(t)
&\leqslant& -\left\lbrace \alpha-\frac{\epsilon }{2a_{1}^{\sfrac{1}{2}}}\Big( a_{N+1}+\alpha^{2}\Big) \right\rbrace |V_{N+1}|^{2}-\epsilon a_{0}a_{1}^{-\sfrac{1}{2}} E_h(U, V)(t) -\norm{\gamma^{\sfrac{1}{2}}{V}(t)}_{\ell_{h}^{2}}^{2}
\nonumber\\
 && +\frac{\epsilon }{a_{1}^{\sfrac{1}{2}}}\left\{I_1(a,V)+I_2(a,V)+I_3(a,V)+I_4(a,V)+I_5(U,V)\right\} \label{main}
\end{eqnarray}
\item[(i)]\textbf{$\gamma>0$} :
Using the bound $|\delta_x a|\leq M$, we obtain the following estimate
\begin{eqnarray*}
&&\frac{\epsilon }{a_{1}^{\sfrac{1}{2}}}\left\{I_1(a,V)+I_2(a,V)+I_3(a,V)\right\}\\
&=&-\frac{\epsilon}{8a_{1}^{\sfrac{1}{2}}}h
\sum_{j=0}^{N}
x_{j+\frac12}\delta_x a_{j+\frac12}
(V_{j+1}+V_j)^2-\frac{\epsilon}{8a_{1}^{\sfrac{1}{2}}}h
\sum_{j=0}^{N}
x_{j+\frac12}\delta_x a_{j+\frac12}
(V_{j+1}-V_j)^2\nonumber \\
&&-\frac{\epsilon}{8a_{1}^{\sfrac{1}{2}}}h^2
\sum_{j=0}^{N}
\delta_x a_{j+\frac12}
(V_{j+1}^2-V_j^2) \nonumber \\
 &=&-\frac{\epsilon}{4a_{1}^{\sfrac{1}{2}}}h
\sum_{j=0}^{N}
x_{j+\frac12}\delta_x a_{j+\frac12}
({V_{j+1}}^2+{V_j}^2)-\frac{\epsilon}{8a_{1}^{\sfrac{1}{2}}}h^2
\sum_{j=0}^{N}
\delta_x a_{j+\frac12}
(V_{j+1}^2-V_j^2) \nonumber\\
&=&-\frac{\epsilon}{4a_1^{1/2}}h^2
\sum_{j=0}^{N}
\delta_x a_{j+\frac12}
\left\{
\left(j+\frac12\right)
\left(V_{j+1}^2+V_j^2\right)
+\frac12\left(V_{j+1}^2-V_j^2\right)
\right\}\nonumber\\
&=&-\frac{\epsilon}{4a_1^{1/2}}h^2
\sum_{j=0}^{N}
\delta_x a_{j+\frac12}
\left\{
\left(j+1\right)
V_{j+1}^2+jV_j^2
\right\}\\
 &\leqslant&\frac{M\epsilon}{4a_1^{1/2}}h^2
\sum_{j=0}^{N}\left(j+1\right)\left\{V_{j+1}^2+V_j^2\right\} ~\leqslant~\frac{M\epsilon}{4a_1^{1/2}}h
\sum_{j=0}^{N}x_{j+1}\left(V_{j+1}^2+V_j^2\right)~\leqslant~\frac{M\epsilon}{4a_1^{1/2}}h
\sum_{j=0}^{N}\left(V_{j+1}^2+V_j^2\right)\label{R1+R3+R4}
\end{eqnarray*}
Again,
\begin{eqnarray*}
\frac{\epsilon }{a_{1}^{\sfrac{1}{2}}}    I_4(a,V)  ~\leqslant~  -\frac{\epsilon a_{0}}{a_{1}^{\sfrac{1}{2}}}\frac{h^2}{8}\norm{{\delta_{x}V}(t)}_{l_{h}^{2}}^{2}
    &=&-\frac{\epsilon a_{0}}{8a_{1}^{\sfrac{1}{2}}}h
\sum_{j=0}^{N}
\left(V_{j+1}^2+V_j^2-2V_jV_{j+1}\right) \nonumber\\
&=&-\frac{\epsilon a_{0}}{8a_{1}^{\sfrac{1}{2}}}h
\sum_{j=0}^{N}
\left(V_{j+1}^2+V_j^2\right)+\frac{\epsilon a_{0}}{4a_{1}^{\sfrac{1}{2}}}h
\sum_{j=0}^{N}
V_jV_{j+1}\label{R_2}
\end{eqnarray*}
Combing the above inequalities, omitting the non-positive terms and introducing
$\overline{M}=\max\left\{M,\frac{a_0}{2}\right\}$ we deduce that
\begin{eqnarray}
&&\frac{\epsilon }{a_{1}^{\sfrac{1}{2}}}\left\{I_1(a,V)+I_2(a,V)+I_3(a,V)+I_4(a,V)\right\}\nonumber \\
 &\leqslant&\frac{\epsilon M}{4a_1^{1/2}}h
\sum_{j=0}^{N}
(V_{j+1}^2+V_j^2)+\frac{\epsilon a_0}{4a_1^{1/2}}h
\sum_{j=0}^{N}V_jV_{j+1}\nonumber \\
 &\leqslant&\frac{\epsilon \overline{M}}{4a_1^{1/2}}h
\sum_{j=0}^{N}
(V_{j+1}+V_j)^2  ~\leqslant~\frac{\epsilon \overline{M}}{a_1^{1/2}}h
\sum_{j=0}^{N}
V_{j+\frac{1}{2}}^2~=~\frac{\epsilon \overline{M}}{a_1^{1/2}}\norm{V}^2_{\ell_h^2}
\label{R1+R2+R3+R4}
 \end{eqnarray}
An application of the Cauchy-Schwarz inequality with Young’s inequality implies
\begin{eqnarray}
\frac{\epsilon }{a_{1}^{\sfrac{1}{2}}}I_5(U,V)&\leq & \,\frac{1}{2}\norm{\gamma^{\sfrac{1}{2}}V(t)}^{2}_{\ell_h^2}
+ \epsilon^{2}\gamma_{1} \,E(U, V)(t).\label{R5}
\end{eqnarray}
From the above inequalities \eqref{main}, \eqref{R1+R2+R3+R4} and \eqref{R5}, we arrive at
\begin{eqnarray*}
  \frac{d}{dt}\bar{E}_{h}(U, V)(t)
\leqslant -\left\lbrace \alpha-\frac{\epsilon }{2a_{1}^{\sfrac{1}{2}}}\Big( a_{1}+\alpha^{2}\Big) \right\rbrace |V_{N+1}|^{2}-\epsilon \left\{a_{0}a_{1}^{-\sfrac{1}{2}}-\gamma_1\right\} E_h(U, V)(t)-\left(\frac{\gamma_0}{2}-\frac{\epsilon \overline{M}}{a_{1}^{\sfrac{1}{2}}}\right)\norm{V}^2_{\ell_h^2},
 \end{eqnarray*}
  then by considering,\, $0 <  \epsilon < \min\left\lbrace 1,\frac{2\,\alpha\,a_{1}^{\sfrac{1}{2}}}{\,a_{1}+\alpha^2},\;\frac{a_{0}}{\gamma_{1}\,a_{1}^{\sfrac{1}{2}}},\frac{\gamma_{0}a_{1}^{\sfrac{1}{2}}}{2\overline{M}} \right\rbrace \,$, we obtain the following
  \begin{eqnarray*}
  \frac{d}{dt}\bar{E}_{h}(U, V)(t)
&\leqslant& -  \tilde\mu_0(\epsilon,a_0, a_1,\gamma_1, M) E_h(U, V)(t), 
\end{eqnarray*}
where \;$\tilde\mu_0(\epsilon,a_0, a_1,\gamma_1, M)~=~ \epsilon \left\{a_{0}a_{1}^{-\sfrac{1}{2}}-\gamma_{1}\right\}>0$.
\item[(ii)] $\gamma_{0}\longrightarrow0\; \text{and}\; a_{0}>M$ :
Application of the Cauchy-Schwarz inequality with Young’s inequality implies
\begin{eqnarray*}
I_1(a,V)&\leqslant&\frac{\epsilon\,M }{2a_{1}^{\sfrac{1}{2}}}\norm{V}^2_{\ell_h^2},   \\
I_2(a,V)  &\leqslant&\frac{\epsilon\,h^2 }{8 \,a_{1}^{\sfrac{1}{2}}}\left|<x\delta_{x}(a), \left(\delta_{x}V\right)^2>_{\ell_h^2}\right|
     ~\leqslant~\frac{\epsilon\,M\,h^2 }{8a_{1}^{\sfrac{1}{2}}}\norm{\delta_{x}V}^2_{\ell_h^2}\\
  I_3(a,V)
&\leqslant &\frac{\epsilon}{a_{1}^{\sfrac{1}{2}}}\frac{Mh^2}{4}|<V(t),\,\delta_x V(t)>|_{\ell_h^2} ~\leq ~\frac{M}{8a_{1}^{\sfrac{1}{2}}}\left\{\epsilon^2\|V(t)\|_{\ell_h^2}^2
+h^4\|\delta_x V(t)\|_{\ell_h^2}^2\right\}. 
\end{eqnarray*}
We choose \;\(\epsilon\)\; satisfying $0 <  \epsilon < \min\left\lbrace 1,\frac{2\,\alpha\,a_{1}^{\sfrac{1}{2}}}{\,a_{1}+\alpha^2},\;\frac{2(a_{0}-M)}{\frac{\,M}{2}+\gamma_1a_1^{1/2}} \right\rbrace \,$ and restrict \,$h$\, to sufficiently small such that \;$h^2\leqslant\frac{\epsilon(a_0-M)}{M}$\;. Using above inequalities and equation \eqref{gamma} we have
\begin{eqnarray*}
  \frac{d}{dt}\bar{E}_{h}(U, V)(t)
&\leqslant& -\left\lbrace \alpha-\frac{\epsilon }{2a_{1}^{\sfrac{1}{2}}}\Big(a_1+\alpha^{2}\Big) \right\rbrace |V_{N+1}|^{2}-\epsilon \left\{a_{0}a_{1}^{-\sfrac{1}{2}}-\frac{\epsilon\gamma_1}{2}\right\} E_h(U, V)(t) \\
&& \;\; +\frac{h^2}{8a_1^{1/2}}\left\{Mh^2-\epsilon(a_0-M)\right\}
\left\|\delta_xV(t)\right\|_{\ell_h^2}^{2}+\frac{\epsilon^2 M}{8a_1^{1/2}}
\left\|V(t)\right\|_{\ell_h^2}^{2}+\frac{\epsilon M}{2a_1^{1/2}}
\left\|V(t)\right\|_{\ell_h^2}^{2} ,\\
&\leqslant& -\frac{\epsilon}{a_1^{1/2}} \left\{a_{0}-\frac{\epsilon\,M}{4}-M-\frac{\epsilon\gamma_1a_1^{1/2}}{2}\right\} E_h(U, V)(t),\nonumber \\
&\leqslant& \tilde\mu_1(\epsilon,a_0, a_1,\gamma_1, M) E_h(U,V)(t), 
\end{eqnarray*}
where \;$\tilde\mu_1(\epsilon,a_0, a_1,\gamma_1, M)~=~ \frac{\epsilon}{2a_1^{1/2}} \left\{2(a_{0}-M)-\epsilon\left(\frac{\,M}{2}+\gamma_1a_1^{1/2}\right)\right\}>0$.
The exponential decay of the energy follows from the arguments presented in the proof of Theorem \ref{thm2}.
\end{Rem}    
\subsection{Error estimate of semi-discrete scheme}	
This section focuses on the error analysis of the semidiscrete approximation which preserves the uniform asymptotic behavior.

Define $\theta_{j}(t)={U}_{j}(t)-u(x_j,t)$\; and \;$\eta_{j}(t)={V}_{j}(t)-v(x_j,t).$  
Now, the error equations can be written  as:
\begin{subequations}\label{ErrorEqn}
\begin{eqnarray}
\beta_{j+\frac{1}{2}}\theta^{'}_{j+\frac{1}{2}}(t)-\delta_{x}\,\eta_{j+\frac12}(t)~=~\mathcal{A}_{j+\frac{1}{2}}(t)\\
\eta^{'}_{j+\frac{1}{2}}(t)-\delta_{x}\,\theta_{j+\frac{1}{2}}(t)+\gamma_{j+\frac{1}{2}}\eta_{j+\frac12}(t)~=~\mathcal{B}_{j+\frac12}(t)\\
\eta_{0}(t)~=~0,\;\;\;
\theta_{N+1}(t)+\alpha\eta_{N+1}(t)~=~0
\end{eqnarray}	
\end{subequations}
where \; $\mathcal{A}_{j+\frac{1}{2}}(t)$\;	 and \; $\mathcal{B}_{j +\frac{1}{2}}(t)$\; are the truncation errors given by
\begin{eqnarray}
    \mathcal{A}_{j+\frac12}(t)
&=&-\beta_{j+\frac12}\left(\frac{u_t(x_{j+1},t)+u_t(x_j,t)}{2}
-u_t(x_{j+\frac12},t)\right) \nonumber\\
&& \quad +\left(\frac{v(x_{j+1},t)-v(x_j,t)}{h}-v_x(x_{j+\frac12},t)\right) \label{ErrorA}\\
\mathcal{B}_{j+\frac12}(t)
&=&-\left(\frac{v_t(x_{j+1},t)+v_t(x_j,t)}{2}
-v_t(x_{j+\frac12},t)\right) +\left(\frac{u(x_{j+1},t)-u(x_j,t)}{h}-u_x(x_{j+\frac12},t)\right) \nonumber\\
&& \quad - \gamma_{j+\frac12} \left(\frac{v(x_{j+1},t)+v(x_j,t)}{2}
-v(x_{j+\frac12},t)\right). \label{ErrorB}
\end{eqnarray}

Define the semi-discrete error energy $E_{h}(\theta, \eta)(t)$\; as
\begin{equation}\label{EEnergy}
E_{h}(\theta, \eta)(t)= \frac{1}{2}\;\left\lbrace \left\|\beta^{\sfrac{1}{2}} \theta(t)\right\|_{l_{h}^{2}}^{2}+\left\|{\;\cal \eta}(t)\right\|_{l_{h}^{2}}^{2}\right\rbrace.
\end{equation}

\begin{Lem}\label{derivativeE2}
 The semi-discrete energy given by \eqref{EEnergy} satisfies
\begin{align*}
		\frac{d}{dt} E_{h}(\theta, \eta)(t) = -\alpha |\eta_{N+1}(t)|^{2}-\left\|\gamma^{\sfrac{1}{2}}{\;\cal \eta}(t)\right\|_{l_{h}^{2}}^{2}+ 
        <{\mathcal{A}}(t), \theta(t)>_{\ell_h^2}+<{\mathcal{B}}(t), \eta(t)>_{\ell_h^2}
	\end{align*}
\end{Lem}
\begin{proof}
Differentiating $E_{h}(\theta, \eta)(t)$ with respect $t$, we arrive at
\begin{equation*}
\frac{d}{dt}E_{h}(\theta, \eta)(t)=<\beta\theta(t), \theta^{'}(t)>_{\ell_h^2}+<\eta(t), \eta^{'}(t)>_{\ell_h^2}
\end{equation*}
Now, substituting \eqref{eq3.1}, it follows that
\begin{eqnarray*}
\frac{d}{dt}E_{h}(\theta, \eta)(t)&=& <\delta_{x}\eta(t), \theta(t)>_{\ell_h^2}+<{\mathcal{A}}(t), \theta(t)>_{\ell_h^2}+<\eta(t), \delta_{x}\theta(t)>_{\ell_h^2}\\
&&- \left\|\gamma^{\sfrac{1}{2}}{\;\cal \eta}(t)\right\|_{l_{h}^{2}}^{2} +< \mathcal{B}(t), \eta(t) >_{\ell_h^2}.
\end{eqnarray*}
From the summation by parts formula for two functions \eqref{SBP2} and by use of boundary conditions, we find that
\begin{eqnarray*}
\frac{d}{dt}E_{h}(\theta, \eta)(t)
&=&-\alpha{\cal V}^{2}_{N+1}(t)-\left\|\gamma^{\sfrac{1}{2}}{\;\cal \eta}(t)\right\|_{l_{h}^{2}}^{2}+<{\mathcal{A}}(t), \theta(t)>_{\ell_h^2}+<{\mathcal{B}}(t), \eta(t)>_{\ell_h^2}.
\end{eqnarray*}
This  concludes proof.
\end{proof}

For $\epsilon >0$, define the modified semi-discrete energy
	\begin{align}\label{MEEnergy}
		{\bar{E}_{h}}(\theta, \eta)(t) &=  {E}_{h}(\theta, \eta)(t) + \epsilon\,a_{1}^{-\sfrac{1}{2}} \, \Phi_{h}(\theta, \eta)(t),
	\end{align}
	where\; $\Phi_{h}(\theta, \eta)(t) = <\eta(t), x\theta(t)>_{\ell_h^2}.$	
\begin{Lem}\label{equivalence3}
The modified semi-discrete energy\; $\bar{E}_{h}(\theta, \eta)(t)$ \;given by \eqref{MEEnergy} is equivalent to the semi-discrete energy $E_{h}(\theta, \eta)(t)$ given by \eqref{EEnergy}, i.e., $\exists$\; an \;$0<\epsilon<1$, such that
\begin{align*}
		(1-\epsilon) \, E_h(\theta, \eta)(t) \leq  {\bar E}_h(\theta, \eta)(t) \leq (1+\epsilon) \, E_h(\theta, \eta)(t).
	\end{align*}
\end{Lem}	
\begin{proof}
By the same arguments as in the Lemma \ref{equivalence1}, and using
\begin{eqnarray}
			|\Phi_{h}(\theta, \eta)(t)|
			&\leq &  a_{1}^{\sfrac{1}{2}}\;{E}_{h}(\theta, \eta)(t). \label{phi3}
		\end{eqnarray}
		this proof follows in an analogous manner.
\end{proof}
	\begin{Lem}\label{derivativePhi2}
	 The auxiliary function \;$\Phi_{h}(\theta, \eta)(t)$ satisfies the following inequality:
     \begin{eqnarray*}
\frac{d}{dt}\Phi_{h}(\theta, \eta)(t)&=&\frac{1}{2}\left( a_{N+1}+\alpha^{2}\right) {\cal \eta}_{N+1}^{2}-\frac{1}{2} \left\|{(a\beta)}^{\sfrac{1}{2}} \theta(t)\right\|_{l_{h}^{2}}^{2}-\frac{1}{2} \left\|{{(a)}^{\sfrac{1}{2}} \eta}(t)\right\|_{l_{h}^{2}}^{2} \nonumber
 \\
&&-\frac{h^{2}}{8}\norm{{\delta_{x}U}(t)}_{l_{h}^{2}}^{2}+I_1(a,\eta)+I_2(a,\eta)+I_3(a,\eta)+I_4(a,\eta)+I_5(\theta,\eta)\\
&& + <xa, \mathcal{A}(t)\eta(t)>_{\ell_h^2}+<x, \mathcal{B}(t)\theta(t)>_{\ell_h^2},
\end{eqnarray*}
where, \,$I_1(a,\eta),\, I_2(a,\eta),\, I_3(a,\eta),\, I_4(a,\eta),\, I_5(\theta,\eta)$\, are as defined in \eqref{allI}
\end{Lem}
\begin{proof}
Differentiating $\Phi_{h}(\theta, \eta)(t)$ with respect to $t$ to obtain 
\begin{equation*}
\frac{d}{dt}\Phi_{h}(\theta, \eta)(t)=<x\theta^{'}(t), \eta(t)>_{\ell_h^2} + <x\theta(t), \eta^{'}(t)>_{\ell_h^2}
\end{equation*}
Substituting  \eqref{ErrorEqn}, we arrive at
\begin{eqnarray*}
\frac{d}{dt}\Phi_{h}(\theta, \eta)(t)&=&<a\delta_x \eta(t), x\eta(t)>_{\ell_h^2}+<\delta_x \theta(t), x\theta(t)>_{\ell_h^2}-<\gamma \theta(t), x\eta(t)>_{\ell_h^2}
\nonumber\\
&&+<xa, \mathcal{A}(t)\eta(t)>_{\ell_h^2}+<x, \mathcal{B}(t)\theta(t)>_{\ell_h^2}
\end{eqnarray*}
Continuing similarly to the proof of Lemma \ref{derivativePhi1}, we establish the desired result. This completes the rest of the proof.
\end{proof}

\begin{Lem} \label{EEnergyDecay}
	For $0 < \epsilon \leq \min\left\lbrace\frac{\;2\,\alpha\, a_{1}^{\sfrac{1}{2}}}{a_{1}+\alpha^2}, \frac{2 \delta^{'}_{0} }{\gamma_1 a^{1/2}}\right\rbrace$\, and boundary damping parameter $\alpha >0$, the modified discrete energy $\bar{E}_{h}(t)$ given by \eqref{MEEnergy} holds:
	\begin{equation*}
	\frac{d}{dt}\bar{E}_{h}(\theta, \eta)(t)~\leqslant~ -\Lambda (\epsilon,\gamma_{0}, \delta^{'}_{0}, a_{1}) E_{h}(\theta, \eta)(t)+ R(t),
	\end{equation*}
	where
	\begin{eqnarray*}	 
	\Lambda (\epsilon,\gamma_{1}, \delta^{'}_{0}, a_{1})&=&\epsilon\left\lbrace \delta^{'}_{0}a_{1}^{-\sfrac{1}{2}}-\epsilon\frac{\gamma_{1}}{2}-2\epsilon\right\rbrace\nonumber  \\
	R(t)&=&\left(1+\frac{1}{\epsilon^2}\right)\frac{a_{1}}{2}\norm{\mathcal{A}(t)}_{\ell_h^2}^2
+\left(1+\frac{1}{\epsilon^2}\right)\frac{1}{2}\norm{\mathcal{B}(t)}_{\ell_h^2}^2.	
\end{eqnarray*}
\end{Lem}

\begin{proof}
Proceeding as in the Lemma \ref{EnergyDecay1}, we make use of equations \eqref{gamma}, \eqref{eq 3.15} and the conditions $a(x)+xa_x\geq\delta>0,$ to establish  
\begin{eqnarray}
\frac{d}{dt}\bar{E}_{h}(U, V)(t)  
&\leqslant& -\left\lbrace \alpha- \frac{\epsilon}{2}a_{1}^{-\sfrac{1}{2}}\left(a_{N+1}+\alpha^2\right) \right\rbrace {\eta}_{N+1}^{2} -\frac{\epsilon a_0}{2a_1^{1/2}}
\left\|\beta^{1/2}\theta(t)\right\|_{\ell_h^2}^{2}
-\frac{\epsilon(\delta-\delta_1)}{2a_1^{1/2}}
\left\|\eta(t)\right\|_{\ell_h^2}^{2}
\nonumber\\
&&-\frac{\epsilon(\delta-\delta_1)}{2a_1^{1/2}}h^2
\left\|\delta_x\eta(t)\right\|_{\ell_h^2}^{2}+\frac{\epsilon^2\gamma_1}{2}
E_h(\theta,\eta)(t)-\frac{\epsilon}{a_{1}^{\sfrac{1}{2}}}<xa, \mathcal{A}(t)\eta(t)>_{\ell_h^2} \nonumber  
\\
&&\quad -\frac{\epsilon}{a_{1}^{\sfrac{1}{2}}}<x, \mathcal{B}(t)\theta(t)>_{\ell_h^2}+<{\mathcal{A}}(t), \theta(t)>_{\ell_h^2}+<{\mathcal{B}}(t), \eta(t)>_{\ell_h^2}.\qquad
 \end{eqnarray}
An application of the Cauchy-Schwarz inequality and the Young’s inequality shows
\begin{eqnarray}
\left|-\frac{\epsilon}{a_{1}^{\sfrac{1}{2}}}<xa, \mathcal{A}(t)\eta(t)>_{\ell_h^2}\right|&\leqslant&\frac{\epsilon^2}{2}
\norm{\eta(t)}_{\ell_h^2}^2
 +\frac{a_{1}}{2}\norm{\mathcal{A}(t)}_{\ell_h^2}^2.\label{2}\\
\left|-\frac{\epsilon}{a_{1}^{\sfrac{1}{2}}}<x, \mathcal{B}(t)\theta(t)>_{\ell_h^2}\right|&\leqslant&\frac{\epsilon^2}{2}
\norm{\beta^{1/2}\theta(t)}_{\ell_h^2}^2
+\frac{1}{2}\norm{\mathcal{B}(t)}_{\ell_h^2}^2.\label{3}\\
\left|<{\mathcal{A}}(t), \theta(t)>_{\ell_h^2}\right|    &\leqslant& a_{1}^{1/2} \left(\epsilon  
\norm{\beta^{1/2}\theta(t)}_{\ell_h^2}\right)
\left(\frac{1}{\epsilon}\norm{\mathcal{A}(t)}_{\ell_h^2} \right)  \nonumber\\  &\leqslant&\frac{\epsilon^2}{2}
\norm{\beta^{1/2}\theta(t)}_{\ell_h^2}^2
+\frac{1}{\epsilon^2}\frac{a_{1}}{2}\norm{\mathcal{A}(t)}_{\ell_h^2}^2.\label{4}\\
\left|<{\mathcal{B}}(t), \eta(t)>_{\ell_h^2}\right|  &\leqslant&  \left(\epsilon 
\norm{\eta(t)}_{\ell_h^2}\right)
\left(\frac{1}{\epsilon}\norm{\mathcal{B}(t)}_{\ell_h^2} \right)  \nonumber\\
&\leqslant&\frac{\epsilon^2}{2}
\norm{\eta(t)}_{\ell_h^2}^2
    +\frac{1}{2\,\epsilon^2}\norm{\mathcal{B}(t)}_{\ell_h^2}^2.\label{5}
 \end{eqnarray}
Again, from Lemma \ref{derivativeE2},\;  Lemma \ref{derivativePhi2}\;,  \eqref{2}, \eqref{3} and \eqref{4}, we derive 
\begin{eqnarray}
\frac{d}{dt}\bar{E}_{h}(\theta, \eta)(t)  
&\leqslant&-\left\lbrace \alpha- \frac{\epsilon}{2}a_{1}^{-\sfrac{1}{2}}\left(a_{N+1}+\alpha^2\right) \right\rbrace {\eta}_{N+1}^{2}   -\epsilon\left\{ \, \delta^{'}_{0}\,a_{1}^{-\sfrac{1}{2}}-\frac{\gamma_{1}\epsilon}{2}-2\epsilon \right\}
E_{h}(\theta, \eta)(t) \nonumber
 \\
&& +\left(1+\frac{1}{\epsilon^2}\right)\frac{a_{1}}{2}\norm{\mathcal{A}(t)}_{\ell_h^2}^2
+\left(1+\frac{1}{\epsilon^2}\right)\frac{1}{2}\norm{\mathcal{B}(t)}_{\ell_h^2}^2 \nonumber
\end{eqnarray}
As \, $0 <  \epsilon < \min\left\lbrace \frac{2\,\alpha\,a_{1}^{-\sfrac{1}{2}}}{a_{1}+\alpha^2},\;\frac{2 \delta^{'}_{0} }{a_{1}^{\sfrac{1}{2}}(\gamma_1+4)} \right\rbrace \,$, we arrive at 
 \begin{eqnarray}
\frac{d}{dt}\bar{E}_{h}(\theta, \eta)(t)&\leqslant& -\epsilon\left\lbrace \delta^{'}_{0}a_{1}^{-\sfrac{1}{2}}-\epsilon\left(\frac{\gamma_{1}}{2}+2\right)\right\rbrace E_h(\theta,\eta)(t) \nonumber\\
&=& - \Lambda (\epsilon,\gamma_{1}, \delta^{'}_{0}, a_{1}) E_h(\theta,\eta)(t)+ R(t) \label{eq:4.14}
\end{eqnarray}	
and this concludes the rest of the proof.
\end{proof}
Below, we discuss estimates of truncation errors, whose proof is  given using Taylor's expansion in the Appendix ~\ref{lem:TError}.
\begin{Lem}\label{TError}(On truncation errors). Let us assume $u, v \in L^\infty(0,\, T;\, H^3(I))$ and $u_{t} \in L^\infty(0,\, T;\,H^2(I)).$ Then there holds
\begin{eqnarray*}
    \|\mathcal{A}\|_{\ell_h^2}^2&\leq& h^4
\left\{\frac{\|\beta\|_{\infty}^2}{24}\|u_{txx}(t)\|_{L^2(I)}^2
+\frac{1}{160}\|v_{xxx}(t)\|_{L^2(I)}^2\right\}, \\
\|\mathcal{B}\|_{\ell_h^2}^2 &\leq& h^4
\left\{\frac{1}{16}\|u_{txx}(t)\|_{L^2(I)}^2
+\frac{3}{320}\|u_{xxx}(t)\|_{L^2(I)}^2
+\frac{\|\gamma\|_{\infty}^2}{16}\|v_{xx}(t)\|_{L^2(I)}^2\right\}.
\end{eqnarray*}  
\end{Lem}

Below, we present the main theorem of this section. 
\begin{Teor}\label{thm3}
	Let $u, v \in L^\infty(0,\, T;\, H^3(I))$ and $u_{t} \in L^\infty(0,\, T;\,H^2(I)).$ Then for\; $0 < \epsilon < \min\left\lbrace 1,\; \frac{2\,\alpha \,a_{1}^{\sfrac{1}{2}}}{a_{1}+\alpha^2},\;\frac{2 \delta^{'}_{0} }{a_{1}^{\sfrac{1}{2}}(\gamma_1+4)} \right\rbrace $ and boundary damping parameter $\alpha >0$, the following exponential decay rates for the semi-discrete energy ${E}_{h}(t)$ given by \eqref{Energy1} holds
		\begin{eqnarray*}
E_h(\theta, \eta)(t)
&\leq&\left(\frac{1+\epsilon}{1-\epsilon}\right)\exp^{-\lambda_{1}t} E_h(\theta, \eta)(0)+\,C \,\frac{1+\epsilon^{2}}{\epsilon^{2}(1-\epsilon)} \, \frac{h^4}{\lambda-\lambda_{1}}\exp^{-\lambda_{1}t}, \qquad\forall t\in[0, \infty),
\end{eqnarray*}
where $\lambda_{1}(\epsilon, \gamma_0, \delta^{'}_{0}, a_1 )=\frac{\epsilon}{1+\epsilon}\left\lbrace \delta^{'}_{0}a_{1}^{-\sfrac{1}{2}}-\epsilon\frac{\gamma_{1}}{2}-2\epsilon\right\rbrace$  and $\lambda= \frac{\epsilon}{\epsilon+1}\left\lbrace \delta_{0}a_{1}^{-\sfrac{1}{2}}-\epsilon\frac{\gamma_{1}}{2}\right\rbrace $ with $\lambda-\lambda_1 >0$.
  \end{Teor}
  
	\begin{proof}
	From  Lemma \ref{equivalence3} and Lemma \ref{EEnergyDecay}, we arrive at
	\begin{eqnarray*}
	\frac{d}{dt}\bar{E}_{h}(\theta, \eta)(t)+\lambda_{1}(\epsilon, \gamma_0, \delta^{'}_{0}, a_1 )\bar{E}_{h}(t)\leqslant R(t).	
	\end{eqnarray*}
where, the decay parameter $\lambda_{1}(\epsilon, \gamma_0, \delta^{'}_{0}, a_1 )=\frac{\Lambda}{1+\epsilon}>0.$ After taking integration from $0$ to $t$,\; and using Lemma \ref{equivalence3}, we obtain
	\begin{eqnarray*}
	 &&\bar{E}_{h}(\theta, \eta)(t)  \leq \exp^{-\lambda_{1} t} \, \bar{E}_{h}(\theta, \eta)(0)+\int_{0}^{t} R(s)\exp^{\lambda_{1}(s-t)}ds.
	 \end{eqnarray*}
A use of  Lemma \ref{equivalence3} with Lemma \ref{TError} shows
	 \begin{eqnarray*}
\left(1-\epsilon\right)E_h(\theta, \eta)(t)
&\leq& \left(1+\epsilon\right)\exp^{-\lambda_1 t}E_h(\theta, \eta)(0)\\
&&+\frac{1}{2}\left( 1 + \frac{1}{\epsilon^{2}} \right)
\int_0^t\left(a_{1}\norm{\mathcal{A}(t)}_{\ell_{h}^{2}}^{2}+\norm{\mathcal{B}(t)}_{\ell_{h}^{2}}^{2}\right)\exp^{\lambda_1(s-t)}\,ds.
\end{eqnarray*}
    From the higher-order exponential decay estimates given by Theorem \ref{t1-k}, the norms appearing in $R(t)$ decay exponentially. Therefore, for some $C>0$, there holds 
    $$R(t)\leq C h^2\exp^{-\lambda t}$$ 
    and  we arrive at
\begin{eqnarray*}
E_h(\theta, \eta)(t)
&\leq&\left(\frac{1+\epsilon}{1-\epsilon}\right)\exp^{-\lambda_{1}t} E_h(\theta, \eta)(0) +\,C \,\frac{1+\epsilon^{2}}{\epsilon^{2}(1-\epsilon)} \, h^4\exp^{-\lambda_{1}t}\int_0^t
\exp^{-(\lambda-\lambda_{1})s} \, ds  
\\
&\leq&\left(\frac{1+\epsilon}{1-\epsilon}\right)\exp^{-\lambda_{1}t} E_h(\theta, \eta)(0)+\,C \,\frac{1+\epsilon^{2}}{\epsilon^{2}(1-\epsilon)} \, h^4\,\frac{\exp^{-\lambda_{1}t}}{\lambda-\lambda_{1}}\left\{1-\exp^{-(\lambda-\lambda_{1})t}\right\}.
\end{eqnarray*}
Since, $1-\exp^{-(\lambda-\lambda_{1})t}\leq 1,$ and $\lambda-\lambda_{1}>0 \;\text{as} \;\delta^{'}_{0}\leq\delta_{0},$\; the desired exponential decay estimate follows, and this completes the proof. 
	\end{proof}

\begin{Teor}\label{thm4}
Let $(u, v)$ be the solution of the problem \eqref{eq2.1} and further, let $(U_{j+\frac{1}{2}}, V_{j+\frac{1}{2}})$ be the solution of semi-discrete problem \eqref{eq3.1}. If the initial conditions of the system \eqref{eq3.1} are exact and initial discrete energy $E_{h}(U,V)(0)$ converges to initial continuous energy $E(u,v)(0)$ as $h\longrightarrow 0,$\; then
\begin{equation*}
    \left|E_h(U,V)(t)-E(u,v)(t)\right|
\leq
\left|E_h(U,V)(0)-E(u,v)(0)\right|
+\alpha C h^{\frac32}t^{\frac12}
+\gamma C h^2
\end{equation*}
and the semi-discrete energy $E_{h}(U,V)(t)$ converges to the continuous energy $E(u,v)(t)$ uniformly as $h\to 0.$
\begin{proof}
    From Lemma \ref{derivativeE} and Lemma \ref{derivativeE1}, we  write:
    \begin{eqnarray*}
 E(u,v)(t)-E(u,v)(0)=-\alpha\int_{0}^{t}|v(1,s)|^2\,ds-\gamma\int_{0}^{t} \left(\int_{0}^{1}|v(x,s)|^2 \,dx\right)ds,       \\
E_{h}(U,V)(t)-E_{h}(U,V)(0)= -\alpha\int_{0}^{t}|V_{N+1}(s)|^2\,ds -\gamma\int_{0}^{t} \left(h\sum_{j=0}^{N}V_{j+\frac{1}{2}}^{2}(s)\right)ds.
    \end{eqnarray*}
    and consequently,
    \begin{eqnarray}
        \left|E_h(U,V)(t)-E(u,v)(t)\right|
&\leq & \left|E_h(U,V)(0)-E(u,v)(0)\right| + \alpha\int_{0}^{t} \Big| |V_{N+1}(s)|^2-|v(1,s)|^2 \Big|\,ds \nonumber \\
&&+\gamma\int_{0}^{t} \left| h\sum_{j=0}^{N}|V_{j+\frac12}(s)|^2
-\int_{0}^{1}|v(x,s)|^2\,dx\right|\,ds \label{I1+I2}
    \end{eqnarray}
Using 
 \begin{eqnarray*}       
\int_{0}^{t}\left(|V_{N+1}(s)|^2-|v(1,s)|^2\right)\,ds &\leq&
\left(\int_{0}^{t}|V_{N+1}(s)-v(1,s)|^2\,ds\right)^{\frac12}
\left(\int_{0}^{t}|V_{N+1}(s)+v(1,s)|^2\,ds\right)^{\frac12}  \\
\text{and}\qquad\frac{h}{2}\left|V_{N+1}(t)-v(1,t)\right|^2
&\leq& \frac{h}{2}\sum_{j=0}^{N}\left|\eta_{j+\frac{1}{2}}\right|^2
~\leq ~E_h(\theta, \eta)(t) ~\leq~ Ch^4,
\end{eqnarray*}
in \eqref{I1+I2}, we obtain
 \begin{eqnarray}
\alpha \left|\int_{0}^{t}\left|V_{N+1}(s)\right|^2-\left|v(1,s)\right|^2\,ds\right|
\leq \alpha C h^{\sfrac{3}{2}}t^{\sfrac{1}{2}}\left[\left( \int_0^t\left|V_{N+1}(s)\right|^2\,ds
+\int_0^t\left|v(1,s)\right|^2\,ds\right)\right]^{\frac{1}{2}}.   \label{4.17}
\end{eqnarray}
Again, from Lemma \ref{derivativeE} and Lemma \ref{derivativeE1}, we now arrive at
\begin{align*}
\int_0^t |v(1,s)|^2\,ds\leq \frac{E(u,v)(0)}{\alpha},\qquad\int_0^t |V_{N+1}(s)|^2\,ds
\leq \frac{E_h(U,V)(0)}{\alpha}.
\end{align*}
Therefore,  the \eqref{4.17} implies
\begin{align}\label{I1}
\alpha \int_{0}^{t}\left(|V_{N+1}(s)|^2-|v(1,s)|^2\right)\,ds &\leq C h^{\sfrac{3}{2}}t^{\sfrac{1}{2}}  
\end{align}
Now, note that
\begin{align}
    \left|h\sum_{j=0}^{N} |V_{j+\frac12}(t)|^2 - \int_0^1 |v(x,t)|^2\,dx \right|
&\leq \left| h\sum_{j=0}^{N} \left[ V_{j+\frac12}(t) - \left(\frac{v(x_{j+1},t)+v(x_j,t)}{2}\right)\right]^2 \right|  \nonumber \\
&+\left| h\sum_{j=0}^{N} \left[\left(\frac{v(x_{j+1},t)+v(x_j,t)}{2}\right)^2
-\int_0^1 |v(x,t)|^2\,dx\right]\right|. \label{R1+R2}
\end{align}
By Taylor's expansion, we observe that
\begin{align}
\left|h\sum_{j=0}^{N}\left[\left(\frac{v(x_{j+1},t)+v(x_j,t)}{2}\right)^2
-\int_0^1 |v(x,t)|^2\,dx\right]\right|\leq Ch^{2}.  \label{R2}  
\end{align}
Again, we note that
\begin{eqnarray}
&&    \left|h\sum_{j=0}^{N}\left[|V_{j+\frac12}|^2-
\left(\frac{v(x_{j+1},t)+v(x_j,t)}{2}\right)^2\right]\right|   \nonumber \\
&\leq&\left\{ h\sum_{j=0}^{N}\left|V_{j+\frac12}
-\frac{v(x_j,t)+v(x_{j+1},t)}{2}\right|^2\right\}^{\sfrac12}  \times \left\{h\sum_{j=0}^{N}
\left|V_{j+\frac12}
+\frac{v(x_j,t)+v(x_{j+1},t)}{2}\right|^2\right\}^{\sfrac12}      \nonumber\\
&\leq &\left\{h\sum_{j=0}^{N}\left|\frac{\eta_j+\eta_{j+1}}{2}\right|^2\right\}^{1/2}
\left\{E_h(U,V)(t)+\frac{h}{4}\sum_{j=0}^{N}\Big(|v(x_{j+1},t)|^2+|v(x_j,t)|^2\Big)\right\}^{1/2}  \nonumber\\
&\leq&\left\{E_h(U,V)(t)\right\}^{1/2}\left\{E_h(U,V)(t)+\frac{h}{2}\sum_{j=0}^{N+1}
|v(x_j,t)|^2\right\}^{1/2}  \nonumber \\
&\leq&Ch^2\left[E_h(U,V)(t)+E(u,v)(t)\right]^{1/2}     \nonumber \\
&\leq& Ch^2  \label{R1}
\end{eqnarray}
From \eqref{R1+R2}, \eqref{R2} and \eqref{R1}, we arrive at
\begin{align}
    \gamma\int_{0}^{t} \left| h\sum_{j=0}^{N}|V_{j+\frac12}(s)|^2
-\int_{0}^{1}|v(x,s)|^2\,dx\right|\,ds \leq  Ch^2  \label{I2}
\end{align}
Substitute  \eqref{I1} and \eqref{I2} in \eqref{I1+I2} to obtain
\begin{equation*}
    \left|E_h(U,V)(t)-E(u,v)(t)\right|
\leq
\left|E_h(U,V)(0)-E(0)\right|
+\alpha C h^{\frac32}t^{\frac12}
+\gamma C h^2.
\end{equation*}
This completes the rest of the proof.
\end{proof}
\end{Teor}

\begin{Rem} \label{Remark 4.2}
If initial values are exact, by Taylor's expansion
\begin{align*}
U_{j+\frac12}=u\left(x_{j+\frac12},0\right)+O(h^2),\; 
V_{j+\frac12} = v\left(x_{j+\frac12},0\right)+ O(h^2)\; \text{and}\;\;  
A_{j+\frac12}=A\left(x_{j+\frac12}\right)+O(h^2).
\end{align*}
which ultimately implies \;$$\lim_{h\to 0} E_h(U,V)(0)=E(u,v)(0).$$

  As both the continuous energy and the semi-discrete energy tend to zero when $t\longrightarrow\infty$, \begin{align*}
    |E_h(U,V)(t)-E(u,v)(t)|\leq\sup_{0\leq t\leq T}|E_h(U,V)(t)-E(u,v)(t)|+\sup_{t\geq T}|E_h(U,V)(t)-E(u,v)(t)|<\epsilon.
\end{align*}
Therefore, this shows uniform convergence of the semi-discrete energy $E_h(U,V)(t)$ to the continuous energy $E(u,v)(t).$
\end{Rem}

\section{Fully-discrete Scheme}\label{s:4}
 This section develops the backward Euler discretization based on the finite-difference method for the problem \eqref{eq2.1} with uniform in temporal discretization, and discusses the uniform decay rate of the discrete energy and the error estimates.

 Let $\tau$ denote the time step and $t_{n}=n\tau$ be the $n^{th}$ time level. For $\{\phi^n\}_{n\geq 0}$, define the difference quotient 
 \begin{align*}
   \partial_{t}\phi^{n} =\frac{\phi^{n+1}-\phi^{n}}{\tau}.
 \end{align*}

Now, the fully discrete formulation is  to find a pair $\left\{U^{n+1}_{j+\frac{1}{2}}, V^{n+1}_{j+\frac{1}{2}} \right\}$ such that for 
\begin{subequations}\label{FDS}
\begin{align} 
&\beta_{j+\frac12}\partial_t\left(U_{j+\frac12}^{n}\right)
-\delta_x\left(V_{j+\frac12}^{n+1}\right)=0,\qquad j=1,\ldots,N,\qquad n=1,\ldots,M
\label{FDSa}\\
&\partial_t \left( V_{j+\frac12}^{n}\right)
-\delta_x\left(U_{j+\frac12}^{n+1}\right)
+\gamma_{j+\frac12}V_{j+\frac12}^{n+1}=0, \label{FDSb}  \\
&V_0^n=0,\qquad U_{N+1}^n+\alpha V_{N+1}^n=0,\qquad n=0,1,\ldots,M.
\end{align}
\end{subequations}

\subsection{Uniform exponential decay of the fully-discrete finite difference scheme}
Now, define the corresponding discrete energy $E^{n}(U, V)$ at the $n^{th}$ time level as
\begin{equation}\label{FDEnergy}
E^n_{h}(U, V)=\frac{1}{2}\left\lbrace \norm{\beta^{\sfrac{1}{2}}{U^{n}}}_{\ell_{h}^{2}}^{2}+\norm{{V}^{n}}_{\ell_{h}^{2}}^{2}\right\rbrace.
\end{equation}

Below, we discuss a property related to the difference quotient of the discrete energy.
\begin{Lem}\label{derivativeE4}
The discrete energy at the $n^{th}$ time level $E_{h}^{n}(U, V)$\;  satisfies:
\begin{align*}
\partial_t E_h^n=-\alpha\left|V_{N+1}^{n+1}\right|^2
-\norm{\gamma^{\sfrac{1}{2}}{V^{n+1}}}_{\ell_{h}^{2}}^{2}
-\frac{\tau}{2}\norm{\beta^{\sfrac{1}{2}}\partial_t{U^{n}}}_{\ell_{h}^{2}}^{2}-\frac{\tau}{2}\norm{\partial_t{V^{n}}}_{\ell_{h}^{2}}^{2}. 
\end{align*}
\end{Lem}
\begin{proof}
Multiply \eqref{FDSa} and \eqref{FDSb}, respectively,  by $hU_{j+\frac12}^{n+1}$ and  $hV_{j+\frac12}^{n+1}.$ Now, sum it up over $j$ from $j=0$ to $j=N$, use $a(a-b)=\frac{1}{2}\left\lbrace(a^{2}-b^{2})+(a-b)^{2} \right\rbrace$\, for\,$a, b \geq 0$  and then, add the resulting equations to arrive at 
\begin{align*}
&\partial_tE_h^n(U,V) +\frac{1}{2\tau}\norm{\beta^{\sfrac{1}{2}}(U^{n+1}-U^n)}_{\ell^2_{h,\beta}}^2
+\frac{1}{2\tau}\norm{V^{n+1}-V^n}_{\ell^2_h}^2 \\
&\qquad-\left\{\left\langle \delta_x V^{n+1},U^{n+1}\right\rangle_{\ell^2_h}
+\left\langle \delta_x U^{n+1},V^{n+1}\right\rangle_{\ell^2_h}\right\}
+\norm{{\gamma}^{\sfrac{1}{2}}\,V^{n+1}}_{\ell^2_h}^2=0.
\end{align*}
Then, using \eqref{SBP2} and invoking the boundary conditions, we complete the proof.
\end{proof}
For $\epsilon >0$, let us define the modified discrete energy at the $n^{th}$ time level
	\begin{align}\label{MDEnergy4}
		{\bar{E}^{n}_{h}}(U, V)&=  E^{n}_{h}(U, V) + \epsilon a_{1}^{-\sfrac{1}{2}} \, \Phi^{n}_{h}(U, V),
	\end{align}
	where\; $\Phi^{n}_{h}(U, V)=  <V^{n}(t), xU^{n}(t)>_{\ell_h^2}.$
	
    Following the approach of Lemma~\ref{equivalence1}, we can establish the following equivalence result in a similar manner.
\begin{Lem}\label{equivalence4}
The modified discrete energy\; $\bar{E}^{n}_{h}(U, V)$ \,at the $n^{th}$ time level given by \eqref{MDEnergy1} is equivalent to the discrete energy $E^{n}_{h}(U, V)$ \,at the $n^{th}$ time level given by \eqref{DEnergy}, in the sense that  for $0<\epsilon<1$, there holds
		\begin{align*}
			(1-\epsilon)\, {E}^{n}_{h}(U, V) \leq  {\bar{E}}^{n}_{h}(U, V)(U, V)  \leq (1+\epsilon) \, {E}^{n}_{h}(U, V).
		\end{align*}
\end{Lem}
	
The proof of the following Lemma is quite routine type following the technique of Lemma ~\ref{derivativePhi1}, therefore, it is given in the Appendix ~\ref{app:proof}.
	\begin{Lem}\label{derivativePhi4}
	The auxiliary function \;$\Phi^{n}_{h}(U, V)$ \,at the $n^{th}$ time level satisfies the following:
    \begin{eqnarray*}
       \partial_{t}\Phi^{n}_{h}(U, V)&=&\frac{1}{2}\left( a_{N+1}+\alpha^{2}\right) |{V}^{n+1}_{N+1}|^{2} -\frac{1}{2}
\norm{(a\beta)^{\sfrac{1}{2}}\,U^{n+1}}_{\ell_h^2}^{2}-\frac{1}{2}
\norm{(a)^{\sfrac{1}{2}}\,V^{n+1}}_{\ell_h^2}^{2}
\\
&&+I_1(a,V^{n+1})+I_2(a,V^{n+1})+I_3(a,V^{n+1})+I_4(a,V^{n+1})+I_5(U^{n+1},V^{n+1})\\
&&-\frac{h^{2}}{8}\norm{{\delta_{x}U}^{n+1}}_{l_{h}^{2}}^{2}-\tau<x\,\partial_tU^n,\partial_tV^n>_{\ell_h^2}.
\end{eqnarray*}
	\end{Lem}
    
Below, we discuss the uniform decay property of the discrete energy.
\begin{Teor}\label{thm5}
	For $0 < \epsilon < \min\left\lbrace 1,\; \frac{2\,\alpha\,a_{1}^{-\sfrac{1}{2}}}{2\,a_{1}+\alpha^2},\;\frac{2\delta^{'}_{0}}{\gamma_{1}\,a_{1}^{\sfrac{1}{2}}} \right\rbrace \,$ and boundary damping parameter $\alpha >0$, the following exponential decay rates for the discrete energy ${E}_{h}(U, V)(t)$ \,at the $n^{th}$ time level given by \eqref{Energy1} hold
    \begin{eqnarray*}
 E_h^{n+1}(U, V)	
     &\leqslant& \left(\frac{1+\epsilon}{{1-\epsilon}}\right)e^{-\epsilon_{1}t_{n+1}}E^{0}_{h}(U, V),
	\end{eqnarray*}
 where 
    \begin{eqnarray*}
    \epsilon_{1}=\frac{\log\left(1+\frac{\lambda_0\tau}{1+\epsilon}\right)}{\tau}, \;\frac{Mh}{4}\leq\delta_1,\; 0<\delta_1<\delta \;\;\text{and}\;\; \delta^{'}_{0}=\min\left\lbrace a_0, \delta-\delta_1\right\rbrace.
	\end{eqnarray*}
        
	\begin{proof}
	We note that
    \begin{align*}
        \partial_t \bar{E}_h^n=\partial_t E_h^n
+\frac{\epsilon}{a_1^{1/2}}\,\partial_t \phi_h^n.
    \end{align*}
Now, from Lemma \ref{derivativeE4} and Lemma \ref{derivativePhi4} we arrive at
\begin{eqnarray}
	 \partial_t \bar{E}_h^n	(U, V)&\leqslant& -\left\lbrace \alpha-\frac{\epsilon }{2a_{1}^{\sfrac{1}{2}}}\Big( a_{N+1}+\alpha^{2}\Big) \right\rbrace |V^{n+1}_{N+1}|^{2}-\epsilon a_{0}a_{1}^{-\sfrac{1}{2}} \frac{1}{2}\norm{{\beta}^{\sfrac{1}{2}}U^{n+1}}^{2}_{\ell_h^2} \nonumber\\
    && -\frac{1}{2}<a+x\,\delta_x (a),\,|V^{n+1}|^{2}>_{\ell_h^2}
-\frac{h^2}{8}<a+x\,\delta_x (a),\,\left(\delta_xV^{n+1}\right)^{2}
>_{\ell_h^2}\nonumber
\\
&&
-\frac{\epsilon}{a_{1}^{\sfrac{1}{2}}}\frac{h^2}{4}<V^{n+1}\delta_x \left(a\right), \delta_x V^{n+1}>_{\ell_h^2}
-\frac{\tau}{2}\norm{\beta^{1/2}\,\partial_t U^n}_{\ell_h^2}^{\,2}
-\frac{\tau}{2}\norm{\partial_t V^n}_{\ell_h^2}^{\,2}.\nonumber
\\
&&
-\frac{\epsilon}{a_{1}^{\sfrac{1}{2}}}< x U^{n+1},\gamma V^{n+1}>_{\ell_h^2}-\frac{\epsilon}{a_{1}^{\sfrac{1}{2}}}\tau<x\,\partial_tU^n,\partial_tV^n>_{\ell_h^2}
-\norm{\gamma^{\sfrac{1}{2}}{V}^{n+1}}_{\ell_{h}^{2}}^{2}\label{4.a}
\end{eqnarray}
A use of the Cauchy–Schwarz inequality with Young's inequality shows
    \begin{eqnarray}
-\,\frac{\epsilon}{a_{1}^{\sfrac{1}{2}}}\tau<x\,\partial_tU^n,\partial_tV^n>_{\ell_h^2}&\leqslant&   \frac{\tau}{2a_1}
\left\|\partial_t U^n\right\|_{\ell_h^2}^{\,2}
+\frac{\tau\varepsilon^2}{2}\left\|\partial_t V^n\right\|_{\ell_h^2}^{\,2},\nonumber\\
&\leqslant&   \frac{\tau}{2}
\left\|\beta^{1/2}\partial_t U^n\right\|_{\ell_h^2}^{\,2}
+\frac{\tau\varepsilon^2}{2}\left\|\partial_t V^n\right\|_{\ell_h^2}^{\,2}. \label{4.b}
    \end{eqnarray}
Applying similar arguments as in Lemma \ref{EnergyDecay1}, we find that
   \begin{eqnarray}
\frac{\epsilon}{a_{1}^{\sfrac{1}{2}}}I_5(U^{n+1},V^{n+1})
&\leq & \norm{\gamma^{\sfrac{1}{2}}V^{n+1}}^{2}_{\ell_h^2}
+ \,\frac{\epsilon^{2}\gamma_{1}}{2} \,E^{n+1}_{h}(U, V),\label{gamma2}
\end{eqnarray}
and
\begin{eqnarray}
\frac{\epsilon}{a_{1}^{\sfrac{1}{2}}}\frac{h^2}{4}
I_3(a,V^{n+1})
&\leq &\frac{\epsilon}{a_{1}^{\sfrac{1}{2}}}\frac{Mh^2}{8}\left\{\|V^{n+1}\|_{\ell_h^2}^2
+\|\delta_x V^{n+1}\|_{\ell_h^2}^2\right\}.  \label{4.c}
\end{eqnarray}
Using \eqref{4.b}, \eqref{gamma2} and \eqref{4.c} in \eqref{4.a}, we obtain
	\begin{eqnarray*}
	 \partial_t \bar{E}_h^n(U, V)	&\leqslant& -\left\lbrace \alpha-\frac{\epsilon }{2a_{1}^{\sfrac{1}{2}}}\Big( a_{N+1}+\alpha^{2}\Big) \right\rbrace |V^{n+1}_{N+1}|^{2}-\epsilon\left\{ \, \delta^{'}_{0}\,a_{1}^{-\sfrac{1}{2}}-\frac{\gamma_{1}\epsilon}{2}\right\}E^{n+1}_{h}(U, V)   \\
     &&-\frac{\epsilon (\delta-\delta_1)}{2 a_{1}^{1/2}}h^2\|\delta_x V^{n+1}\|_{\ell_h^2}^2-(1-\epsilon^2)\frac{\tau}{2}\left\|\partial_t V^n\right\|_{\ell_h^2}^{\,2}.
	\end{eqnarray*}
As  $0 < \epsilon < \min\left\lbrace 1,\; 
\frac{2\,\alpha\,a_{1}^{-\sfrac{1}{2}}}{2\,a_{1}+\alpha^2},\;\frac{2\delta^{'}_{0}}{\gamma_{1}\,a_{1}^{\sfrac{1}{2}}}\right\rbrace,$ we now arrive at
	\begin{eqnarray*}
	 \partial_t \bar{E}_h^n(U, V)	&\leqslant& -\epsilon\left\{ \, \delta^{'}_{0}\,a_{1}^{-\sfrac{1}{2}}-\frac{\gamma_{1}\epsilon}{2}\right\}E^{n+1}_{h}(U, V)
	\end{eqnarray*}
    and hence, a use of  Lemma \ref{equivalence4} shows
    \begin{eqnarray*}
 \bar{E}_h^{n+1}(U, V)	
     &\leqslant& \left(\frac{1}{1+\frac{\lambda_0\tau}{1+\epsilon}}\right)\bar{E}^{n+1}_{h}(U, V),\qquad\forall n=1,2,\cdots,M.
	\end{eqnarray*}
    Successively  iterating, we arrive at
     \begin{eqnarray*}
 \bar{E}_h^{n+1}(U, V)	
     ~\leqslant~ \left(\frac{1}{1+\frac{\lambda_0\tau}{1+\epsilon}}\right)\bar{E}^{n}_{h}(U, V)\leqslant\cdots&\leqslant&\left(\frac{1}{1+\frac{\lambda_0\tau}{1+\epsilon}}\right)\bar{E}^{0}_{h}(U, V)\\
     &\leqslant& e^{-(n+1) \log\left(1+\frac{\lambda_0\tau}{1+\epsilon}\right)}\bar{E}^{0}_{h}(U, V)\\
     &=& e^{-\epsilon_{1}t_{n+1}}\bar{E}^{0}_{h}(U, V),
	\end{eqnarray*}
    where 
    \begin{eqnarray*}
    \epsilon_{1}=\frac{\log\left(1+\frac{\lambda_0\tau}{1+\epsilon}\right)}{\tau}.
	\end{eqnarray*}
From Lemma \ref{equivalence4}, we derive
    \begin{eqnarray*}
 E_h^{n+1}(U, V)	
     &\leqslant& \left(\frac{1+\epsilon}{{1-\epsilon}}\right)e^{-\epsilon_{1}t_{n+1}}E^{0}_{h}(U, V),
	\end{eqnarray*}
and this completes the proof. 
	\end{proof}
\begin{Rem}
As we have seen in the semi-discrete part, when $\gamma= 0$, the fully-discrete scheme also exhibits exponential decay provided that $\alpha>0$. In that situation, the decay rate becomes
$\lambda_1=\frac{\epsilon}{1+\epsilon}\delta_0^{'}a_1^{-1/2}.$  

\end{Rem}
\begin{Rem}
     Similarly as in the semidiscrete analysis, in the fully discrete part also in place of the assumption $a(x)+xa_x(x)\geq\delta$, it is sufficient to impose the boundedness condition $|a_x(x)|\leq M,$ where $M>0$ is a constant (equivalently $|\delta_x a_{j+\frac12}|\leq M$). Under this assumption, an exponential decay estimate for the fully discrete scheme can also be established by following the arguments of Remark \ref{Rem 3.2} and employing \eqref{4.b}. Outline of this proof is given in the Appendix ~\ref{app:Rem4.2}.
\end{Rem}

\subsection{Error analysis of the fully-discrete method}	
This subsection deals with error estimates that preserve uniform decay behavior.

Let \;$\theta_{j}^{n}={U}^{n}_{j}-u(x_j,t_{n})$\; and \;$\eta^{n}_{j}={V}^{n}_{j}-v(x_j,t_{n+1})$\; be the error functions at the $n^{th}-$time level.	

Now, error equations at the $n^{th}-$time level are given as follows:
\begin{subequations}\label{FDErroreqn}
\begin{align} 
&\beta_{j+\frac12}\partial_t\left(\theta_{j+\frac12}^{n}\right)
-\delta_x\left(\eta_{j+\frac12}^{n+1}\right)=\mathcal{A}^{n+1}_{j+\frac12},\qquad j=1,\ldots,N,\qquad n=0,\ldots,M-1
\label{FDErroreqn1}\\
&\partial_t \left( \eta_{j+\frac12}^{n}\right)
-\delta_x\left(\theta_{j+\frac12}^{n+1}\right)
+\gamma_{j+\frac12}\eta_{j+\frac12}^{n+1}=\mathcal{B}^{n+1}_{j+\frac12},\qquad j=1,\ldots,N,\qquad n=0,\ldots,M-1\label{FDErroreqn2}  \\
&\eta_0^{n+1}=0,\qquad \theta_{N+1}^{n+1}+\alpha \eta_{N+1}^{n+1}=0,\qquad n=0,1,\ldots,M-1,
\end{align}
\end{subequations}
where\; $\mathcal{A}^{n+1}_{j+\frac12}$\;	 and \;$\mathcal{B}^{n+1}_{j+\frac12}$\; are the truncation errors of Taylor's expansion at the $n^{th}-$time level given by
\begin{eqnarray}
   \mathcal{A}^{n+1}_{j+\frac12}
&=&-\beta_{j+\frac12}\left\{\frac{u(x_{j+1},t_{n+1})-u(x_{j+1},t_n)}{2\tau}
+\frac{u(x_j,t_{n+1})-u(x_j,t_n)}{2\tau}
-u_t\left(x_{j+\frac12},t_n\right)\right\} \nonumber  \\
&&\qquad\,+\left\{\frac{v(x_{j+1},t_{n+1})-v(x_j,t_{n+1})}{h}
-v_x\left(x_{j+\frac12},t_n\right)\right\} \label{FDErrorA}\\
\mathcal{B}^{n+1}_{j+\frac12}
&=& -\left\{\frac{v(x_{j+1},t_{n+1})-v(x_{j+1},t_n)}{2\tau}
+\frac{v(x_j,t_{n+1})-v(x_j,t_n)}{2\tau}
-v_t\left(x_{j+\frac12},t_n\right)\right\} \nonumber  \\
&&\qquad\,+\left\{\frac{u(x_{j+1},t_{n+1})-u(x_j,t_{n+1})}{h}
-u_x\left(x_{j+\frac12},t_n\right)\right\}   \nonumber  \\
&&\qquad\,-\,\gamma_{j+\frac12}\left\{\frac{v(x_{j+1},t_{n+1})+v(x_j,t_{n+1})}{2}
-v\left(x_{j+\frac12},t_n\right)\right\}. \label{FDErrorB}
\end{eqnarray}
\end{Teor}
The corresponding discrete error energy $E_h^{n}(\theta, \eta)$ at the $n^{th}$ time level can be defined as
\begin{equation}\label{FDErrorEnergy}
E^n_{h}(\theta, \eta)=\frac{1}{2}\left\lbrace \norm{\beta^{\sfrac{1}{2}}{\theta^{n}}}_{\ell_{h}^{2}}^{2}+\norm{{\eta}^{n}}_{\ell_{h}^{2}}^{2}\right\rbrace.
\end{equation}
\begin{Lem}\label{derivativeFDErrorE}
The discrete error energy at the $n^{th}$ time level $E_{h}^{n}(\theta, \eta)$ satisfies the following
\begin{align*}
		\partial_t E_h^n=-\alpha\left|\eta_{N+1}^{n+1}\right|^2
-\norm{\gamma^{\sfrac{1}{2}}{\eta^{n+1}}}_{\ell_{h}^{2}}^{2}
-\frac{\tau}{2}\norm{\beta^{\sfrac{1}{2}}\partial_t{\theta^{n}}}_{\ell_{h}^{2}}^{2}
-\frac{\tau}{2}\norm{\partial_t{\eta^{n}}}_{\ell_{h}^{2}}^{2} \\
+<\mathcal{A}^{n+1},\theta^{n+1}>_{\ell_{h}^{2}}^{2}+<\mathcal{B}^{n+1},\eta^{n+1}>_{\ell_{h}^{2}}^{2}.
	\end{align*}
\end{Lem}
\begin{proof}
This Lemma can be established by following the same arguments as in the proof of Lemma \ref{derivativeE4}.
\end{proof}
For $\epsilon >0$, the modified discrete error energy at the $n^{th}$ time level can be defined as
	\begin{align}\label{FDMErrorEnergy4}
		{\bar{E}^{n}_{h}}(\theta, \eta)&=  E^{n}_{h}(\theta, \eta) + \epsilon a_{1}^{-\sfrac{1}{2}} \, \Phi^{n}_{h}(\theta, \eta),
	\end{align}
	where\; $\Phi_{h}(\theta, \eta)=  <\eta^{n}(t), x\theta^{n}(t)>_{\ell_h^2}.$

\begin{Lem}\label{equivalenceFDErrorE}
The modified discrete error energy\; $\bar{E}^{n}_{h}(\theta, \eta)$ \,at the $n^{th}$ time level given by \eqref{FDMErrorEnergy4} is equivalent to the discrete error energy $E^{n}_{h}(U, V)$ \,at the $n^{th}$ time level given by \eqref{FDErrorEnergy}, in the sense that  for $0<\epsilon<1$, there holds
		\begin{align*}
			(1-\epsilon)\, {E}^{n}_{h}(\theta, \eta) \leq  {\bar{E}}^{n}_{h}(\theta, \eta)  \leq (1+\epsilon) \, {E}^{n}_{h}(\theta, \eta).
		\end{align*}
\end{Lem}
\begin{proof}
    Following the same approach as in Lemma~\ref{equivalence1}, we can establish this equivalence condition in a similar manner.
\end{proof}
\begin{Lem}\label{FDErrorderivativePhi}
	The auxiliary function \;$\Phi^{n}_{h}(U, V)$ \,at the $n^{th}$ time level satisfies the following:
    \begin{eqnarray*}
       \partial_{t}\Phi^{n}_{h}(\theta, \eta)&=&\frac{1}{2}\left( a_{N+1}+\alpha^{2}\right) |{\eta}^{n+1}_{N+1}|^{2} -\frac{1}{2}
\norm{(a\beta)^{\sfrac{1}{2}}\,\theta^{n+1}}_{\ell_h^2}^{2}-\frac{1}{2}
\norm{(a)^{\sfrac{1}{2}}\,\eta^{n+1}}_{\ell_h^2}^{2}
\\
&&+I_1(a,\eta^{n+1})+I_2(a,\eta^{n+1})+I_3(a,\eta^{n+1})+I_4(a,\eta^{n+1})+I_5(\theta^{n+1},\eta^{n+1})\\
&&
-\frac{h^2}{8}\norm{\delta_x\theta^{n+1}}_{\ell_h^2}^{2}
-\tau<x\,\partial_t\theta^n,\partial_t\eta^n>_{\ell_h^2} 
+ <xa, \mathcal{A}^{n+1}\eta^{n+1}>_{\ell_h^2}+<x\theta^{n}, \mathcal{B}^{n+1}>_{\ell_h^2}.
\end{eqnarray*}
	\end{Lem}
    \begin{proof}
        The proof follows by combining the results established in proof of Lemma \ref{derivativePhi2} and Lemma \ref{derivativePhi4}
    \end{proof}
\begin{Lem} \label{FDErrorEnergyDecay}
	For $0 < \epsilon \leq \min\left\lbrace\frac{\;2\,\alpha\, a_{1}^{\sfrac{1}{2}}}{a_{1}+\alpha^2}, \frac{2 \delta^{'}_{0} }{ a^{1/2}(\gamma_1+4)}\right\rbrace$\, and boundary damping parameter $\alpha >0$, the modified discrete energy $\bar{E}_{h}(t)$ given by \eqref{MEEnergy} holds:
	\begin{equation*}
	\partial_{t}\bar{E}^{n}_{h}(\theta, \eta)~\leqslant~ -\Lambda (\epsilon,\gamma_{0}, \delta^{'}_{0}, a_{1}) E^n_{h}(\theta, \eta)+ R^{n+1},
	\end{equation*}
	where
	\begin{eqnarray*}	 
	\Lambda (\epsilon,\gamma_{1}, \delta^{'}_{0}, a_{1})&=&\epsilon\left\lbrace \delta^{'}_{0}a_{1}^{-\sfrac{1}{2}}-\epsilon\frac{\gamma_{1}}{2}-2\epsilon\right\rbrace\nonumber  \\
	R^{n+1}&=&\left(1+\frac{1}{\epsilon^2}\right)\frac{1}{2}\left\{a_{1}\norm{\mathcal{A}^{n+1}}_{\ell_h^2}^2
+\norm{\mathcal{B}^{n+1}}_{\ell_h^2}^2 \right\}.	
\end{eqnarray*}
\end{Lem}
\begin{proof}
    Using estimates of Lemma \ref{EEnergyDecay} and Theorem \ref{thm5}, we can prove that
\begin{eqnarray}
&&\partial_{t}\bar{E}^{n}_{h}(\theta, \eta) \nonumber\\
&\leqslant&-\left\lbrace \alpha- \frac{\epsilon}{2}a_{1}^{-\sfrac{1}{2}}\left(a_{N+1}+\alpha^2\right) \right\rbrace {\eta}_{N+1}^{2}   -\epsilon\left\{ \, \delta^{'}_{0}\,a_{1}^{-\sfrac{1}{2}}-\frac{\gamma_{1}\epsilon}{2}-2\epsilon \right\}
E^{n}_{h}(\theta, \eta) \nonumber\\
     &&-\frac{\epsilon (\delta-\delta_1)}{2 a_{1}^{1/2}}h^2\|\delta_x V^{n+1}\|_{\ell_h^2}^2-(1-\epsilon^2)\frac{\tau}{2}\left\|\partial_t V^n\right\|_{\ell_h^2}^{\,2}
 +\left(1+\frac{1}{\epsilon^2}\right)\frac{1}{2}\left\{a_{1}\norm{\mathcal{A}^{n+1}}_{\ell_h^2}^2
+\norm{\mathcal{B}^{n+1}}_{\ell_h^2}^2 \right\}\nonumber\\
&\leqslant&  - \Lambda (\epsilon,\gamma_{1}, \delta^{'}_{0}, a_{1}) E^{n}_h(\theta,\eta)+ R^{n+1}. 
\end{eqnarray}
This completes the proof.
\end{proof}
The following Lemma is on the estimates of truncation errors. Since the proof is based on Taylor's expansion, it is given in the Appendix~\ref{lem:FDTError}.
\begin{Lem}\label{FDTError}(On truncation errors). Let $u(t_n),v(t_n) \in H^3(I),\; u_t(t_n)\in H^2(I),\; n=0,1,\ldots,N.$ Then there holds
\begin{eqnarray*}
    \|\mathcal{A}^{n+1}\|_{\ell_h^2}^2&\leq& h^4
\left\{\frac{\|\beta\|_{\infty}^2}{12}\|u_{txx}(t_n)\|_{L^2(I)}^2
+\frac{1}{80}\|v_{xxx}(t_{n+1})\|_{L^2(I)}^2\right\} \\
&&+\,\max_{t_n\leq\, r\,\leq t_{n+1}}\tau^2\left\{ \frac{2}{3}\,C\,\|\beta\|_{\infty}^2\,\norm{u_{tt}(r)}_{H^{1}(I)}^{2}+\,8\norm{v_{xt}(r)}_{H^{1}(I)}^{2}\right\},\\
\|\mathcal{B}^{n+1}\|_{\ell_h^2}^2 &\leq& h^4
\left\{\frac{1}{8}\|v_{txx}(t_n)\|_{L^2(I)}^2
+\frac{3}{160}\|u_{xxx}(t_{n+1})\|_{L^2(I)}^2
+\frac{\|\gamma\|_{\infty}^2}{8}\|v_{xx}(t_{n+1})\|_{L^2(I)}^2\right\}  \\
&&+\;\tau^2\max_{t_n\leq\, r\,\leq t_{n+1}}\left\{ C\,\norm{v_{tt}(r)}_{H^{1}(I)}^{2}+12\,\norm{u_{xt}(r)}_{H^{1}(I)}^{2}+\,12\,\|\gamma\|_{\infty}^2\,\norm{v_{t}(r)}_{H^{1}(I)}^{2}\right\}  .
\end{eqnarray*}  
\end{Lem}

The main result of this section is stated in the following theorem.
\begin{Teor}\label{thm7}
	Let $u(t_n),v(t_n)\in H^3(I),\;\; u_t(t_n)\in H^2(I),\;\; n=0,1,\ldots,N.$ For $0 < \epsilon < \min\left\lbrace 1,\; \frac{2\,\alpha \,a_{1}^{\sfrac{1}{2}}}{a_{1}+\alpha^2},\;\frac{2 \delta^{'}_{0} }{a_{1}^{\sfrac{1}{2}}(\gamma_1+4)} \right\rbrace $ and boundary damping parameter $\alpha >0$, the following exponential decay rates for the fully-discrete error energy ${E}^{n}_{h}(\theta, \eta)$ at the $n^{th}-$level given by \eqref{FDErrorEnergy} holds
		\begin{eqnarray*}
E_h^{n}(\theta, \eta)
&\leq&\left(\frac{1+\epsilon}{1-\epsilon}\right)\exp^{-\lambda_{1}t_n} E_h^{0}(\theta, \eta)+\,\frac{C}{2\lambda_1} \,\frac{1+\epsilon^{2}}{\epsilon^{2}(1-\epsilon)} \,(h^4+\tau^2) \left\{1-\exp^{-\left(\frac{\lambda_{1}}{1-\lambda_{1}}\right)t_n}\right\}, \qquad\forall t\in[0, \infty),
\end{eqnarray*}
where $\lambda_{1}$  and $\lambda$ are as given in Theorem \ref{thm3}.
  \end{Teor}
  \begin{proof}
  Using Lemma \ref{equivalenceFDErrorE}, Lemma \ref{FDErrorEnergyDecay} and Theorem \ref{thm3}, we obtain
  \begin{align*}
      \bar{E}_h^{n+1}\leq(1-\lambda_1\tau)\bar{E}_h^n+\tau R^{n+1}
  \end{align*}
  where, $R^{n+1}$ is defined in Lemma \ref{FDErrorEnergyDecay}.
  Then, using estimates of the Lemma \ref{FDTError}, we arrive at
  \begin{align*}
      \bar{E}_h^n\leq(1-\lambda_1\tau)^n\bar{E}_h^0
+\frac{C\tau}{2}\left(1+\frac{1}{\epsilon^2}\right)\sum_{k=1}^{n}(1-\lambda_1\tau)^{n-k}(h^4+\tau^2).
  \end{align*}
Applying Lemma \ref{equivalenceFDErrorE} with the finite geometric series formula and
choosing $\tau >0$ sufficiently small such that $0 < \lambda_1 \tau < 1$, we arrive at the following estimate
\begin{align}
E_h^n\leq\left(\frac{1+\epsilon}{1-\epsilon}\right)(1-\lambda_1\tau)^n{E}_h^0
+\frac{C}{2\lambda_1(1-\epsilon)}\left(1+\frac{1}{\epsilon^2}\right)(h^4+\tau^2)
\left\{1-(1-\lambda_1\tau)^n\right\}.
\end{align}
Finally, using suitable logarithmic and exponential inequalities, we establish the desired estimate, thereby completing the proof.
\end{proof}
\begin{Rem}[Comparison with the classical condition $a(x) + x a_x(x) \ge \delta > 0$]\label{rem:comparison}
In classical multiplier analyses for variable-coefficient wave equations, coercivity of the spatial energy terms is typically enforced by assuming
\begin{equation*}
    a(x) + x a_x(x) \ge \delta > 0 \quad \text{for all } x \in [0, 1].
\end{equation*}
While this inequality permits mild variations, it restricts sharp negative gradients ($a_x(x) < 0$) and can be violated by rapidly oscillating or periodic coefficients (such as $a(x) = a_0 + \varepsilon \sin(kx)$ for large wave numbers $k$) even when the amplitude $\varepsilon$ is small.

By replacing this structural inequality with the uniform gradient bound $|a_x(x)| \le M$, our framework covers oscillatory media of arbitrary frequency and clarifies the interplay between internal damping and spatial heterogeneity:
\begin{itemize}
    \item [(i)] \emph{Strictly positive internal damping ($\gamma(x) \ge \gamma_0 > 0$):} The interior dissipation provides sufficient bulk coercivity to absorb the gradient terms involving $a_x(x)$ without requiring $a(x) + x a_x(x)$ to remain positive, allowing $M$ to be arbitrarily large (relative to $\gamma_0$).
    \item [(ii)] \emph{Vanishing internal damping ($\gamma_0 \to 0$):} When internal dissipation vanishes and stabilization relies purely on boundary damping, the smallness threshold $M < a_0$ guarantees that $a(x) + x a_x(x) \ge a_0 - M > 0$ on $[0,1]$, recovering uniform coercivity of the discrete multiplier identity independently of the mesh sizes. Moreover, as demonstrated numerically in Example \ref{ex:5.5}, uniform mesh-independent decay persists even when $M > a_0$ and $\gamma \equiv 0$, confirming that $M < a_0$ is a sufficient analytical condition arising from the choice of the linear multiplier $m(x) = x$ rather than a sharp physical threshold in one dimension.
\end{itemize}
\end{Rem}

\section{Numerical Experiments}\label{s:5}
In this section, we present a series of numerical experiments to validate our theoretical stabilization results across all structural and damping regimes analyzed in Sections \ref{s:3} and \ref{s:4}. Specifically, we examine the uniform exponential decay of the discrete energy $E_h^n$ under variations in the spatial mesh size $h$, time step $\tau$ (with fixed  ratio $\mu = \tau/h$), boundary damping parameter $\alpha$, internal damping profile $\gamma(x)$, and principal wave coefficient $a(x)$.

The backward Euler method is employed for the temporal discretization, and the resulting fully discrete scheme is written as
\begin{equation*}
\begin{aligned}
    p_j \bigl(U_j^{n+1} + U_{j+1}^{n+1}\bigr) + 2\mu \bigl(V_{j+1}^{n+1} - V_j^{n+1}\bigr) &= p_j \bigl(U_j^n + U_{j+1}^n\bigr), \\
    q_j \bigl(V_j^{n+1} + V_{j+1}^{n+1}\bigr) + 2\mu \bigl(U_{j+1}^{n+1} - U_j^{n+1}\bigr) &= \bigl(V_j^n + V_{j+1}^n\bigr),
\end{aligned}
\qquad j = 0, \dots, N-1, \quad n = 0, \dots, M-1,
\end{equation*}
where $p_j = \beta_{j+1/2}$, $q_j = 1 + \tau \gamma_{j+1/2}$, and $\mu = \tau/h$. Incorporating the discrete boundary conditions, we express the fully discrete system in the compact block-matrix form
\begin{equation*}
    A Z^{n+1} = B Z^n,
\end{equation*}
where $Z_1^n = [U_0^n, U_1^n, \dots, U_N^n]^\top \in \mathbb{R}^{N+1}$, $Z_2^n = [V_1^n, V_2^n, \dots, V_{N+1}^n]^\top \in \mathbb{R}^{N+1}$, $Z^n = [(Z_1^n)^\top, (Z_2^n)^\top]^\top \in \mathbb{R}^{2(N+1)}$, and the block matrices $A, B \in \mathbb{R}^{2(N+1) \times 2(N+1)}$ are given by
\begin{equation*}
    A = \begin{bmatrix} P & -R^\top + T \\ R & Q \end{bmatrix}, \qquad
    B = \begin{bmatrix} P & T \\ O & S \end{bmatrix}.
\end{equation*}
Here, $O \in \mathbb{R}^{(N+1)\times(N+1)}$ is the zero matrix, and the $(N+1)\times(N+1)$ submatrices are defined by
\begin{equation*}
    P = \begin{bmatrix}
        p_0 & p_0 & 0 & \cdots & 0 \\
        0 & p_1 & p_1 & \cdots & 0 \\
        \vdots & \ddots & \ddots & \ddots & \vdots \\
        0 & \cdots & 0 & p_{N-1} & p_{N-1} \\
        0 & \cdots & 0 & 0 & p_N
    \end{bmatrix}, \qquad
    S = \begin{bmatrix}
        1 & 0 & 0 & \cdots & 0 \\
        1 & 1 & 0 & \cdots & 0 \\
        0 & 1 & 1 & \ddots & \vdots \\
        \vdots & \ddots & \ddots & \ddots & 0 \\
        0 & \cdots & 0 & 1 & 1
    \end{bmatrix},
\end{equation*}
\begin{equation*}
    Q = \begin{bmatrix}
        q_0 & 0 & 0 & \cdots & 0 \\
        q_1 & q_1 & 0 & \cdots & 0 \\
        0 & q_2 & q_2 & \ddots & \vdots \\
        \vdots & \ddots & \ddots & \ddots & 0 \\
        0 & \cdots & 0 & q_N & q_N + 2\alpha\mu
    \end{bmatrix}, \qquad
    T = \begin{bmatrix}
        0 & 0 & \cdots & 0 & 0 \\
        0 & 0 & \cdots & 0 & 0 \\
        \vdots & \vdots & \ddots & \vdots & \vdots \\
        0 & 0 & \cdots & 0 & 0 \\
        0 & 0 & \cdots & 0 & -\alpha p_N
    \end{bmatrix},
\end{equation*}
and
\begin{equation*}
    R = \begin{bmatrix}
        2\mu & -2\mu & 0 & \cdots & 0 \\
        0 & 2\mu & -2\mu & \cdots & 0 \\
        \vdots & \ddots & \ddots & \ddots & \vdots \\
        0 & \cdots & 0 & 2\mu & -2\mu \\
        0 & \cdots & 0 & 0 & 2\mu
    \end{bmatrix}.
\end{equation*}

Below, we examine five test examples called   Examples~\ref{ex:5.1}--\ref{ex:5.5}, which  cover  degenerate and localized internal damping, the pure boundary-damping limit $\gamma \equiv 0$, and both $a_0 > M$ and $a_0 < M$ cases.

\begin{example}\label{ex:5.1}
We consider a spatially varying principal coefficient together with a nonnegative internal damping coefficient that vanishes at $x = 0$:
\begin{equation*}
    a(x) = 1 + x, \qquad \gamma(x) = x^2, \qquad x \in I = (0, 1).
\end{equation*}
Here, $a_0 = 1$, $a_1 = 2$, and the structural coercivity condition holds strictly with $a(x) + x a_x(x) = 1 + 2x \ge 1 =: \delta > 0$ on $\overline{I}$, while $0 = \gamma_0 \le \gamma(x) \le \gamma_1 = 1$. The initial conditions for the mixed system~\eqref{eq2.1} are prescribed as
\begin{equation*}
    u_0(x) = \sin(5x), \qquad v_0(x) = 0 \quad \text{for all } \; x \in I.
\end{equation*}
Figure~\ref{fig:ex5.1} illustrates the logarithmic decay of the discrete energy for several values of the boundary damping parameter $\alpha$ with fixed  ratios $\mu = 1$ and $\mu = 2$, confirming uniform exponential decay when $\gamma(x)$ degenerates at the boundary.
\begin{figure}[H]
        \centering
    \begin{subfigure}[b]{0.45\textwidth}
        \centering
        \includegraphics[width=\textwidth]{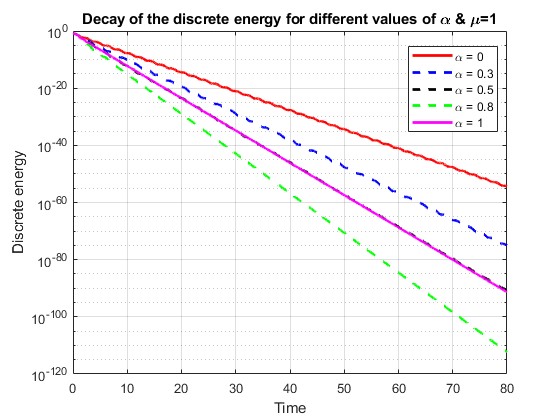}
        \caption{$\mu=1$}
        \label{fig2L}
    \end{subfigure}
    \hfill 
    \begin{subfigure}[b]{0.45\textwidth}
        \centering
        \includegraphics[width=\textwidth]{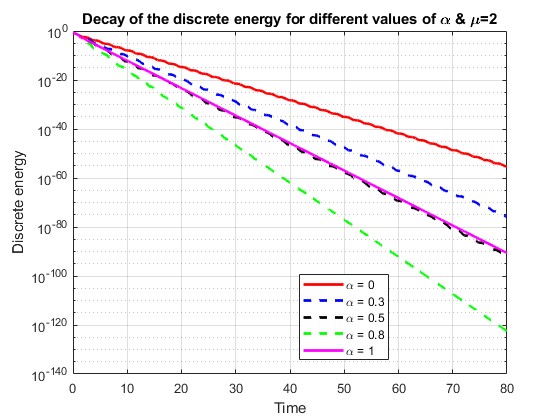}
        \caption{$\mu=2$}
        \label{fig2R}
    \end{subfigure}
  \caption{Decay of the discrete energy in Example~\ref{ex:5.1} ($a(x) = 1+x$, $\gamma(x) = x^2$) for different values of $\alpha$.}  
    
    \label{fig:ex5.1}
\end{figure}
\end{example}

\begin{example}\label{ex:5.2}
To test localized internal damping that vanishes identically on half of the spatial domain, we take
\begin{equation*}
    a(x) = 0.2 + x^2, \qquad
    \gamma(x) = \chi_{\omega}(x) = \begin{cases}
        1, & x \in \omega, \\
        0, & x \in (0, 1) \setminus \omega,
    \end{cases}
    \qquad \omega = \Bigl(0, \frac{1}{2}\Bigr),
\end{equation*}
with initial conditions
\begin{equation*}
    u_0(x) = \sin(x), \qquad v_0(x) = 0 \quad \text{for all } \; x \in I.
\end{equation*}
Here, $a(x) + x a_x(x) = 0.2 + 3x^2 \ge 0.2 =: \delta > 0$, while $\gamma(x)$ is discontinuous and supported strictly on $(0, 1/2)$. 

\begin{figure}[H]
        \centering
    \begin{subfigure}[b]{0.45\textwidth}
        \centering
        \includegraphics[width=\textwidth]{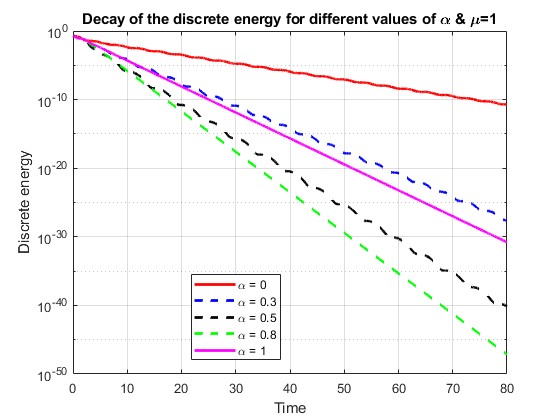}
        \caption{$\mu=1$}
        \label{fig4L}
    \end{subfigure}
    \hfill 
    \begin{subfigure}[b]{0.45\textwidth}
        \centering
        \includegraphics[width=\textwidth]{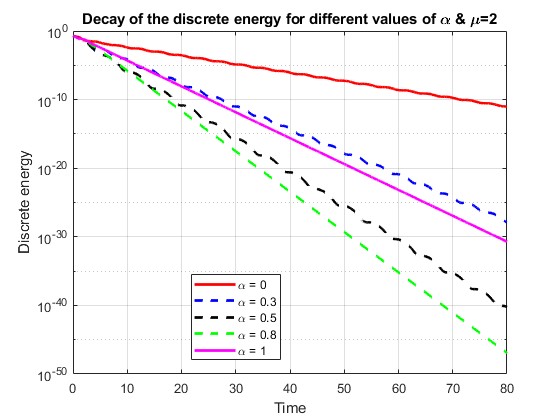}
        \caption{$\mu=2$}
        \label{fig4R}
    \end{subfigure}
\caption{Decay of the discrete energy in Example~\ref{ex:5.2} ($a(x) = 0.2+x^2$, $\gamma(x) = \chi_{(0,1/2)}(x)$) for different values of $\alpha$.}
    \label{fig:ex52}
\end{figure}
\end{example}

As shown in Figure~\ref{fig:ex52}, the discrete energy decays exponentially at a uniform rate across both $\mu = 1$ and $\mu = 2$, demonstrating that localized interior damping combined with boundary dissipation stabilizes the system without numerical artifacts across the interface $x = 1/2$.

\begin{example}\label{ex:5.3}
We next consider the gradient-bounded regime in which the lower bound of $a(x)$ is smaller than the bound on its spatial derivative ($M > a_0$), while the internal damping coefficient remains strictly positive ($\gamma_0 > 0$). Specifically, we choose
\begin{equation*}
    a(x) = 1 + 0.4\sin(4x), \qquad \gamma(x) = 1 + 0.25\sin(2\pi x), \qquad x \in I = (0, 1).
\end{equation*}
These coefficients satisfy
\begin{equation*}
    0.6 \le a(x) \le 1.4, \qquad |a_x(x)| \le 1.6, \qquad 0.75 \le \gamma(x) \le 1.25,
\end{equation*}
so that $a_0 = 0.6 < M = 1.6$ and $\gamma_0 = 0.75 > 0$. The initial conditions are prescribed as
\begin{equation*}
    u_0(x) = \sin(\pi x), \qquad v_0(x) = 0 \qquad \text{for all } x \in I.
\end{equation*}
In agreement with our gradient-regime theorem for strictly positive interior damping, Figure~\ref{fig:ex53} confirms uniform exponential decay of the discrete energy even when $M > a_0$.
\begin{figure}[H]
        \centering
    \begin{subfigure}[b]{0.45\textwidth}
        \centering
        \includegraphics[width=\textwidth,height=5.8cm]{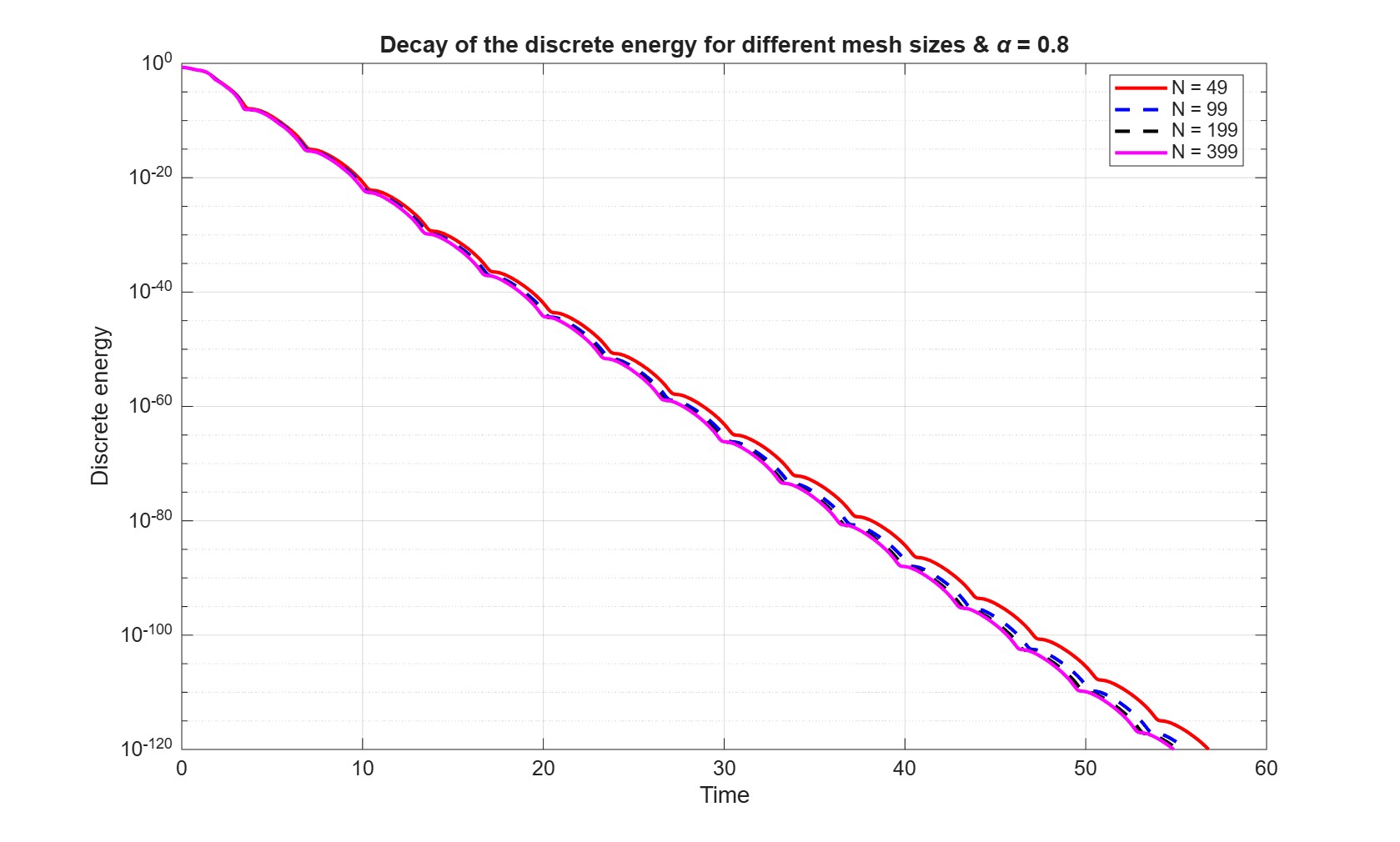}
        \caption{$\alpha=0.8,\; \mu=1$}
        \label{fig6L}
    \end{subfigure}
    \hfill 
    \begin{subfigure}[b]{0.45\textwidth}
        \centering
        \includegraphics[width=\textwidth,height=5.8cm]{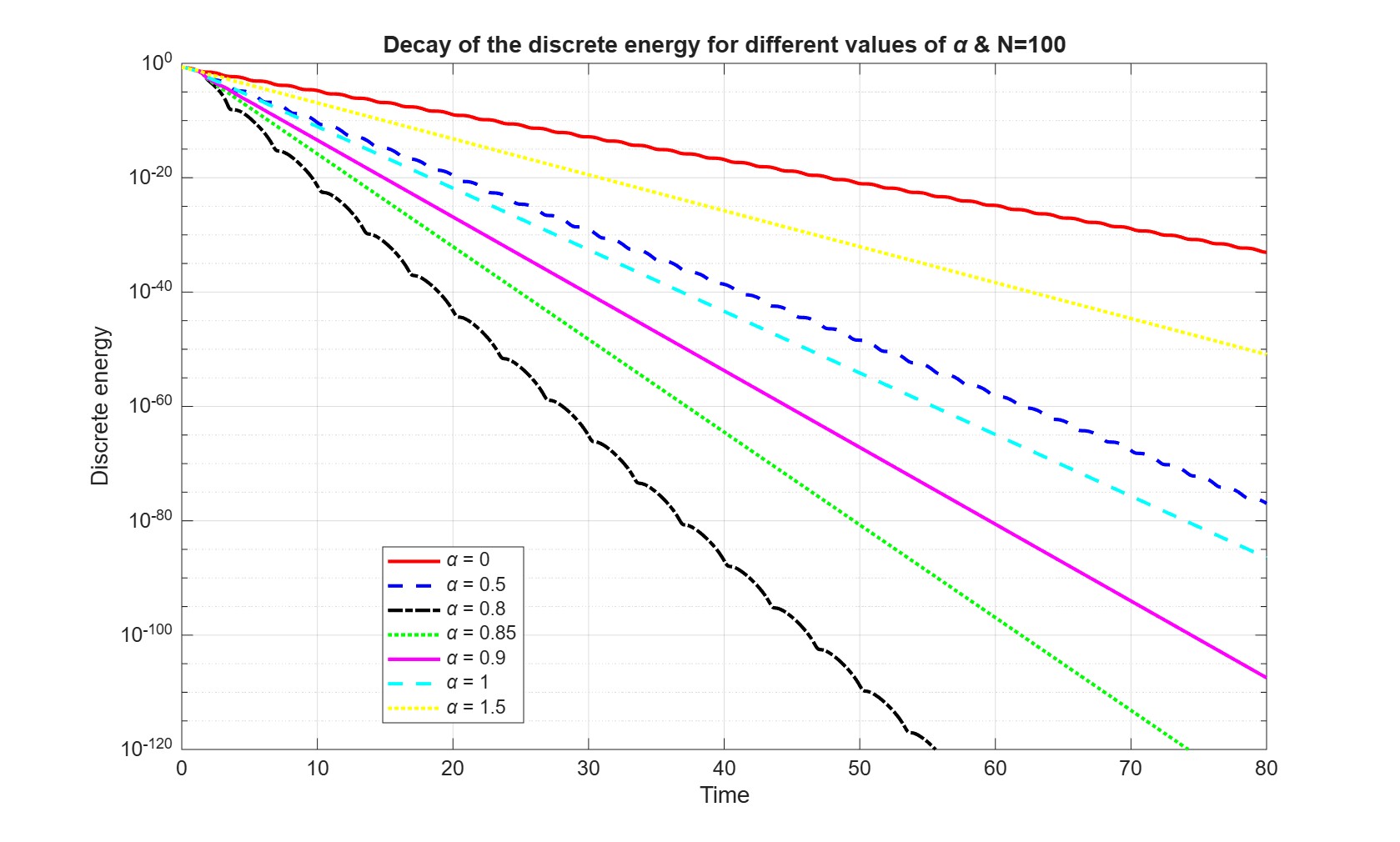}
        \caption{$N=100,\; \mu=1$}
        \label{fig6R}
    \end{subfigure}
    
    \caption{Decay of the discrete energy in Example~\ref{ex:5.3} ($M > a_0$ with $\gamma_0 = 0.75 > 0$) for different values of $\alpha$.}
    \label{fig:ex53}
\end{figure}
\end{example}

\begin{example}\label{ex:5.4}
We now examine the pure boundary-damping limit $\gamma(x) \equiv 0$ in the gradient-bounded regime $a_0 > M$. We choose the oscillatory coefficient
\begin{equation*}
    a(x) = 2 + 0.2\sin(x), \qquad x \in I = (0, 1),
\end{equation*}
which satisfies
\begin{equation*}
    1.8 \le a(x) \le 2.2, \qquad |a_x(x)| \le 0.2,
\end{equation*}
so that $a_0 = 1.8 > M = 0.2$. To probe the damping of high-frequency grid modes, we prescribe the alternating-sign initial flux and zero initial velocity:
\begin{equation*}
    u_0(x_j) = (-1)^j, \qquad v_0(x_j) = 0.
\end{equation*}
We first investigate mesh independence by varying $N = 49, 99, 199, 399$ with $\tau = h$ ($\mu = 1$) and fixed boundary damping $\alpha = 0.5$ (Figure~\ref{fig:ex54}(a)). We then examine sensitivity to the boundary damping parameter by taking $\alpha = 0, 0.5, 0.8, 0.9, 1, 1.5$ at fixed $N = 100$ (Figure~\ref{fig:ex54}(b)). As predicted by our theory, the discrete energy exhibits no exponential decay when $\alpha = 0$ (conservative case), whereas for every $\alpha > 0$ it decays exponentially at a uniform, mesh-independent rate.

\begin{figure}[H]
        \centering
    \begin{subfigure}[b]{0.45\textwidth}
        \centering
        \includegraphics[width=\textwidth,height=6cm]{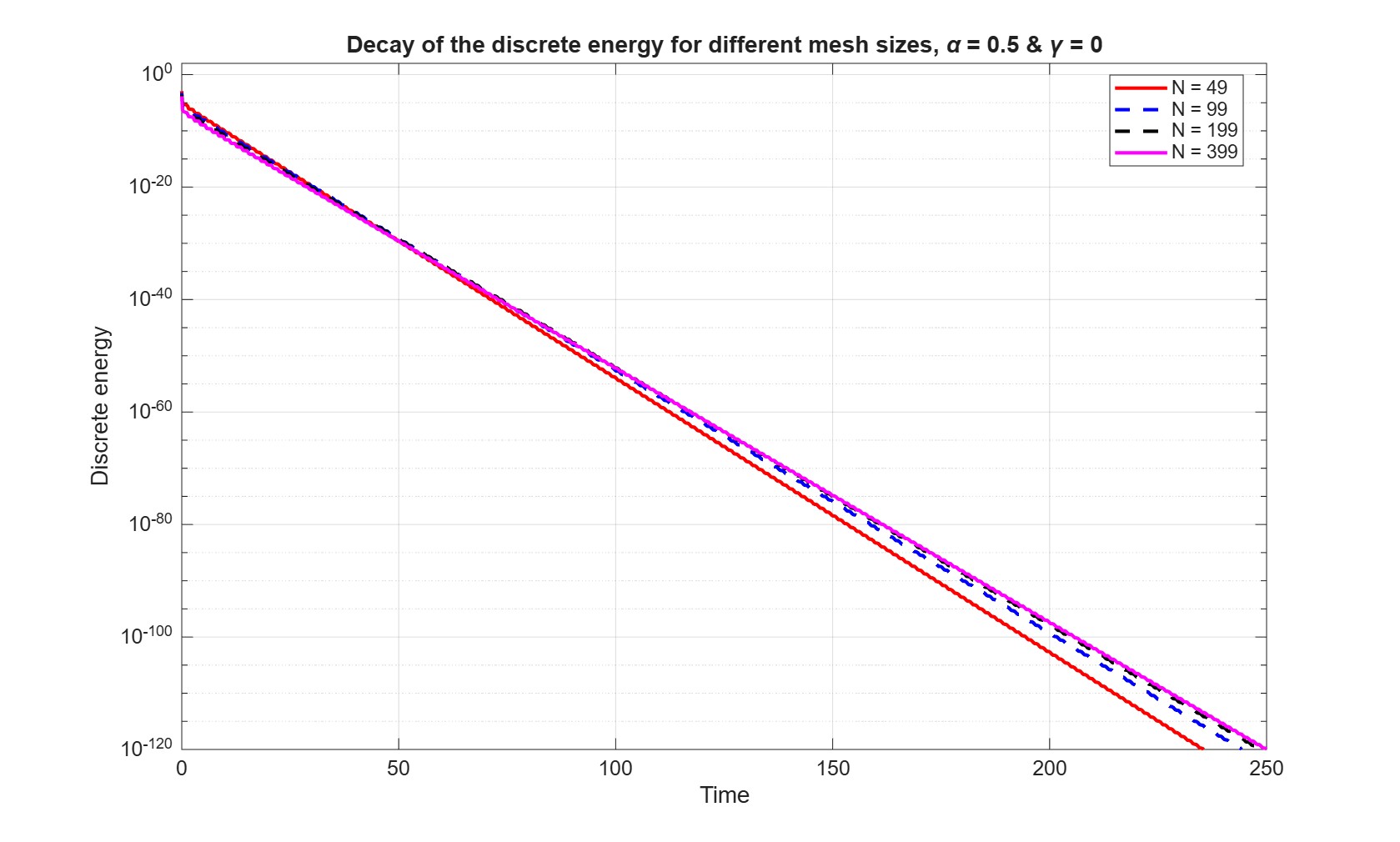}
        \caption{$\alpha=0.5,\; \mu=1$}
        \label{fig7L}
    \end{subfigure}
    \hfill 
    \begin{subfigure}[b]{0.45\textwidth}
        \centering
        \includegraphics[width=\textwidth,height=6cm]{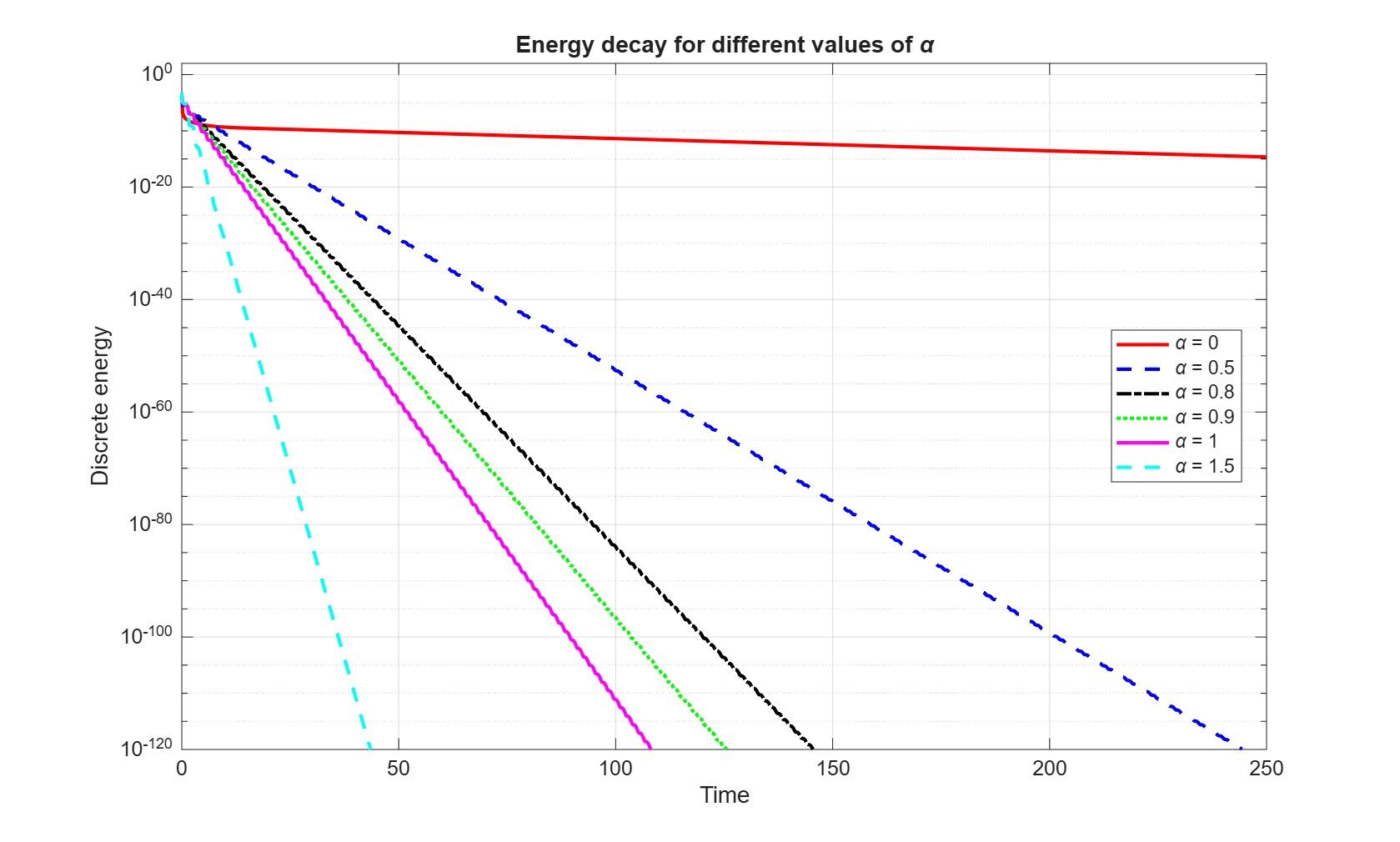}
        \caption{$N=100,\; \mu=1$}
        \label{fig7R}
    \end{subfigure}

    \caption{Logarithmic decay of the discrete energy in Example~\ref{ex:5.4} ($a_0 = 1.8 > M = 0.2$, $\gamma \equiv 0$) with alternating-sign initial flux: (a) mesh refinement for $\alpha = 0.5$, and (b) varying $\alpha$ for $N = 100$.}
    \label{fig:ex54}
\end{figure}
\end{example}
\begin{example}\label{ex:5.5}
Finally, we consider the case in which $a_0 < M$ in the pure boundary-damping limit $\gamma(x) \equiv 0$, choosing the rapidly oscillating variable coefficient
\begin{equation*}
    a(x) = 1.2 + 0.3\cos(3\pi x), \qquad x \in I = (0, 1).
\end{equation*}
Clearly, this coefficient satisfies
\begin{equation*}
    0.9 \le a(x) \le 1.5, \qquad |a_x(x)| \le 0.9\pi,
\end{equation*}
so that $a_0 = 0.9 < M = 0.9\pi$, and $a(x) + x a_x(x)$ changes sign and becomes negative over subintervals of $(0, 1)$. Using the same alternating-sign initial flux $u_0(x_j) = (-1)^j$, $v_0(x_j) = 0$ and parameter varies as in Example~\ref{ex:5.4} ($N = 49, 99, 199, 399$ with $\tau = h$ at $\alpha = 0.5$, and varying $\alpha$ at $N = 100$), Figure~\ref{fig:ex55} shows that the discrete energy still decays exponentially at a uniform, mesh-independent rate. Together with Remark~\ref{rem:comparison}, this confirms that $M < a_0$ is a sufficient analytical condition arising from the linear multiplier $m(x) = x$ rather than a sharp physical barrier in one dimension, and demonstrates that our viscosity-free mixed scheme prevents spurious high-frequency reflections even when $a(x) + x a_x(x) > 0$ fails.

\begin{figure}[H]
        \centering
    \begin{subfigure}[b]{0.45\textwidth}
        \centering
        \includegraphics[width=\textwidth,height=6cm]{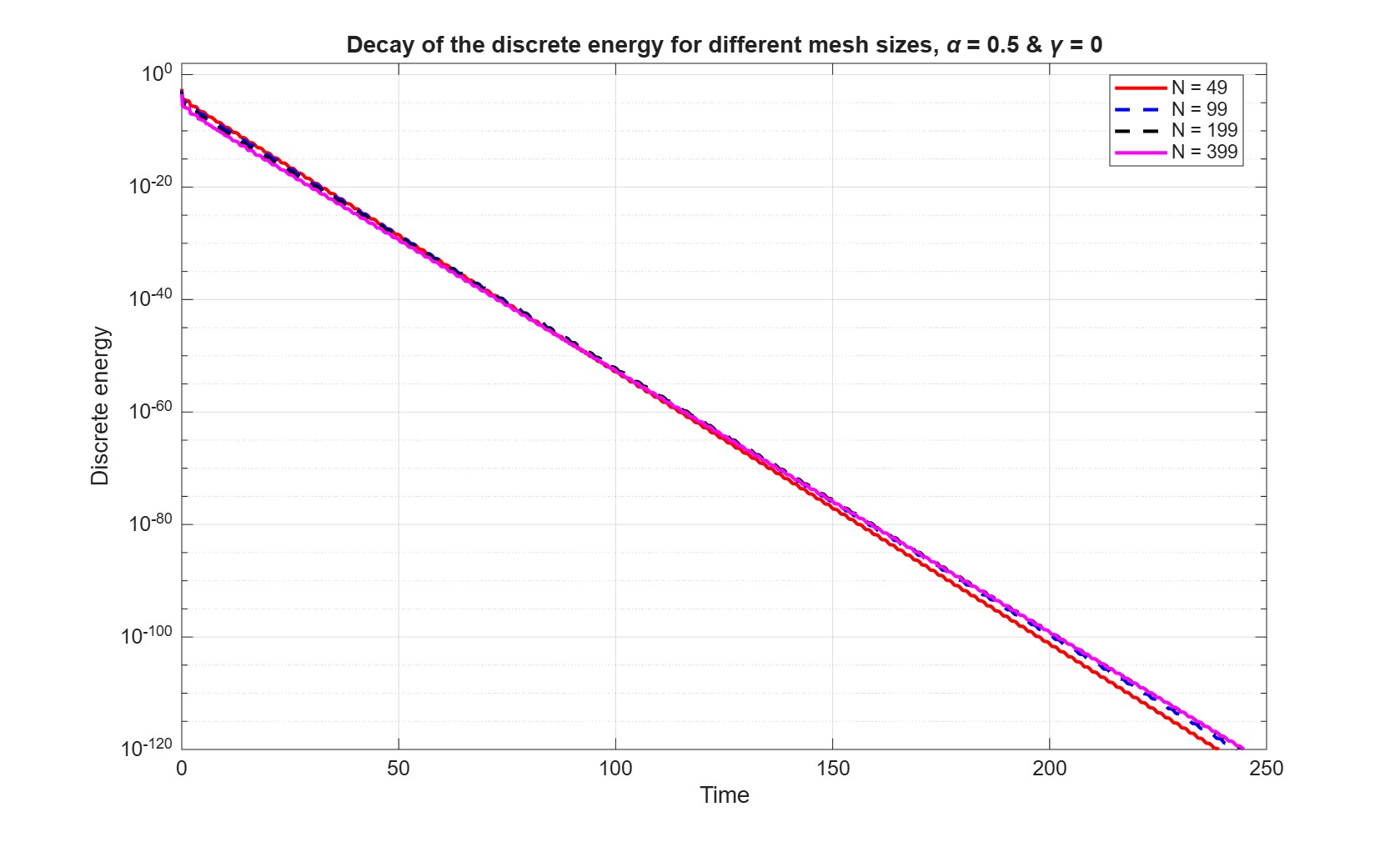}
        \caption{$\alpha=0.5,\; \mu=1$}
        \label{fig8L}
    \end{subfigure}
    \hfill 
    \begin{subfigure}[b]{0.45\textwidth}
        \centering
        \includegraphics[width=\textwidth,height=6cm]{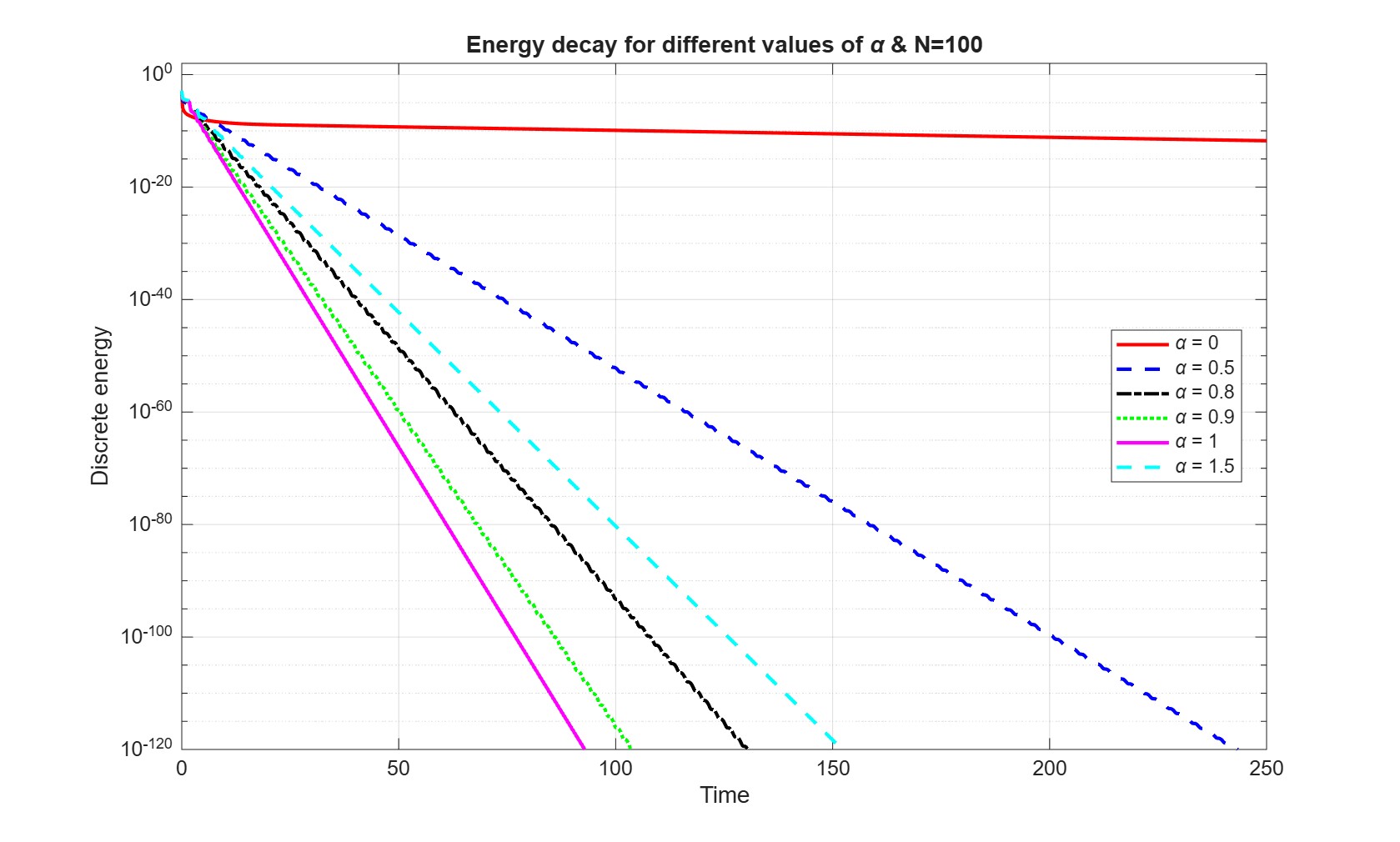}
        \caption{$N=100,\; \mu=1$}
        \label{fig8R}
    \end{subfigure}

    \caption{Logarithmic decay of the discrete energy in Example~\ref{ex:5.5} ($a_0 = 0.9 < M = 0.9\pi$, $\gamma \equiv 0$) with alternating-sign initial flux: (a) mesh refinement for $\alpha = 0.5$, and (b) varying $\alpha$ for $N = 100$.}
    \label{fig:ex55}
\end{figure}
\end{example}
\subsection{Observations}\label{subsec:observations}
From the numerical experiments presented in Examples~\ref{ex:5.1}--\ref{ex:5.5}, we draw the following main observations:
\begin{itemize}
    \item For the Example~\ref{ex:5.1} on  degenerate internal damping and non-monotonic dependence on $\alpha$, the Figure~\ref{fig:ex5.1} illustrates the decay behavior of the discrete energy for the variable coefficient $a(x) = 1 + x$ with degenerate internal damping $\gamma(x) = x^2$ across different values of the boundary damping parameter $\alpha$ and Courant-type ratios $\mu = 1, 2$. The discrete energy decays exponentially with time for all $\alpha \ge 0$, and increasing $\alpha$ generally accelerates the decay rate. However, the curves near $\alpha = 1$ deviate from a strictly monotone trend, reflecting the classical impedance-matching effect at $x = 1$, where excessive boundary damping ($\alpha \gg 1$) induces partial wave reflections rather than optimal energy absorption.
    \item For the Example~\ref{ex:5.2} on localized internal damping, the  Figure~\ref{fig:ex52} considers the localized internal damping $\gamma(x) = \chi_{\omega}(x)$ supported on $\omega = (0, 1/2)$. The discrete energy decays exponentially even when dissipation is restricted to a proper subregion of the spatial domain. In particular, energy decay is also observed numerically when $\alpha = 0$ (purely localized internal damping), whereas our theoretical multiplier analysis relies on $\alpha > 0$ to establish uniform mesh-independent exponential decay estimates.
    \item Related to  the two Examples~\ref{ex:5.4} and~\ref{ex:5.5} on pure boundary damping, in Figures~\ref{fig:ex54} and~\ref{fig:ex55}, where internal damping vanishes identically ($\gamma(x) \equiv 0$), setting $\alpha = 0$ eliminates all dissipation and the discrete energy remains constant in time, confirming that the mixed finite difference scheme introduces no artificial numerical viscosity. Conversely, for every $\alpha > 0$, the discrete energy decays exponentially at a rate independent of the mesh size $N$, demonstrating the dissipative effect of boundary damping alone.
    \item Regarding the three Examples~\ref{ex:5.3}--\ref{ex:5.5} on robustness across gradient-bounded and oscillatory media,  Figures~\ref{fig:ex53}--\ref{fig:ex55} confirm uniform exponential stabilization in the gradient-bounded regime $|a_x(x)| \le M$, both for strictly positive internal damping with $M > a_0$ (Figure~\ref{fig:ex53}) and for pure boundary damping ($\gamma \equiv 0$) with alternating-sign high-frequency initial flux $u_0(x_j) = (-1)^j$ (Figures~\ref{fig:ex54} and~\ref{fig:ex55}). Notably, Figure~\ref{fig:ex55} shows that uniform mesh-independent decay persists even when $a_0 < M$ and $a(x) + x a_x(x)$ changes sign, confirming that our viscosity-free mixed scheme prevents high-frequency wave trapping beyond the sufficient analytical regime $M < a_0$.
\end{itemize}


\section{Conclusion}
This paper investigates the uniform exponential stabilization of semidiscrete and fully discrete finite difference approximations to a one-dimensional wave equation with variable coefficients and boundary as well as internal damping. The mixed formulation provides a systematic framework for deriving discrete energy identities and constructing suitable multiplier functionals. Under appropriate assumptions on the variable principal coefficient, the resulting analysis establishes mesh-independent exponential decay estimates, with decay rates independent of both the spatial mesh size and the time step. A key contribution is the identification of coefficient conditions that ensure the coercivity of the discrete multiplier estimates and, consequently, the uniform control of high-frequency numerical modes. Of particular significance, the results establish that boundary damping alone is sufficient to ensure uniform exponential stabilization, even in the absence of internal damping, under the stated assumptions on the variable principal coefficient. The convergence analysis further demonstrates the compatibility of the proposed discretizations with the long-time dissipative behavior of the continuous problem. Finally, the numerical experiments illustrate the predicted decay behavior and provide further support for our theoretical findings.

\section*{Conflict of Interest} The authors declared that they have no conflict of interest.

\section*{Funding}
 The research of first author (RB) received financial support from ANRF, the Government of India, grant  via Project No. CRG/2023/000721. 

\section*{Author contribution} BR:conceptualization, software, methodology, validation, formal analysis,
investigation, writing original draft- writing review and editing, visualization.  
PD:conceptualization, supervision, methodology, formal analysis, investigation, writing-review and editing.
AK:conceptualization, supervision, methodology, formal analysis, investigation, writing, review and editing.
AKP: conceptualization, supervision, methodology, formal analysis, investigation, writing, review and editing.
 
\section*{Acknowledgments} 
The authors acknowledge the support from ANRF, Government of India,  project no. CRG/2023/000721.

\section*{Data availability statement}
No data is used in the preparation of this article.

\bibliography{references-One_D_wave}
\bibliographystyle{unsrt} 
\appendix
\section{Appendix}
\subsection{Proof of Lemma ~\ref{TError}}\label{lem:TError}
\begin{proof}
    Using Taylor's midpoint expansion with integral remainder, we obtain 
   \begin{eqnarray*}
\frac{u_t(x_{j+1},t)+u_t(x_j,t)}{2}
&=&u_t(x_{j+\frac12},t)+\int_{x_j}^{x_{j+\frac12}}
(s-x_j)u_{txx}(s,t)\,ds \\
&&+\int_{x_{j+\frac12}}^{x_{j+1}}(x_{j+1}-s)u_{txx}(s,t)\,ds, 
\end{eqnarray*}
and 
\begin{eqnarray*}
\frac{v(x_{j+1},t)-v(x_j,t)}{h}&=&v_x(x_{j+\frac12},t)+\frac{1}{2h}\int_{x_j}^{x_{j+\frac12}}(s-x_j)^2v_{xxx}(s,t)\,ds\\
&&+
\frac{1}{2h}\int_{x_{j+\frac12}}^{x_{j+1}}(x_{j+1}-s)^2v_{xxx}(s,t)\,ds.
   \end{eqnarray*} 
   Using these estimates in \eqref{ErrorA} and \eqref{ErrorB}, we arrive at
    \begin{eqnarray}
   \mathcal{A}_{j+\frac12}(t)
&=&
-\frac{\beta_{j+\frac12}}{2}\left\{\int_{x_j}^{x_{j+\frac12}}
(s-x_j)u_{txx}(s,t)\,ds
+\int_{x_{j+\frac12}}^{x_{j+1}}(x_{j+1}-s)u_{txx}(s,t)\,ds
\right\} \nonumber\\
&&+
\frac{1}{2h}\left\{\int_{x_j}^{x_{j+\frac12}}(s-x_j)^2v_{xxx}(s,t)\,ds
+
\int_{x_{j+\frac12}}^{x_{j+1}}(x_{j+1}-s)^2v_{xxx}(s,t)\,ds\right\} \nonumber\\
&=&\mathcal{A}^{1}_{j+\frac12}(t)+\mathcal{A}^{2}_{j+\frac12}(t), 
\end{eqnarray} \label{ErrorATS}
and 
    \begin{eqnarray}
\mathcal{B}_{j+\frac12}(t)
&=&
-\frac{1}{2}\int_{x_j}^{x_{j+\frac12}}(s-x_j)u_{txx}(s,t)\,ds
-\frac{1}{2}\int_{x_{j+\frac12}}^{x_{j+1}}(x_{j+1}-s)u_{txx}(s,t)\,ds
\nonumber\\
&&+\frac{1}{2h}\int_{x_j}^{x_{j+\frac12}}(s-x_j)^2u_{xxx}(s,t)\,ds
+\frac{1}{2h}\int_{x_{j+\frac12}}^{x_{j+1}}(x_{j+1}-s)^2u_{xxx}(s,t)\,ds
\nonumber\\
&&-\gamma_{j+\frac12}\left\{
\frac{1}{2}\int_{x_j}^{x_{j+\frac12}}(s-x_j)v_{xx}(s,t)\,ds
+\frac{1}{2}\int_{x_{j+\frac12}}^{x_{j+1}}(x_{j+1}-s)v_{xxx}(s,t)\,ds\right\}\qquad\nonumber\\
&=&\mathcal{B}^{1}_{j+\frac12}(t)+\mathcal{B}^{2}_{j+\frac12}(t)+\mathcal{B}^{3}_{j+\frac12}(t).
\end{eqnarray} \label{ErrorBTS}
Note
\begin{eqnarray}
   \left|\mathcal{A}^{1}_{j+\frac12}(t)\right|^{2}\leqslant \frac{\left|-\beta_{j+\frac12}\right|^{2}}{2}  \left\{ \left| \int_{x_j}^{x_{j+\frac12}}
(s-x_j)u_{txx}(s,t)\,ds\right|^{2}+\left|\int_{x_{j+\frac12}}^{x_{j+1}}(x_{j+1}-s)u_{txx}(s,t)\,ds \right|^{2}\right\}.\label{A1}
   \end{eqnarray} 
   Applying the Cauchy-Schwarz inequality, we now derive
   \begin{eqnarray}
    \left| \int_{x_j}^{x_{j+\frac12}}
(s-x_j)u_{txx}(s,t)\,ds\right|^{2}&\leqslant&\left|\left( \int_{x_j}^{x_{j+\frac12}}
(s-x_j)^{2}\,ds\right)^{1/2}\times\left(\int_{x_j}^{x_{j+\frac12}}
|u_{txx}(s,t)|^{2}\,ds\right)^{1/2}\right|^{2}\nonumber\\
&\leqslant&\frac{h^{3}}{24}\int_{x_j}^{x_{j+\frac12}}
|u_{txx}(s,t)|^{2}\,ds. \label{A1a}
   \end{eqnarray}
   Similarly,
   \begin{eqnarray}
    \left| \int_{x_{j+\frac12}}^{x_{j+1}}(x_{j+1}-s)u_{txx}(s,t)\,ds\right|^{2}
&\leqslant&\frac{h^{3}}{24}\int_{x_{j+\frac12}}^{x_{j+1}}
|u_{txx}(s,t)|^{2}\,ds. \label{A1b}
   \end{eqnarray}
   From \eqref{A1}, \eqref{A1a} and \eqref{A1b}, we arrive at
\begin{eqnarray}
 \norm{\mathcal{A}^{1}(t)}_{\ell_{h}^{2}}^{2}= h\sum_{j=0}^{N}  \left|\mathcal{A}^{1}_{j+\frac12}(t)\right|^{2}\leqslant\norm{\beta}_{\infty}^{2}\frac{h^{4}}{48}\int_{0}^{1}
|u_{txx}(s,t)|^{2}\,ds= \norm{\beta}_{\infty}^{2}\frac{h^{4}}{48}\norm{u_{txx}(t)}_{L^{2}(I)}^{2}.\label{A1N}
\end{eqnarray} 

Similarly, we derive the following
   \begin{eqnarray}
 \norm{\mathcal{A}^{2}(t)}_{\ell_{h}^{2}}^{2}+ \norm{\mathcal{B}^{2}(t)}_{\ell_{h}^{2}}^{2}&\leqslant&\frac{h^{4}}{320}\left(\norm{v_{xxx}(t)}^{2}+\norm{u_{xxx}(t)}^{2}\right), \label{A2N}\\
 \norm{\mathcal{B}^{1}(t)}_{\ell_{h}^{2}}^{2}+ \norm{\mathcal{B}^{3}(t)}_{\ell_{h}^{2}}^{2}&\leqslant&\frac{h^{4}}{48}\left(\norm{u_{txx}(t)}_{L^{2}(I)}^{2}+\norm{\gamma}_{\infty}^{2}\norm{v_{xx}(t)}^{2}\right). \label{B1N}
   \end{eqnarray}
Therefore, we now find that
\begin{eqnarray*}
\norm{\mathcal{A}(t)}_{\ell_{h}^{2}}^{2}&\leqslant&2\norm{\mathcal{A}^{2}(t)}_{\ell_{h}^{2}}^{2}+2\norm{\mathcal{A}^{2}(t)}_{\ell_{h}^{2}}^{2}\\
&\leqslant&h^{4}\left\{\frac{\norm{\beta}_{\infty}^{2}}{24}\norm{u_{txx}(t)}_{L^{2}(I)}^{2}+\frac{1}{160}\norm{v_{xxx}(t)}_{L^{2}(I)}^{2}\right\},
\end{eqnarray*}
and 
\begin{eqnarray*}
\norm{\mathcal{B}(t)}_{\ell_{h}^{2}}^{2}&\leqslant&3\left\{\norm{\mathcal{B}^{2}(t)}_{\ell_{h}^{2}}^{2}+\norm{\mathcal{B}^{2}(t)}_{\ell_{h}^{2}}^{2}+\norm{\mathcal{B}^{3}(t)}_{\ell_{h}^{2}}^{2}\right\}\\
&\leqslant& h^4
\left\{\frac{1}{16}\|u_{txx}(t)\|_{L^2(I)}^2
+\frac{3}{320}\|u_{xxx}(t)\|_{L^2(I)}^2
+\frac{\|\gamma\|_{\infty}^2}{16}\|v_{xx}(t)\|_{L^2(I)}^2\right\}.
\end{eqnarray*}
This completes the rest of the proof.
 \end{proof}

\subsection{Proof of Lemma~\ref{derivativePhi4}}\label{app:proof}
\begin{proof}
Note   
\begin{equation*}
\partial_t\Phi_h^n=\frac{1}{\tau}\left[< xU^{n+1},V^{n+1}>_{\ell_h^2}
-< xU^n,V^n>_{\ell_h^2}\right].
\end{equation*}
Adding and subtracting $\frac{1}{\tau}< xU^{n}, V^{n+1}>_{\ell_h^2}$ on the right-hand side of the above equation, then substituting the Fully-discrete scheme \eqref{FDS}, we obtain
\begin{eqnarray}
\partial_t\Phi_h^n&=& < x\,\partial_t U^n,V^{n+1}>_{\ell_h^2}
+< x\,U^n,\partial_t V^n>_{\ell_h^2} \nonumber\\
&=&
< x\,a\,\delta_x V^{n+1},\,V^{n+1}>_{\ell_h^2}
+< x\,U^{n+1},\,\delta_x U^{n+1}>_{\ell_h^2}\nonumber
\\
&&
-< x\,\gamma U^{n+1},\,V^{n+1}>_{\ell_h^2}
-\,\tau< x\,\partial_t U^n,\,\partial_t V^n>_{\ell_h^2}.\label{4.0}
\end{eqnarray}
Applying the summation by parts formula for three functions \eqref{SBP3} with  $U^1$, $U^2$ and $U^3$ replaced by $x$, $U^{n+1}$ and $U^{n+1},$ respectively, and then using boundary conditions, we obtain 
\begin{eqnarray}
&& <\delta_x U^{n+1}, xU^{n+1}>_{\ell_h^2}=\frac{1}{2}\alpha^{2}|{V}^{n+1}_{N+1}|^{2}-\frac{1}{2}\norm{{U^{n+1}}}_{l_{h}^{2}}
-\frac{h^{2}}{8}\norm{\delta_{x}U^{n+1}}^{2}_{\ell_h^2}.\label{4.1}
\end{eqnarray}
Similarly, applying the summation by parts formula for four functions \eqref{SBP4} with  $U^1$, $U^2$, $U^3$, and $U^4$ replaced by $a$, $x$, $V^{n+1}$, and $V^{n+1}$, respectively, and then using boundary conditions, we find that
\begin{eqnarray}
 <a\delta_x V^{n+1}, xV^{n+1}>_{\ell_h^2}
 &=&-\frac{1}{2}\norm{a^{\sfrac{1}{2}}V^{n+1}}_{\ell_h^2}
 +\frac{1}{2}a_{N+1}|{V}^{n+1}_{N+1}|^{2} \nonumber\\
 &&
 -\frac{h^{2}}{4} <V^{n+1}\delta_{x}(a), \delta_{x}V^{n+1}>_{\ell_h^2}-\frac{1}{2}<x\delta_{x}(a), |V^{n+1}|^{2}>_{\ell_h^2} \nonumber
 \\
 &&-\frac{h^{2}}{8}<x\delta_{x}(a), |\delta_{x}V^{n+1}|^{2}>_{\ell_h^2} 
-\frac{h^2}{8}\norm{{a}^{\sfrac{1}{2}}{\delta_{x}V^{n+1}}}_{l_{h}^{2}}^{2}. 
\label{4.2}
\end{eqnarray}
Combining \eqref{4.0}, \eqref{4.1} and \eqref{4.2}, the desired result follows, which completes the proof.
\end{proof}
\subsection{Proof of Lemma~\ref{derivativePhi4}} \label{app:Rem4.2}
Using \eqref{4.a} and $|\delta_x a_{j+\frac12}|\leq M,$ we have
\begin{eqnarray}
  \partial_t\bar{E}^n_{h}(U, V)
&\leqslant& -\left\lbrace \alpha-\frac{\epsilon }{2a_{1}^{\sfrac{1}{2}}}\Big( a_{N+1}+\alpha^{2}\Big) \right\rbrace |V_{N+1}^{n+1}|^{2}-\epsilon a_{0}a_{1}^{-\sfrac{1}{2}} E^{n+1}_h(U, V) -\norm{\gamma^{\sfrac{1}{2}}{V}^{n+1}}_{\ell_{h}^{2}}^{2}
\nonumber\\
 && +\frac{\epsilon }{a_{1}^{\sfrac{1}{2}}}\left\{I_1(a,V^{n+1})+I_2(a,V^{n+1})+I_3(a,V^{n+1})+I_4(a,V^{n+1})+I_5(U^{n+1},V^{n+1})\right\} \nonumber\\
 &&-\frac{\tau}{2}\norm{\beta^{1/2}\,\partial_t U^n}_{\ell_h^2}^{\,2}
-\frac{\tau}{2}\norm{\partial_t V^n}_{\ell_h^2}^{\,2}.
-\frac{\epsilon}{a_{1}^{\sfrac{1}{2}}}\tau<x\,\partial_tU^n,\partial_tV^n>_{\ell_h^2}\label{A2.1}
\end{eqnarray}
using \eqref{4.b} we arrive at
\begin{eqnarray*}
  \partial_t\bar{E}^n_{h}(U, V)
&\leqslant& -\left\lbrace \alpha-\frac{\epsilon }{2a_{1}^{\sfrac{1}{2}}}\Big( a_{N+1}+\alpha^{2}\Big) \right\rbrace |V_{N+1}^{n+1}|^{2}-\epsilon a_{0}a_{1}^{-\sfrac{1}{2}} E^{n+1}_h(U, V) -\norm{\gamma^{\sfrac{1}{2}}{V}^{n+1}}_{\ell_{h}^{2}}^{2}
\nonumber\\
 && +\frac{\epsilon }{a_{1}^{\sfrac{1}{2}}}\left\{I_1(a,V^{n+1})+I_2(a,V^{n+1})+I_3(a,V^{n+1})+I_4(a,V^{n+1})+I_5(U^{n+1},V^{n+1})\right\} \nonumber\\
 &&-(1-\epsilon^2)\frac{\tau}{2}\left\|\partial_t V^n\right\|_{\ell_h^2}^{\,2}.
\end{eqnarray*}
Now, continuing as in Remark \ref{Rem 3.2} we can obtain the desired result.

\subsection{Proof of Lemma ~\ref{FDTError}}\label{lem:FDTError}

\begin{proof}
 Using Taylor's expansion with integral remainder about $t_{n}$, we obtain
 \begin{eqnarray*}
   &&  \frac{u(x_{j+1},t_{n+1})-u(x_{j+1},t_n)}{2\tau}
+\frac{u(x_j,t_{n+1})-u(x_j,t_n)}{2\tau}-u_t\left(x_{j+\frac12},t_n\right)\\
&=&\frac{u_{t}(x_{j+1},t_{n})+u_{t}(x_{j+1},t_n)}{2}
-u_t\left(x_{j+\frac12},t_n\right)   \\
&&+\frac{1}{2\tau}\int_{t_n}^{t_{n+1}}
(t_{n+1}-s)\left\{u_{tt}(x_{j+1},s)+u_{tt}(x_{j+1},s)\right\}\,ds,
 \end{eqnarray*}
 and
 \begin{eqnarray*}
  &&   \frac{v(x_{j+1},t_{n+1})-v(x_j,t_{n+1})}{h}
-v_x\left(x_{j+\frac12},t_n\right)\\
&=&\left\{\frac{v(x_{j+1},t_{n+1})-v(x_j,t_{n+1})}{h}-v_x\left(x_{j+\frac12},t_{n+1}\right)\right\}
+\left\{v_x\left(x_{j+\frac12},t_{n+1}\right)-v_x\left(x_{j+\frac12},t_n\right)\right\}.
 \end{eqnarray*}
   
Hence, the equation \eqref{FDErrorA} becomes
    \begin{align} \label{FDErrorATS}
      \mathcal{A}^{n+1}_{j+\frac12}=\mathcal{A}^{n+1,(x)}_{j+\frac12}+\mathcal{A}^{n+1,(t)}_{j+\frac12},  
    \end{align}
 where   
    \begin{eqnarray}
\mathcal{A}^{n+1,(x)}_{j+\frac12}&=&
-\frac{\beta_{j+\frac12}}{2}\left\{\int_{x_j}^{x_{j+\frac12}}
(s-x_j)u_{txx}(s,t_{n})\,ds
+\int_{x_{j+\frac12}}^{x_{j+1}}(x_{j+1}-s)u_{txx}(s,t_{n})\,ds\right\}\nonumber\\
&&+\frac{1}{2h}\left\{\int_{x_j}^{x_{j+\frac12}}(r-x_j)^2v_{xxx}(r,t_{n+1})\,dr
+
\int_{x_{j+\frac12}}^{x_{j+1}}(x_{j+1}-r)^2v_{xxx}(r,t_{n+1})\,dr\right\}\qquad\label{*1} \\
\mathcal{A}^{n+1,(t)}_{j+\frac12}&=& -\frac{\beta_{j+\frac12}}{2\tau}\int_{t_n}^{t_{n+1}}
(t_{n+1}-r)\Big\{u_{tt}(x_{j+1},r)+u_{tt}(x_{j},r)\Big\}\,dr
\nonumber\\
&&+\int_{t_{n}}^{t_{n+1}}
v_{xt}(x_{j+\frac12},r)\,dr \label{*2}
\end{eqnarray}
and with a similar rearrangement of terms using Taylor's expansion, the equation \eqref{FDErrorB} becomes
    \begin{align} \label{FDErrorBTS}
      \mathcal{B}^{n+1}_{j+\frac12}=\mathcal{B}^{n+1,(x)}_{j+\frac12}+\mathcal{B}^{n+1,(t)}_{j+\frac12},  
    \end{align}
 where
   \begin{eqnarray*}
\mathcal{B}^{n+1,(x)}_{j+\frac12}&=&
-\frac{1}{2}\left\{\int_{x_j}^{x_{j+\frac12}}
(s-x_j)v_{txx}(s,t_{n})\,ds
+\int_{x_{j+\frac12}}^{x_{j+1}}(x_{j+1}-s)v_{txx}(s,t_{n})\,ds\right\}\nonumber\\
&&\frac{1}{2h}\left\{\int_{x_j}^{x_{j+\frac12}}(s-x_j)^2u_{xxx}(s,t_{n+1})\,ds
+
\int_{x_{j+\frac12}}^{x_{j+1}}(x_{j+1}-s)^2u_{xxx}(s,t_{n+1})\,ds\right\}\nonumber\\
&&-\frac{\gamma_{j+\frac12}}{2}\left\{\int_{x_j}^{x_{j+\frac12}}(s-x_j)v_{xx}(s,t_{n+1})\,ds
+\int_{x_{j+\frac12}}^{x_{j+1}}(x_{j+1}-s)v_{xx}(s,t_{n+1})\,ds\right\}\\
\mathcal{B}^{n+1,(t)}_{j+\frac12}&=&-\frac{1}{2\tau}\int_{t_n}^{t_{n+1}}
(t_{n+1}-r)\left\{v_{tt}(x_{j+1},r)+v_{tt}(x_{j},r)\right\}\,dr
\nonumber\\
&&\qquad\qquad+\int_{t_{n}}^{t_{n+1}}
u_{xt}(x_{j+\frac12},r)\,dr  -\,\gamma_{j+\frac12}\int_{t_{n}}^{t_{n+1}}
v_{t}(x_{j+\frac12},r)\,dr. 
\end{eqnarray*}   
Now, squaring \eqref{*1}, multiplying   by $h$, then summing up  from $j=0$ to $N$ and applying the Cauchy-Schwarz inequality (as in Lemma \ref{TError}), we arrive at 
\begin{eqnarray}
 \norm{\mathcal{A}^{n+1,(x)}}_{\ell_{h}^{2}}^{2}&\leqslant&\norm{\beta}_{\infty}^{2}\,\frac{h^{4}}{24}\norm{u_{txx}(t_{n})}_{L^{2}(I)}^{2}+\frac{h^{4}}{160}\norm{v_{xxx}(t_{n+1})}_{L^{2}(I)}^{2}\;,  \label{Ax}\\
  \norm{\mathcal{B}^{n+1,(x)}}_{\ell_{h}^{2}}^{2}&\leqslant& \frac{h^{4}}{12}\norm{v_{txx}(t_n)}_{L^{2}(I)}^{2}+\frac{h^{4}}{160}\norm{u_{xxx}(t_{n+1})}_{L^{2}(I)}^{2}+\norm{\gamma}_{\infty}^{2}\frac{h^{4}}{24}\norm{v_{xx}(t_{n+1})}_{L^{2}(I)}^{2}\;.\quad
\label{Bx}
\end{eqnarray} 
Again, applying the Cauchy-Schwarz inequality
  \begin{eqnarray}
 \norm{\mathcal{A}^{n+1,(t)}}_{\ell_{h}^{2}}^{2}&\leqslant& \,\norm{\beta}_{\infty}^{2}\,\frac{\tau}{3}\int_{t_{n}}^{t_{n+1}}h\sum_{j=0}^{N}
\left\{|u_{tt}(x_{j+1},r)|^{2}+|u_{tt}(x_j,r)|^{2}\right\}\,dr \nonumber\\
&&+\,2\,\tau\int_{t_{n}}^{t_{n+1}}h\sum_{j=0}^{N}
|v_{xt}(x_{j+\frac{1}{2}},r)|^{2}\,dr.\label{t1}
   \end{eqnarray}
By the standard one-dimensional trace inequality, for $f\in H^{1}(x_{j}, x_{j+1})$, 
\begin{eqnarray*}
 |f(x_{j})|^{2} + |f(x_{j+1})|^{2} &\leq&C\left(h^{-1}\norm{f}^{2}_{L^{2}(x_{j}, x_{j+1})}+h\norm{f^{'}}^{2}_{L^{2}(x_{j}, x_{j+1})}\right)   
\end{eqnarray*}
now  multiply  by $h$, and then sum it up from $j=0$ to obtain
\begin{eqnarray}
\norm{f(x_{j})}^{2}_{\ell_{h}^{2}}+\norm{f(x_{j+1})}^{2}_{\ell_{h}^{2}}  ~\leq~ C\left(\norm{f}^{2}_{L^{2}(I)}+h^{2}\norm{f^{'}}^{2}_{L^{2}(I)}\right) ~\leq~ C\norm{f}^{2}_{H^{1}(I)}. \label{trace}
\end{eqnarray}
Also, for $x\in [x_{j}, x_{j+1}]$
\begin{eqnarray*}
    f\left(x_{j+\frac{1}{2}}\right)&=& f(x) + \int_{x}^{x_{j+\frac{1}{2}}}f'(r)\,dr.
    \end{eqnarray*}
After squaring both sides and applying the Cauchy-Schwarz inequality, we find that
\begin{eqnarray*}
\left|f\left(x_{j+\frac{1}{2}}\right)\right|^2
&\leq& 2|f(x)|^2+2h\int_{x_j}^{x_{j+1}}|f'(r)|^2\,dr.
\end{eqnarray*}
Now, taking integration from $x_{j}$ to $x_{j+1}$
\begin{eqnarray*}
h\left|f\left(x_{j+\frac12}\right)\right|^2\,
&\leq&2\int_{x_j}^{x_{j+1}}|f(x)|^2\,dx
+2h\int_{x_j}^{x_{j+1}}\left(\int_{x_j}^{x_{j+\frac12}}|f'(r)|^2\,dr\right)\,dx.
\end{eqnarray*}
Taking summation over $j=0$ to $N$,
\begin{eqnarray}
\left\|f\left(x_{j+\frac12}\right)\right\|_{\ell_h^2}^2
~\leq~ 2\left(\|f\|_{L^2(I)}^2+h^2\|f'\|_{L^2(I)}^2\right)
~\leq~ 2\|f\|_{H^1(I)}^2. \label{trace1}
\end{eqnarray}
Using \eqref{trace} and \eqref{trace1} in \eqref{t1}, we arrive at
\begin{eqnarray}
 \norm{\mathcal{A}^{n+1,(t)}}_{\ell_{h}^{2}}^{2}&\leqslant&\,C\norm{\beta}_{\infty}^{2}\,\frac{\tau}{3}\int_{t_{n}}^{t_{n+1}}\norm{u_{tt}(r)}_{H^{1}(I)}^{2}\,dr +4\tau\int_{t_{n}}^{t_{n+1}}\norm{v_{xt}(r)}_{H^{1}(I)}^{2}\,dr\nonumber\\
&\leqslant&\,\tau^{2}\,\max_{t_n\leq\, r\,\leq t_{n+1}}\left\{ C\,\frac{\norm{\beta}_{\infty}^{2}}{3}
\norm{u_{tt}(r)}_{H^{1}(I)}^{2}\,+4\,\norm{v_{xt}(r)}_{H^{1}(I)}^{2}\right\}.\label{At}
\end{eqnarray} 
Similarly, we derive the following estimate
\begin{eqnarray}
 \norm{\mathcal{B}^{n+1,(t)}}_{\ell_{h}^{2}}^{2}&\leqslant&
\tau^{2}\,\max_{t_n\leq\, r\,\leq t_{n+1}}\left\{ \frac{C}{2}
\norm{v_{tt}(r)}_{H^{1}(I)}^{2}\,+6\,\norm{u_{xt}(r)}_{H^{1}(I)}^{2}\right.\nonumber\\
&&\left.\qquad\qquad\qquad\qquad+6\,\norm{\gamma}_{\infty}^{2}\norm{v_{t}(r)}_{H^{1}(I)}^{2}\right\}.\label{Bt}
\end{eqnarray}
Therefore, following the approach of Lemma \ref{TError} and by combining  \eqref{Ax}, \eqref{Bx}, \eqref{At}, \eqref{Bt}, we establish the desired results. This completes the rest of the proof.
 \end{proof}
\end{document}